\documentclass[a4paper,10pt]{article}
\usepackage[latin1]{inputenc}
\usepackage[T1]{fontenc}
\usepackage{lmodern}
\usepackage{amsmath}
\usepackage{enumerate}
\usepackage{amsfonts}
\usepackage{amstext}
\usepackage{amsthm}
\usepackage[all]{xy}
\usepackage[left=25mm,right=22mm]{geometry}
\usepackage{graphics}
\usepackage{slashed}
\usepackage{color}
\usepackage{amssymb}
\usepackage{sidecap}
\usepackage{amscd}
\usepackage{comment}
\usepackage[table]{xcolor}
\usepackage{url}
\usepackage{tikz}
\colorlet{conversation}{black}
\DeclareRobustCommand{\convchange}[1]{{\color{conversation}#1}}
\colorlet{revision}{black}
\DeclareRobustCommand{\rev}[1]{{\color{revision}#1}}

\colorlet{izecolor}{black}
\DeclareRobustCommand{\ize}[1]{{\color{izecolor}#1}}

\colorlet{smallperturbation}{conversation}
\DeclareRobustCommand{\smallpert}[1]{{\color{smallperturbation}#1}}

\DeclareMathOperator{\rank}{rank}
\DeclareMathOperator{\im}{im}
\DeclareMathOperator{\dist}{dist}

\DeclareMathOperator{\spann}{span}

\DeclareMathOperator{\wind}{wind}
\DeclareMathOperator{\GL}{GL}
\DeclareMathOperator{\SO}{SO}

\DeclareMathOperator{\Mat}{Mat}
\DeclareMathOperator{\diag}{diag}
\DeclareMathOperator{\pr}{pr}

\newcommand{\R}{{\mathbb R}}
\newcommand{\Z}{{\mathbb Z}}

\DeclareMathOperator{\cl}{cl\,}

\newcommand{\norm}[1]{\left\|#1\right\|}		
\newtheorem{theorem}{Theorem}[section]
\newtheorem{lemma}[theorem]{Lemma}
\newtheorem{corollary}[theorem]{Corollary}
\newtheorem{proposition}[theorem]{Proposition}

\theoremstyle{definition}
\newtheorem{definition}[theorem]{Definition}
\newtheorem{example}[theorem]{Example}
\newtheorem*{hypothesis*}{Hypothesis}
\theoremstyle{remark}

\newcommand{\cref}[1]{Cor.~\ref{#1}}

\newcommand{\href}[1]{Hyp.~\ref{#1}}

\title{Krasnosel'skii's Bifurcation Theorem for Several-Parameter Families}

\author{Robert Skiba and Nils Waterstraat}

\begin{document}
\date{}
\maketitle

\begin{abstract}
We prove a several-parameter version of Krasnosel'skii's bifurcation theorem for
nonlinear equations on real Banach spaces whose linearisations along the trivial
branch are compact perturbations of the identity; the nonlinearity itself need not
be compact. The bifurcation invariant
is obtained from Whitehead's unstable $J$-homomorphism, applied to the linearisation
restricted to the spectral subspaces of the eigenvalues near $1$, and its
non-vanishing yields a continuum of bifurcating solutions. While several-parameter
bifurcation invariants have previously been computed mainly in their stable form or
at isolated singular points, we compute the unstable invariant directly in terms of
integer-valued homotopy invariants: in low dimensions it reduces to winding numbers
and degrees. As an application, we detect bifurcation in coupled critical
elliptic systems which can be invisible to classical bifurcation invariants.

\smallskip
\noindent\convchange{\textit{2020 Mathematics Subject Classification.}
Primary 47J15. Secondary 55Q50, 19L20, 47A53, 35B32.}
\end{abstract}

\addtolength{\abovedisplayskip}{-1pt}
\addtolength{\belowdisplayskip}{-1pt}
\section{Introduction}
Krasnosel'skii's classical bifurcation theorem \cite{Krasnoselskii} asserts that for
a family $u-\lambda Ku+g(\lambda,u)=0$ on a Banach space, with $K$ compact and $g$ of
higher order, every characteristic value $\lambda_0$ of $K$ of odd algebraic
multiplicity is a bifurcation point from the trivial branch. Its proof by the
Leray--Schauder degree is the starting point of topological bifurcation theory, and
it was soon strengthened by Rabinowitz's global bifurcation theorem
\cite{Rabinowitz} and complemented by the analytic theory of bifurcation from simple
eigenvalues of Crandall and Rabinowitz \cite{CrandallRabinowitz}. For families of
$C^1$-Fredholm maps, the role of the odd multiplicity is taken by the parity of a path
of Fredholm operators introduced by Fitzpatrick and Pejsachowicz
\cite{FP1988,FP1991}, see also \cite{JacoboC1,FiPejsachowiczIII}. A topological proof of Krasnosel'skii's theorem
in the spirit of the present work, including the existence of a continuum of
bifurcating solutions, was recently given in \cite{SkiWa1}.

In many applications the parameter is multidimensional, and the question arises
whether bifurcation can be detected by genuinely several-parameter invariants. A
common objection is that one could restrict a family to paths in the parameter space
and apply one-parameter theory. However, every path whose endpoints lie on the
boundary of \rev{a parameter ball of dimension at least two on whose boundary the linearisation is invertible} has trivial parity, and there are families for which
the parity of \emph{every} path with regular endpoints is trivial, while bifurcation
nevertheless occurs; see Section~\ref{sec:example}.

Several-parameter invariants were
introduced by Alexander \cite{AlexanderI} and Ize \cite{IzeDiss,Ize1988,Ize}: if the
linearisation is singular only at an isolated parameter $z_0$, its restriction to a
small sphere around $z_0$ defines a class in $\pi_{n-1}(GL(\infty))$, and bifurcation
occurs if the image of this class under the stable $J$-homomorphism does not vanish.
Ize also used the unstable $J$-homomorphism, applied to the linearisation of the
Lyapunov--Schmidt reduction, and \convchange{gave a criterion for linearised local bifurcation
at an isolated singular parameter \cite[Thms.~3.3 and~3.4]{Ize1988}.
In the dimensions specified there, vanishing of the reduced $J$-class
allows one to choose a nonlinearity that eliminates local bifurcation.
Alexander and Fitzpatrick \cite[Thms.~1.1 and~1.2]{AlexanderFitzpatrick}
extended Alexander's global theorem \cite{AlexanderI} to condensing
perturbations of the identity. Their invariant takes values in a stable
homotopy group of spheres. Under their linearisation hypotheses it is
the stable $J$-image of the linearised family
\cite[(1.3)]{AlexanderFitzpatrick}.} The role of the $J$-homomorphism in multiparameter
bifurcation theory was also studied by Bartsch \cite{BartschJ}. Explicit computations of these
invariants were given by Alexander and Yorke \cite{Alexander}. The prototypical
application is Hopf bifurcation, which can be regarded as a two-parameter problem in
the parameter and the period, and in which the invariant reduces to a crossing number
\cite{AlexanderYorke78}; this point of view eventually led to the theory of
equivariant degrees, see e.g.\ \cite{IzeVignoli}. Fitzpatrick and
Pejsachowicz related bifurcation to the non-orientability of the index bundle
\cite{FiPejsachowiczII}, and Pejsachowicz \cite{JacoboTMNAI,JacoboTMNAII} introduced
an index of bifurcation $\beta(f)=J(\operatorname{Ind}L)$, the image of the index
bundle of the linearisation under Atiyah's generalised $J$-homomorphism. This index
does not require singular parameters to be isolated, and for elliptic boundary value
problems it can be computed by the Atiyah--Singer family index theorem from an
explicit integral of the principal symbol, which yields concrete bifurcation criteria
\cite{JacoboTMNAI}. Related global
approaches are due to Fitzpatrick, Massab\`o and Pejsachowicz \cite{FMP83} and Ize,
Massab\`o, Pejsachowicz and Vignoli \cite{IMPV85}\convchange{. Bartsch
\cite{Bartsch88} introduced a global index for bifurcation of fixed
points. His construction in stable cohomotopy for semilinear Fredholm
families \cite[Sect.~5.3]{Bartsch91} allows a compact set of
bifurcation points that need not be isolated}.

In this paper we consider families $u-K_zu+g(z,u)=0$ on a real Banach space $E$,
parametrised by the closed ball $D^n$, $n\ge2$, where the operators $K_z$ are compact
(see Appendix~\ref{app:extension} for an extension to non-compact operators)
and $g$ is a higher-order term which is only required to be $C^1$ near the trivial
branch, but need not be compact,
and introduce a bifurcation invariant which combines the advantages of \ize{the
approaches of Ize and Pejsachowicz}. Assuming that the part of the spectra of the operators $K_z$ that is
connected to $1$ does not reach $0$, we isolate it by an $LS$-neighbourhood, choose a frame of the corresponding real
spectral subspaces, and apply Whitehead's unstable $J$-homomorphism
\cite{Whitehead42} to the matrix family that represents $I_E-K_z$ on the boundary
sphere $S^{n-1}$. This yields an element $J(K,\mathbf{u})\in\pi_{n+k-1}(S^k)$, where
$k$ is the total algebraic multiplicity of the eigenvalues in the
$LS$-neighbourhood. In contrast to
Pejsachowicz's index, the invariant is unstable and thus in general finer. \convchange{Our construction uses the spectral subspaces directly and also
applies to non-isolated singular sets. If $z_0$ is the only singular
parameter, the class is the $(k-\ell)$-fold suspension of the unstable
class of Ize's reduced linearisation, with compatible choices of
orientations, where $\ell=\dim\ker(I_E-K_{z_0})$
(see Section~\ref{sec-stable}).} Our main
results are that $J(K,\mathbf{u})\ne0$ implies bifurcation
(Theorem~\ref{thm-main}), and even the existence of a continuum of solutions branching
off the trivial branch (Theorem~\ref{thm-mainIII}), and that, conversely, \rev{for a single singular parameter with semisimple eigenvalue $1$,}
\rev{matching spectral and algebraic multiplicities and suitable dimensions,} the vanishing of $J(K,\mathbf{u})$ allows for a nonlinearity without
bifurcation (Theorem~\ref{thm-mainII}).
\smallpert{This nonlinearity can have an arbitrarily small global Lipschitz
constant in the state variable, uniformly in the parameter.}

Previous computations of several-parameter bifurcation invariants concern either
their stable versions, as in the integral formulas of Pejsachowicz
\cite{JacoboTMNAI}, or isolated singular points, where one passes to the
Lyapunov--Schmidt reduction \cite{IzeDiss,Alexander}. \convchange{In the cases described below we compute the unstable invariant
directly from the spectral matrix family, without a Lyapunov--Schmidt
reduction at a singular point.} For $n=3$ it always vanishes. For $n=k$ even, its
Hopf invariant \rev{equals, up to sign, the degree} of the first column of the boundary matrix family;
in particular, for two parameters and a two-dimensional spectral subspace,
$J(K,\mathbf{u})=\pm d\,\eta$, where $\eta$ is the Hopf map and $d$ is a winding
number. The case $n=k$ turns out to be the natural several-parameter analogue of
bifurcation from a simple eigenvalue: by the Hurwitz--Radon theorem, a nondegenerate
crossing with $k=n$ is possible precisely for $n\in\rev{\{2,4,8\}}$, and the invariant is
\rev{then given, up to sign and torsion, by} the Hopf maps arising from the complex numbers, the quaternions and the
octonions. In the stable range $k\ge n+1$, Bott periodicity and \rev{the computation of}
the image of $J$ \rev{\cite{Adams,Quillen}} yield a complete description, in which the invariant is
\rev{determined, for $n$ divisible by four, by the integral} formula of Pejsachowicz \cite[(1.8)]{JacoboTMNAI}. We show that the stabilisation of
$J(K,\mathbf{u})$ \rev{agrees up to sign with Pejsachowicz's index in the setting of Section~\ref{sec-stable}} and, \rev{when there is a single singular parameter}, with the image of the Alexander--Ize invariant. Outside the stable range,
$J(K,\mathbf{u})$ can be strictly finer: for $n=k=2$, it detects the winding number
$d$, whereas its stabilisation only detects $d \bmod 2$.

We emphasise that, although the definition of $J(K,\mathbf{u})$ and the proofs of
our main theorems rely on homotopy theory, their application does not: in the cases
discussed above, the bifurcation criterion reduces to the computation of a winding
number, a degree or an explicit integral of a finite-dimensional matrix family.
Moreover, by homotopy invariance, this matrix family may be replaced by the one of
any family that is connected to the given one by a homotopy which keeps the boundary
values invertible and the relevant part of the spectrum isolated, so that in
applications it is often sufficient to study a simple reference problem. \ize{This applicability was the main motivation for the present work.}

We illustrate our results by coupled critical elliptic systems with drift in
dimension three. Due to non-gradient drift and non-symmetric coupling, these systems
\rev{need not have a} variational structure, and due to the critical growth, the nonlinear remainder
\rev{need not be compact}. We obtain families in which the parity of every path with regular
endpoints is trivial, but bifurcation occurs. \rev{In our complex examples the
linearisation commutes with the $S^1$-action. The full equation has this
symmetry when the nonlinearity is equivariant.} \rev{The} winding numbers which appear are
close relatives of the crossing numbers in Hopf bifurcation \cite{AlexanderYorke78};
the relation between the unstable $J$-homomorphism and equivariant degrees
\cite{IzeVignoli} is an interesting question which we do not pursue here. Moreover,
we obtain a family in which \rev{the restriction to a diameter through
the bifurcation point has only the trivial solution} and in which, for the first
Dirichlet eigenvalue, no straight line through the bifurcation point carries
bifurcation, although the curved projection of the branch does. We also give
an example with a non-isolated singular set and even winding number, which is
invisible to \rev{the stable and pathwise criteria discussed above}, and an example
illustrating the necessary condition. \convchange{The winding number criterion in Proposition~\ref{prop-app}
can be checked directly from the coefficients, even at critical growth.}

The paper is organised as follows. In Section~\ref{section-thm} we state our main
theorems, make the invariant explicit in low dimensions and in the stable range, and
compare it with the invariants of Pejsachowicz and Alexander--Ize. The proofs are
given in Section~3, after recalling some preliminaries on spectral theory in real
Banach spaces, vector bundles and the $J$-homomorphism. Section~\ref{sec:example}
contains the application to coupled critical elliptic systems. Its purpose is to
illustrate the theory in a transparent setting; further applications of our theorems,
including problems in which the unstable invariant is a torsion class and all stable
invariants vanish identically, will be discussed in a forthcoming paper. Appendix~\ref{app:separation} contains a
lemma on the separation of compact sets in the plane, which we use to construct
$LS$-neighbourhoods. In Appendix~\ref{ex-nocircle} we show by an example that our
spectral assumption is strictly weaker than the existence of a circle about $0$ which
avoids all spectra, even after localisation in the parameter space, and in
Appendix~\ref{app:extension} we extend our main theorems to norm-continuous families
of bounded operators whose spectral part connected to $1$ does not meet the essential
spectra.

\section{Krasnosel'skii's Theorem for Several Parameters}\label{section-thm}

\subsection{Three Theorems}
The aim of this section is to introduce the main results of our work. Some technical constructions are introduced only informally at this stage and will be developed in full detail in later sections.\\
Let $D^n$ be the closed unit ball in $\mathbb{R}^n$ for some \rev{$n\geq2$} and let $K=\{K_{z}\}_{z\in D^n}$ be a continuous family of compact operators on the real Banach space $E$. We consider the family of nonlinear operators
\begin{align}\label{G}
G(z,u)=u-K_{z}u+g(z,u),\quad z\in D^n,
\end{align}
where henceforth $g:D^n\times E\rightarrow E$ is a continuous map such that $g(z,0)=0$ for all $z$, the derivatives $Dg_z(u)$  of the maps $g_z:=g(z,\cdot):E\rightarrow E$ exist for all $(z,u)$ in a neighbourhood of $D^n\times\{0\}$ and depend continuously on $(z,u)$ with $Dg_z(0)=0$. Note that in particular $G(z,0)=0$ for all $z\in D^n$. We say that $z^\ast$ is a bifurcation point of the equations \eqref{G} from the trivial branch of solutions if in every neighbourhood of $(z^\ast,0)\in D^n\times E$, there is some $(z,u)$ such that $u\neq 0$ is a solution of $G(z,u)=0$ for the operators \eqref{G}.\\
For the results below, we consider the set
\begin{align}\label{SigmaK}
\Sigma(K):=\bigcup_{z\in D^n}{\sigma(K_z)}\subset\mathbb{C}
\end{align}
of all spectral values of the operators $K_z$, where the spectrum of an operator on a real Banach space is defined by complexification as in Section~\ref{section-RST}, and
we assume that the family $K$ of compact operators satisfies the following conditions:

\begin{enumerate}
 \item[(A1)] $1\notin\sigma(K_{z})$ for all $z\in S^{n-1}=\partial D^n$.
 \item[(A2)] There is some $z_0\in\mathring{D}^n$ such that $1\in\sigma(K_{z_0})$.
 \item[(A3)] The points $0$ and $1$ do not lie in the same connected component of $\Sigma(K)$.
\end{enumerate}
Note firstly that $(A1)$ and $(A2)$ are natural assumptions. $(A1)$ just corresponds to invertible endpoints of $\{I_E-K_z\}_{z\in[0,1]}$ in the one-parameter case. If \rev{$(A1)$ holds and} $(A2)$ does not hold, then $DG_z(0)$ is invertible for all $z\in D^n$ and \rev{the implicit function theorem with continuous parameters excludes bifurcation under the stated assumptions on $g$}. Assumption $(A3)$ is essentially necessary for our approach. Our invariant is built from a single open set $\Omega\subset\mathbb{C}$, the same for all $z\in D^n$, whose boundary meets none of the spectra $\sigma(K_z)$. The corresponding spectral projections then depend continuously on $z$, and their ranges form the vector bundle on which the invariant is defined. As $\partial\Omega$ does not meet $\Sigma(K)$, every connected component of $\Sigma(K)$ lies either inside or outside $\Omega$, and so $\Omega$ contains the whole component of $1$ as soon as it contains $1$. If $E$ is infinite-dimensional, then $0\in\sigma(K_z)$ for all $z$, and the ranges are finite-dimensional only if $0\notin\Omega$: every spectral projection $P$ of $K_z$ for a spectral set $\Delta\ni0$ has infinite rank, since the restriction of $K_z$ to the invariant subspace $\ker P$ is compact and, as its spectrum $\sigma(K_z)\setminus\Delta$ does not contain $0$, invertible, so that $\ker P$ is finite-dimensional. Thus a common spectral set of the required kind exists if and only if $0$ and $1$ lie in different components of $\Sigma(K)$, which is $(A3)$; that $(A3)$ is also sufficient is shown in Lemmas~\ref{lem:clopen} and~\ref{lem:Omega} below. A simple sufficient condition for $(A3)$ is that there is some $r\in(0,1)$ such that no $K_z$ has an eigenvalue of modulus $r$, since then the component of $1$ is contained in $\{\lambda\in\mathbb{C}:|\lambda|>r\}$. This circle condition holds, in particular, after localisation to a small ball around an isolated singular parameter $z_0$: as $0$ is the only possible accumulation point of $\sigma(K_{z_0})$, there is some $r\in(0,1)$ such that $K_{z_0}$ has no eigenvalue of modulus $r$, and by spectral stability the same holds for all $K_{z'}$ with $z'$ sufficiently close to $z_0$. Appendix~\ref{ex-nocircle} shows that $(A3)$ is strictly weaker than the circle condition, even after localisation in the parameter space. Finally, compactness of the operators $K_z$ is only needed to obtain spectral projections of finite rank; in Appendix~\ref{app:extension} we show that it can be replaced by the assumption that the component of $1$ in $\Sigma(K)$ does not meet the essential spectra of the operators $K_z$.\\
We now begin to introduce first concepts for our work below.

\begin{definition}\label{defi-LSN}
Let $K=\{K_z\}_{z\in D^n}$ be a continuous family of compact operators on the real Banach space $E$ with $1\in\Sigma(K)$. We call a bounded open neighbourhood $\Omega\subset\mathbb{C}$ of $1$ an \textit{$LS$-neighbourhood} for the family $K$ if
 
 \begin{itemize}
 \item $\Omega$ is invariant under complex conjugation, i.e. symmetric about the real axis,
 \item $\Omega$ contains the connected component of $1$ in the set $\Sigma(K)$ in \eqref{SigmaK},
 and its closure is disjoint from every other connected component of this set.
 \item $\partial\Omega$ is a finite number of non-intersecting closed rectifiable Jordan curves.
 \end{itemize}
\end{definition} 
We show below in Lemma \ref{lem:Omega}, that $LS$-neighbourhoods always exist under our assumptions $(A1)$-$(A3)$. Note that $\Omega\cap\Sigma(K)$ is the connected component of $1$ in $\Sigma(K)$, which does not contain $0$ by $(A3)$, so that $\Omega\cap\sigma(K_z)$ consists of isolated eigenvalues of finite type only. Moreover, the number $k\in\mathbb{N}$ of $\Omega\cap\sigma(K_z)$ including multiplicities is constant for $z\in D^n$ and uniquely determined by the family $K$. Henceforth, we call this number the \textit{spectral multiplicity} of the $LS$-neighbourhood. Note that the spectral multiplicity actually is uniquely determined by the family $K$, but we explicitly refer to the $LS$-neighbourhood to avoid any confusion with the multiplicity of eigenvalues of operators $K_z$ in the family $K$.\\
Let now $\Omega$ be an $LS$-neighbourhood for the family $K$. The spectral multiplicity of $\Omega$ is the (constant) dimension $k$ of the spaces
\begin{align}\label{U}
U_{z}=\bigoplus_{\lambda\in\Omega\cap\sigma(K_z)}\ker\bigl((\lambda I_{E^{\mathbb C}}-K_z^{\mathbb C})^{m(\lambda;z)}\bigr),
\end{align}
where $m(\lambda;z)$ is the smallest natural number such that $\ker\bigl((\lambda I_{E^{\mathbb C}}-K_z^{\mathbb C})^{m(\lambda;z)}\bigr)=\ker\bigl((\lambda I_{E^{\mathbb C}}-K_z^{\mathbb C})^{m(\lambda;z)+1}\bigr)$, or equivalently, the length of the longest Jordan chain of the eigenvalue $\lambda\in\Omega$ of \rev{$K_z^{\mathbb C}$}.\\
Note that $U_{z}$ is in general a subspace of the complexified 
space $E^\mathbb{C}=\{u+iv:\, u,v\in E\}$. However, $U_{z}$ is invariant under complex conjugation as $\Omega$ is symmetric about the real axis, and so there is a uniquely determined finite dimensional subspace $V_{z}\subset E$ of (real) dimension $k$ such that $U_{z}=V_{z}+i V_{z}$. The space $V_z$ is usually called the \textit{real form} of $U_z$. It is invariant under the operator $K_z$ and thus under $I_E-K_z$ as well.   

\begin{definition}
Let $K=\{K_z\}_{z\in D^n}$ be a continuous family of compact operators on the real Banach space $E$ and $\Omega\subset\mathbb{C}$ an $LS$-neighbourhood of $K$ of spectral multiplicity $k$. Let $V_z\subset E$, $z\in D^n$, be the real forms of the selected spectral subspaces \eqref{U}. We call an ordered family $\mathbf{u}=(u_1,\ldots,u_k)$ of continuous maps $u_i:D^n\rightarrow E$, $1\leq i\leq k$, an \textit{LS-frame} of the family $\{K_{z}\}_{z\in D^n}$  if $\spann\{u_1(z),\ldots,u_k(z)\}=V_{z}$ for all $z\in D^n$.
\end{definition}
The prefix $LS$ shall indicate that we are interested in the spectra of the operators $K_z$ near $1\in\mathbb{C}$, as in the classical Leray-Schauder degree when applied to linear compact perturbations of the identity. We shall show below that $LS$-frames indeed exist under our assumptions $(A1)$-$(A3)$. Finally, any $LS$-frame $\mathbf{u}=(u_1,\ldots,u_k)$ yields a family of matrices 
\[\mathcal{M}(K,\mathbf{u})_{z}\in\Mat(k,\mathbb{R}),\quad z\in D^n,\]
that represent the restriction of the operators $I_E-K_{z}$ to the invariant subspaces $V_{z}$ with respect to the basis given by the $LS$-frame. Note that, as $1$ is in the interior of the $LS$ neighbourhood $\Omega$, $\mathcal{M}(K,\mathbf{u})_{z}$ is invertible if and only if $1\notin\sigma(K_z)$.\\
By $(A1)$, the matrices $\mathcal{M}(K,\mathbf{u})_{z}$ are invertible for $z\in S^{n-1}=\partial D^n$. Thus when restricting the family $\mathcal{M}(K,\mathbf{u})$ to $S^{n-1}$, we obtain a map $\mathcal{M}(K,\mathbf{u})\mid_{S^{n-1}}:S^{n-1}\rightarrow\GL(k,\mathbb{R})$ and thus an element in the set $[S^{n-1},\GL(k,\mathbb{R})]$ of all homotopy classes of maps from the sphere $S^{n-1}$ into $\GL(k,\mathbb{R})$. The latter space consists of the two connected components 
\[\GL^\pm(k,\mathbb{R})=\{A\in\GL(k,\mathbb{R})|\, \pm\det(A)>0\}\] 
which are homeomorphic \rev{via right multiplication by $D=\diag(-1,1,\ldots,1)$. Since $S^{n-1}$ is connected, the determinant has constant sign on the boundary. If it is negative, we multiply the boundary matrices on the right by $D$. This gives a class in $[S^{n-1},\GL^+(k,\mathbb{R})]$.} This set has a group structure and is isomorphic to the homotopy group $\pi_{n-1}(\SO(k))$ of the special orthogonal group. In summary, our matrix family $\{\mathcal{M}(K,\mathbf{u})\}_{z\in D^n}$ yields a class in $\pi_{n-1}(\SO(k))$ and \rev{below we recall} the latter groups and \rev{Whitehead's} $J$-homomorphisms $J^k_{n-1}:\pi_{n-1}(\SO(k))\rightarrow \pi_{n+k-1}(S^k)$ from which we finally obtain an element 
\[J(K,\mathbf{u}):=\rev{\widehat J^k_{n-1}}(\mathcal{M}(K,\mathbf{u})\mid_{S^{n-1}})\in\pi_{n+k-1}(S^k) \]
in the homotopy groups of the spheres\rev{, where the hat denotes the extension of $J^k_{n-1}$ to families of invertible matrices described in the preceding lines, i.e.\ normalisation of the sign of the determinant and retraction onto $\SO(k)$; see \eqref{J} for the precise definition}. We are now ready to state the main result of this paper.

\begin{theorem}\label{thm-main}
Let the family $K$ of compact operators satisfy $(A1)$, $(A2)$ and $(A3)$, and let $\mathbf{u}=(u_1,\ldots,u_k)$ be an LS-frame for $K$. If
\begin{align}\label{bifcond}
J(K,\mathbf{u})\neq 0\in\pi_{n+k-1}(S^k),
\end{align}
then there is a bifurcation point in the interior of $D^n$ for the equation
\[G(z,u)=0,\quad z\in D^n,\, u\in E.\] 
\end{theorem} 
Let us recall that the spectral multiplicity $k$ is uniquely determined by the operator family $K$ through the associated $LS$-neighborhood. Moreover, as we will see below, \eqref{bifcond} is independent of the choice of the $LS$-frame $\mathbf{u}=(u_1,\ldots,u_k)$ in $J(K,\mathbf{u})$. Actually, $J(K,\mathbf{u})$ turns out to be independent of $\mathbf{u}$ if $k\geq n+1$, and in the remaining cases $J(K,\mathbf{u})$ can at most yield two different elements in $\pi_{n+k-1}(S^k)$ when $\mathbf{u}$ ranges over all $LS$-frames for $K$.\\
Throughout this paper, we restrict attention to the case $n\geq 2$. The case $n=1$ is excluded deliberately, as the disconnectedness of $S^0$ necessitates several minor adjustments to the arguments. While these modifications do not affect the underlying ideas, the case $n=1$ is treated separately in \cite{SkiWa1}, where we also establish the existence of a continuum of solutions, that is, a nonempty compact connected set, branching off the trivial branch $D^n\times\{0\}$. Correspondingly, we can strengthen the conclusion of Theorem \ref{thm-main} as follows.

\begin{theorem}\label{thm-mainIII}
Under the hypotheses of Theorem \ref{thm-main}, consider 
\[
 \mathcal S=\{(z,u)\in D^n\times E:G(z,u)=0,\ u\ne0\}
\]
for the equations \eqref{G}. There exist \(z^*\in\mathring{D}^n\), \(\rho_0>0\) and a continuum
\(\mathcal C\subset\overline{\mathcal S}\) such that
\[
 (z^*,0)\in\mathcal C,\qquad
 \mathcal C\cap\{(z,u):\norm u=\rho\}\ne\varnothing
 \quad(0<\rho\le\rho_0).
\]
In particular, the connected component of \(\overline{\mathcal S}\) containing \(\mathcal C\) has the same property.
\end{theorem}
\convchange{Theorem~\ref{thm-mainIII} gives a local continuum. The example
following Theorem~\ref{thm-mainII} shows that its component can be
compact, avoid $\partial D^n\times E$ and meet the trivial branch
at just one point.}

The groups $\pi_{n+k-1}(S^k)$ are notoriously difficult to compute, but in \eqref{bifcond} we actually only need to know the homotopy groups $\pi_{n-1}(\SO(k))$ and the kernel of $J^k_{n-1}$. As kernels of homomorphisms are normal, the factor group $\pi_{n-1}(\SO(k))/\ker(J^k_{n-1})$ is defined and isomorphic to the group $\im(J^k_{n-1})$, which thus is a good starting point for studying \eqref{bifcond}. In the stable range $k\geq n+1$, the homotopy groups and the $J$-homomorphism become independent of $k$. This is indicated by the colour coding in the following table. Note that $\SO(1)=\{1\}$ is a singleton, and thus we only need to consider the case $k\geq 2$.

\begin{table}[ht]
\centering
\small
\renewcommand{\arraystretch}{1.4}
\setlength{\tabcolsep}{4pt}
\begin{tabular}{c|cccccccc}
$n \backslash k$ & $2$ & $3$ & $4$ & $5$ & $6$ & $7$ & $8$ & $9$ \\ \hline
$2$ & $\Z$ & \cellcolor{gray!15}$\Z_2$ & \cellcolor{gray!15}$\Z_2$ & \cellcolor{gray!15}$\Z_2$ & \cellcolor{gray!15}$\Z_2$ & \cellcolor{gray!15}$\Z_2$ & \cellcolor{gray!15}$\Z_2$ & \cellcolor{gray!15}$\Z_2$ \\
$3$ & $0\ (\Z_2)$ & $0\ (\Z_2)$ & \cellcolor{gray!15}$0\ (\Z_2)$ & \cellcolor{gray!15}$0\ (\Z_2)$ & \cellcolor{gray!15}$0\ (\Z_2)$ & \cellcolor{gray!15}$0\ (\Z_2)$ & \cellcolor{gray!15}$0\ (\Z_2)$ & \cellcolor{gray!15}$0\ (\Z_2)$ \\
$4$ & $0\ (\Z_2)$ & $\Z_{12}$ & $\Z\oplus\Z_{12}$ & \cellcolor{gray!15}$\Z_{24}$ & \cellcolor{gray!15}$\Z_{24}$ & \cellcolor{gray!15}$\Z_{24}$ & \cellcolor{gray!15}$\Z_{24}$ & \cellcolor{gray!15}$\Z_{24}$ \\
$5$ & $0\ (\Z_{12})$ & $\Z_2$ & $\Z_2\oplus\Z_2$ & $\Z_2$ & \cellcolor{gray!15}$0$ & \cellcolor{gray!15}$0$ & \cellcolor{gray!15}$0$ & \cellcolor{gray!15}$0$ \\
$6$ & $0\ (\Z_2)$ & $\Z_2$ & $\Z_2\oplus\Z_2$ & $\Z_2$ & $\Z$ & \cellcolor{gray!15}$0$ & \cellcolor{gray!15}$0$ & \cellcolor{gray!15}$0$ \\
$7$ & $0\ (\Z_2)$ & $\Z_3$ & $\Z_{12}\oplus\Z_3\ (\Z_{24}\oplus\Z_3)$ & $0\ (\Z_2)$ & $0\ (\Z_2)$ & $0\ (\Z_2)$ & \cellcolor{gray!15}$0\ (\Z_2)$ & \cellcolor{gray!15}$0\ (\Z_2)$ \\
$8$ & $0\ (\Z_3)$ & $0\ (\Z_{15})$ & $0\ (\Z_{15})$ & $\Z_{30}$ & $\Z_{60}$ & $\Z_{120}$ & $\Z\oplus\Z_{120}$ & \cellcolor{gray!15}$\Z_{240}$ \\
\end{tabular}
\caption{Image of $J^k_{n-1}\colon \pi_{n-1}(SO(k))\to\pi_{n+k-1}(S^k)$. If $J^k_{n-1}$ is not
surjective, the target group $\pi_{n+k-1}(S^k)$ is given in parentheses.
Gray cells: stable range $k\ge n+1$. Cf.\ \cite{Toda} and \cite[Prop.~2.1]{YoshidaIshimoto}; the unstable entries are discussed after Proposition~\ref{prop-Jstable}.}
\label{tab:imJ}
\end{table}

Let us say a few words about localisation in the parameter space. As we have emphasized above, the bifurcation invariant $J(K,\mathbf{u})\in\pi_{n+k-1}(S^k)$ depends on the spectral multiplicity $k$ of the $LS$-neighbourhood $\Omega$ used to define it. Let us now assume that there is some $z_0\in\mathring{D}^n$ such that for some $R>0$ with $D^n(z_0,R):=\{z\in\mathbb{R}^n:|z-z_0|\leq R\}\subset\mathring{D}^n$ we have $1\in\sigma(K_{z})$ for $z\in D^n(z_0,R)$ if and only if $z=z_0$. Let $0<r<1$ be such that $\sigma(K_{z_0})\cap \overline{B}(1,r)=\{1\}$. By stability of spectra, after possibly choosing $R$ smaller, the circle $\partial B(1,r)$ does not meet $\sigma(K_z)$ for $z\in D^n(z_0,R)$. Moreover, the union of the sets $\sigma(K_z)\cap B(1,r)$, $z\in D^n(z_0,R)$, is connected, since a relatively open and closed part of it not containing $1$ would have locally constant, hence constant, total multiplicity, which vanishes at $z=z_0$. Hence the disc $B(1,r)$ is an $LS$-neighbourhood of the family $K$ restricted to $D^n(z_0,R)$. Its spectral multiplicity is the algebraic multiplicity of $1$ as an eigenvalue of $K_{z_0}$, which is lower than or equal to the spectral multiplicity of an $LS$-neighbourhood of the whole family $K$. If we now reparametrise \eqref{G} to
\begin{align}\label{Grep}
u-K_{z_0+Rz}u+g(z_0+Rz,u),\quad z\in D^n,\, u\in E,
\end{align}
then $(A1)$, $(A2)$ and $(A3)$ hold, and Theorem \ref{thm-main} can show that $z_0$ is a bifurcation point if \eqref{bifcond} holds for the rescaled family $\{K_{z_0+Rz}\}_{z\in D^n}$. If the singular parameters are not isolated, localisation need not simplify the spectral situation: in the example of Appendix~\ref{ex-nocircle}, $(A3)$ holds, but the circle condition fails on every disc to which our theorems can be applied after rescaling.\\
Our third theorem shows that, under additional hypotheses, the invariant is complete in the sense of Fitzpatrick and Pejsachowicz \cite{JacoboC1}: if it vanishes, then there is an admissible nonlinearity which eliminates all nontrivial solutions.

\begin{theorem}\label{thm-mainII}
Let $K$ be a family of compact operators for which there is only one $z=z_0\in \mathring{D}^n$ such that $1$ is an eigenvalue of $K_{z}$. \rev{Assume that $1$ is semisimple of algebraic multiplicity $k\geq2$ and that the $LS$-neighbourhood of $K$ has spectral multiplicity $k$.} Moreover, we let the assumptions $(A1)$ and $(A3)$ hold and suppose $n\leq 2k-3$, or $k\in\{2,4,8\}$ and $n\leq 2k-2$, or $k=2$. If 
\begin{align}\label{bifcondII}
J(K,\mathbf{u})= 0\in\pi_{n+k-1}(S^k)
\end{align}
for some $LS$-frame $\mathbf{u}=(u_1,\ldots,u_k)$, then there is a map $g:D^n\times E\rightarrow E$ as in \eqref{G} for which
\[u-K_z u+g(z,u)=0\quad\Longleftrightarrow\quad u=0.\]
In particular, there is no bifurcation point of \eqref{G}.
\smallpert{For every $\varepsilon>0$ and every neighbourhood $U$ of $z_0$ in $D^n$,
one can choose $g$ with jointly continuous derivative $D_ug$ on $D^n\times E$ such that
\[
 g(D^n\times E)\subseteq\ker(I_E-K_{z_0}),\qquad
 g(z,\cdot)=0\ \text{for }z\notin U,\qquad
 \sup_{(z,u)\in D^n\times E}\|D_ug(z,u)\|<\varepsilon.
\]
Thus $g$ is globally Lipschitz in $u$ with a constant less than $\varepsilon$, uniformly in $z$.}
\end{theorem}
Note that here the length of the $LS$-frame in \eqref{bifcondII}, i.e.\ the spectral multiplicity of the $LS$-neighbourhood of $K$, is required to coincide with the multiplicity $k$ of the eigenvalue $1$ of $K_{z_0}$. As explained in the discussion of localisation preceding \eqref{Grep}, this can always be achieved by restricting and rescaling of the bifurcation problem.\\  
\convchange{Theorem~\ref{thm-mainII} combines the extension argument of Ize
\cite[Thms.~1.1, 3.3 and~3.4]{Ize1988} with the approach of Fitzpatrick
and Pejsachowicz \cite{JacoboC1}. Lemma~\ref{lem:finite} allows continuous
dependence of the linearisation on the parameter while retaining joint
continuity of the state derivative of the nonlinearity.}

\smallskip
{\color{conversation}
\noindent\textit{Local bifurcation and the role of semisimplicity.}
We adapt the example in \cite[Remark~4.5]{Ize1988}. For $z\in D^2\subset\mathbb C$
and $(x,y)\in E=\mathbb C^2$ viewed as a real space, put $r^2=|x|^2+|y|^2$ and
\[
 F_z(x,y)=(zx-y+r^2\bar y,\,zy-r^2\bar x),\qquad
 T_z(x,v)=(x,zx+v),\qquad S_z(a,b)=((za+b)/2,-a).
\]
Both $T_z$ and $S_z$ are invertible. The linearisation of
$G_z=S_z\circ F_z\circ T_z$ at zero is $\diag(z^2/2,1)$ and the
remainder is cubic. Thus $K_z=\diag(1-z^2/2,0)$ satisfies
$(A1)$--$(A3)$ with $k=2$. The first block of the linearisation has
winding number two, so $J(K,\mathbf u)=\pm2\eta\ne0$ by
Proposition~\ref{prop-Jnk}(ii). At a nontrivial zero of $F_z$, subtracting
$x$ times the second equation from $y$ times the first gives $y^2=r^4$.
Since $|y|=r^2>0$, the second equation gives
$|z|^2=|x|^2=r^2(1-r^2)$. Hence $r\le1$ and $|z|\le1/2$.
The change of variables $T_z$ is a homeomorphism on each fibre
with continuously varying inverse. Thus the closure of the nontrivial
zero set of $G$ is compact, avoids the parameter boundary and can
meet the trivial branch only at $z=0$. Theorem~\ref{thm-mainIII}
gives a continuum there.

Now consider instead the linearisation of $F_z/2$, namely
$L_z=\frac12\bigl(\begin{smallmatrix}z&-1\\0&z\end{smallmatrix}\bigr)$.
For $K_z=I_E-L_z$ the spectral cluster lies in $|\lambda-1|\le1/2$
and $k=4$, but $\dim_{\mathbb R}\ker L_0=2$. On $|z|=1$ we can contract
the off-diagonal entry to zero and remove the positive factor.
The two rotation loops in the coordinate planes are conjugate in
$\SO(4)$, so their sum in $\pi_1(\SO(4))\cong\mathbb Z/2$ vanishes
and $J(K,\mathbf u)=0$.
Yet for every admissible $g$ the family
$2S_z\circ(L_z+g(z,\cdot))\circ T_z$ has linearisation
$\diag(z^2/2,1)$ and an admissible remainder. By
Theorem~\ref{thm-main} it bifurcates at $0$, and so does the original
family since the transformations are invertible.
This shows why semisimplicity cannot simply be omitted from
Theorem~\ref{thm-mainII}.\par}

\subsection{Explicit Descriptions in Low Dimensions}\label{sec-explicit}
In this section we make the invariant $J(K,\mathbf{u})$ explicit when the number $n$
of parameters is small. It turns out that in these cases $J(K,\mathbf{u})$ can be
read off from elementary data, such as the winding number of a planar curve.

Throughout, $K=\{K_z\}_{z\in D^n}$ is a family as in Definition~\ref{defi-JK},
$\Omega$ is an $LS$-neighbourhood for $K$ with Riesz projections $P_z$ of rank $k$,
and $\mathbf{u}=(u_1,\ldots,u_k)$ is an $LS$-frame. As before, for $z\in S^{n-1}$ we
denote by $\mathcal{M}(K,\mathbf{u})_z\in GL(k,\mathbb{R})$ the matrix of
$(I-K_z)|_{\operatorname{im}P_z}$ with respect to the basis
$\mathbf{u}(z)=(u_1(z),\ldots,u_k(z))$, i.e.
\[
(I-K_z)u_j(z)=\sum_{i=1}^k (\mathcal{M}(K,\mathbf{u})_z)_{ij}\,u_i(z),
\]
so that $J(K,\mathbf{u})=\rev{\widehat J^k_{n-1}(\mathcal{M}(K,\mathbf{u})|_{S^{n-1}})}\in\pi_{n+k-1}(S^k)$
by \rev{Definition~\ref{defi-JK}}. In proofs we abbreviate $\mathcal{M}=\mathcal{M}(K,\mathbf{u})$.
We assume $n\ge2$ and $k\ge2$; recall that $J(K,\mathbf{u})$ is trivially $0$ if
$k=1$. Since $S^{n-1}$ is connected, $\det\mathcal{M}(K,\mathbf{u})$ has constant
sign on $S^{n-1}$. This sign does not depend on the $LS$-frame, since a change of
frame conjugates $\mathcal{M}(K,\mathbf{u})$; if it is negative, we replace
$\mathcal{M}(K,\mathbf{u})$ by $\mathcal{M}(K,\mathbf{u})\diag(-1,1,\ldots,1)$ as in
\eqref{defJ-GLpathcomp}. Hence we may assume that $\det\mathcal{M}(K,\mathbf{u})>0$
on $S^{n-1}$. The Gram--Schmidt retraction $GL^+(k,\mathbb{R})\to\SO(k)$ is a
homotopy equivalence which preserves the direction of the first column and is
homotopic to the polar retraction used in \eqref{J}; we use it to
identify $\pi_{n-1}(GL^+(k,\mathbb{R}))$ with $\pi_{n-1}(\SO(k))$ and regard
$J^k_{n-1}$ as defined on either group.

The first case is quickly settled: for three parameters the invariant always
vanishes.

\begin{proposition}\label{prop-Jn3}
If $n=3$, then $J(K,\mathbf{u})=0$ for every $k$ and every $LS$-frame $\mathbf{u}$.
\end{proposition}

\begin{proof}
This follows from $\pi_2(\SO(k))=0$, which holds for every compact Lie group.
\end{proof}

The most interesting case is that of two parameters and a two-dimensional
selected spectral subspace, where $J(K,\mathbf{u})$ is an element of
$\pi_3(S^2)\cong\mathbb{Z}$. This group is generated by the class
$\eta$ of the Hopf map
\[
S^3\to S^2,\qquad (z_1,z_2)\mapsto[z_1:z_2],
\]
where $S^3\subset\mathbb{C}^2$ and $S^2\cong\mathbb{C}P^1$. The Hopf map is itself an
instance of the $J$-homomorphism: it is the Hopf construction of the multiplication
$S^1\times S^1\to S^1$ of unit complex numbers, and hence $\eta$ is, up to sign, the
image under $J^2_1$ of a generator of $\pi_1(\SO(2))\cong\mathbb{Z}$
\rev{\cite[p.~217]{May}}.

Elements of $\pi_3(S^2)$, and more generally of $\pi_{2k-1}(S^k)$, $k\ge2$, are
measured by the Hopf invariant $H:\pi_{2k-1}(S^k)\to\mathbb{Z}$. It is a
homomorphism, it vanishes for odd $k$, and $H(\eta)=\pm1$; moreover,
$H(g\circ x)=\deg(g)^2H(x)$ for every map $g:S^k\to S^k$. For even $k$, the group
$\pi_{2k-1}(S^k)$ is the direct sum of $\mathbb{Z}$ and a finite group, and
$H\otimes\mathbb{Q}$ is an isomorphism \rev{\cite[Thm.~5.22 and its proof]{HatcherSS}}.
The Hopf invariant can be computed by an integral due to J.H.C.~Whitehead
\rev{\cite{JHCWhitehead}}:
if $f:S^{2k-1}\to S^k$ is smooth and $\omega$ is a $k$-form on $S^k$ with
$\int_{S^k}\omega=1$, then $f^*\omega=d\alpha$ for some $(k-1)$-form $\alpha$ on
$S^{2k-1}$, as $H^k(S^{2k-1})=0$, and, up to a sign convention,
\[
H([f])=\int_{S^{2k-1}}\alpha\wedge d\alpha .
\]
For $J(K,\mathbf{u})$ with $n=k$, this integral over $S^{2k-1}$ reduces to a much
simpler one over $S^{k-1}$. To see this, we consider the first column of
$\mathcal{M}(K,\mathbf{u})$ and set
\[
d(K,\mathbf{u}):=\deg\bigl(\varphi_{\mathbf{u}}\bigr)\in\mathbb{Z},\qquad
\varphi_{\mathbf{u}}:S^{k-1}\to S^{k-1},\quad
\varphi_{\mathbf{u}}(z)=\frac{\mathcal{M}(K,\mathbf{u})_ze_1}
{|\mathcal{M}(K,\mathbf{u})_ze_1|},
\]
which is well defined since $\mathcal{M}(K,\mathbf{u})_z$ is invertible for
$z\in S^{k-1}$. In other words, $d(K,\mathbf{u})$ is the degree of the map given by
the coefficients of $(I-K_z)u_1(z)$ with respect to $\mathbf{u}(z)$. If
$\mathcal{M}(K,\mathbf{u})$ is smooth, then
$d(K,\mathbf{u})=\int_{S^{k-1}}\varphi_{\mathbf{u}}^*\omega_{k-1}$ for the normalised
volume form $\omega_{k-1}$ of $S^{k-1}$. In particular, for $k=2$, writing
$m_{ij}=(\mathcal{M}(K,\mathbf{u})_z)_{ij}$, the integer $d(K,\mathbf{u})$ is the
winding number
\[
d(K,\mathbf{u})=\frac{1}{2\pi}\oint_{S^1}
\frac{m_{11}\,dm_{21}-m_{21}\,dm_{11}}{m_{11}^2+m_{21}^2}.
\]

\begin{proposition}\label{prop-Jnk}
Let $n=k$ be even. Then
\[
H\bigl(J(K,\mathbf{u})\bigr)=\pm\, d(K,\mathbf{u}),
\]
where the sign depends only on the orientation conventions fixed in
Section~\ref{section-mapswk}.
In particular:
\begin{itemize}
 \item[(i)] $J(K,\mathbf{u})$ has infinite order if and only if
 $d(K,\mathbf{u})\neq 0$; in particular, $J(K,\mathbf{u})\neq 0$ whenever
 $d(K,\mathbf{u})\neq 0$.
 \item[(ii)] If $n=k=2$, then $J(K,\mathbf{u})=\pm\,d(K,\mathbf{u})\,\eta$, and hence
 $J(K,\mathbf{u})\neq0$ if and only if the winding number $d(K,\mathbf{u})$ is
 non-zero.
\end{itemize}
\end{proposition}

\begin{proof}
If $\det\mathcal{M}<0$ on $S^{k-1}$, the normalisation by $\diag(-1,1,\ldots,1)$ replaces the first
column by its negative, i.e.\ $\varphi_{\mathbf{u}}$ by its composition with the antipodal map, which
preserves the degree since $k$ is even. Let $f:S^{k-1}\to\SO(k)$ be the Gram--Schmidt retraction of the
normalised family, so that $f(z)e_1=\pm\varphi_{\mathbf{u}}(z)$ with a sign independent of $z$. The map
$\hat f:S^{k-1}\times S^{k-1}\to S^{k-1}$, $\hat f(x,v)=f(x)v$, has bidegree
$(d(K,\mathbf{u}),1)$, as $x\mapsto f(x)e_1$ has degree $d(K,\mathbf{u})$ and
$v\mapsto f(x)v$ is an orientation-preserving isometry. By a classical result of
Hopf, the Hopf construction of a map of bidegree $(a,b)$ has Hopf invariant $\pm ab$
\rev{\cite[p.~217]{May}},
which proves the formula for $H(J(K,\mathbf{u}))$. Assertion (i) follows since
$H\otimes\mathbb{Q}$ is an isomorphism for even $k$, and (ii) follows since
$H:\pi_3(S^2)\to\mathbb{Z}$ is an isomorphism with $H(\eta)=\pm1$.
\end{proof}

Thus, for two parameters and a two-dimensional selected spectral subspace, bifurcation
is detected by a single winding number. This winding number depends on the
orientation of the $LS$-frame: if $\bar{\mathbf{u}}$ is obtained from $\mathbf{u}$ by
replacing $u_2$ with $-u_2$, then
$\mathcal{M}(K,\bar{\mathbf{u}})=A\,\mathcal{M}(K,\mathbf{u})A^{-1}$ with
$A=\operatorname{diag}(1,-1)$, and hence $d(K,\bar{\mathbf{u}})=-d(K,\mathbf{u})$,
i.e.\ $J(K,\bar{\mathbf{u}})=-J(K,\mathbf{u})$. This is consistent with
Lemma~\ref{lem-Jreflection}, since $(-\iota_2)\circ x=x$ for all
$x\in\pi_3(S^2)$ by $H(g\circ x)=\deg(g)^2H(x)$. In particular, the assumption
$k\ge n+1$ in Proposition~\ref{prop-Jframes}(iii) cannot be dropped.

The case $n=k$ is, in a precise sense, the natural multiparameter analogue of
bifurcation from a simple eigenvalue. For $n=1$, the classical situation is that $1$
is an algebraically simple eigenvalue of $K_{z_0}$ which is crossed transversally.
For $n$ parameters, the corresponding nondegeneracy condition requires that $1$ is a
semisimple eigenvalue of $K_{z_0}$ \rev{and that the map}
\begin{equation}\label{eq-intrinsic}
 \mathbb{R}^n\ni v\longmapsto P_{z_0}\,\partial_vK_{z_0}|_{\operatorname{im}P_{z_0}}
 \in\mathcal{L}(\operatorname{im}P_{z_0})
\end{equation}
takes invertible values for all $v\neq0$. This requires an $n$-dimensional linear
space of $k\times k$ matrices all of whose non-zero elements are invertible. By the
Hurwitz--Radon theorem \rev{\cite{ALP}},
such a space exists if and only if $n\le\rho(k)$, where $\rho$ is the Radon--Hurwitz
function, and $\rho(k)=k$ holds precisely for $k\in\{1,2,4,8\}$. Thus $n=k$ is the
smallest multiplicity for which a nondegenerate crossing with $n$ parameters is
possible if and only if $n\in\{1,2,4,8\}$, and the model examples are given by the
multiplication in $\mathbb{R}$, $\mathbb{C}$, the quaternions $\mathbb{H}$ and the
octonions $\mathbb{O}$; compare also \cite[Cor.~3.3.3]{JacoboTMNAI} and
\rev{\cite{Alexander}}.
In this situation the invariant is as simple as possible.

\begin{corollary}\label{cor-nondeg}
Let $n=k$, and suppose that $z_0\in\mathring{D}^n$ is the only parameter with
$1\in\sigma(K_{z_0})$, that $z\mapsto K_z$ is continuously differentiable near $z_0$,
that $1$ is a semisimple eigenvalue of $K_{z_0}$, and that the map
\eqref{eq-intrinsic} takes invertible values for all $v\ne0$. Then
\rev{$n\in\{2,4,8\}$}, $d(K,\mathbf{u})=\pm1$, and the class
$J(K,\mathbf{u})$ has Hopf invariant $\pm1$. In particular, $J(K,\mathbf{u})\neq0$,
and $J(K,\mathbf{u})=\pm\eta$ if $n=k=2$.
\end{corollary}

\begin{proof}
The first assertion was explained above. \rev{We first show that the full spectral subspace at $z_0$ is the kernel of $L_{z_0}$, where $L_z=I-K_z$. Write $P_0=P_{z_0}$ and $V=\im P_0$. Near $z_0$ the projections $P_z$ are $C^1$ in $z$, and $P_z|_V:V\to\im P_z$ and $P_0|_{\im P_z}:\im P_z\to V$ are isomorphisms. Hence}
{\color{revision}
\[
 N(z):=P_0 L_zP_z|_V:V\longrightarrow V
\]
}
\rev{is invertible for $z\ne z_0$ sufficiently close to $z_0$. Differentiating $P_z^2=P_z$ gives $P_0(\partial_v P_{z_0})P_0=0$. Since $L_{z_0}$ commutes with $P_0$, it follows that}
{\color{revision}
\[
 DN(z_0)[v]=-P_0\,\partial_vK_{z_0}|_V .
\]
}
\rev{Fix $0\ne x_0\in\ker L_{z_0}\subset V$. By \eqref{eq-intrinsic}, the linear map $v\mapsto DN(z_0)[v]x_0$ is injective, hence an isomorphism as $n=k$. The implicit function theorem applied to $N(z)x=0$ gives a solution $z=z(x)$ near $z_0$ for every $x$ in a neighbourhood of $x_0$ disjoint from zero. Invertibility away from $z_0$ forces $z(x)=z_0$. Thus $N(z_0)=L_{z_0}|_V$ vanishes on an open subset of $V$ and hence on all of $V$.}

Near $z_0$, the frame
$z\mapsto(P_zu_1(z_0),\ldots,P_zu_k(z_0))$ is continuously differentiable, since
$z\mapsto K_z$ and hence $z\mapsto P_z$ are, and on a small ball around $z_0$ it
differs from $\mathbf{u}$ by a continuous family of invertible matrices. As the
assertions concern $d(K,\mathbf{u})$ only up to sign, we may use this frame in the
following computation. Since $(I-K_{z_0})P_{z_0}=0$ and
$P_{z_0}(I-K_{z_0})=0$, differentiating
$\mathcal{M}_z=\mathbf{u}(z)^{-1}P_z(I-K_z)P_z\,\mathbf{u}(z)$ at $z_0$, where
$\mathbf{u}(z)$ is regarded as an isomorphism
$\mathbb{R}^k\to\operatorname{im}P_z$ \rev{in this local frame}, gives
\[
 D\mathcal{M}_{z_0}(v)=-\,\mathbf{u}(z_0)^{-1}\,P_{z_0}\,\partial_vK_{z_0}\,
 \mathbf{u}(z_0),\qquad v\in\mathbb{R}^n,
\]
which is invertible for $v\neq0$ by assumption. As $\mathcal{M}_{z_0}=0$, we have
$\varepsilon^{-1}\mathcal{M}_{z_0+\varepsilon v}\to D\mathcal{M}_{z_0}(v)$ uniformly
in $v\in S^{n-1}$ as $\varepsilon\to0$. Hence, for small $\varepsilon>0$, the map
$v\mapsto\mathcal{M}_{z_0+\varepsilon v}$ is homotopic in $GL(k,\mathbb{R})$ to
$v\mapsto D\mathcal{M}_{z_0}(v)$ on $S^{n-1}$. Since $z_0$ is the only singular
parameter, the restriction of $\mathcal{M}$ to $\partial D^n$ is in turn homotopic to
its restriction to the small sphere around $z_0$. The map
$v\mapsto D\mathcal{M}_{z_0}(v)e_1$ is linear and injective, hence a linear
isomorphism of $\mathbb{R}^n$, so that $d(K,\mathbf{u})=\pm1$. The remaining
assertions follow from Proposition~\ref{prop-Jnk}.
\end{proof}

For $n=k\in\{2,4,8\}$ the classes $J(K,\mathbf{u})$ in Corollary~\ref{cor-nondeg}
are thus, up to sign and elements of finite order, the classes of the Hopf maps
$S^3\to S^2$, $S^7\to S^4$ and $S^{15}\to S^8$, which arise from the multiplication
in $\mathbb{C}$, $\mathbb{H}$ and $\mathbb{O}$. By Adams' theorem on the Hopf
invariant one \rev{\cite{AdamsHopf}},
these are the only dimensions in which classes of Hopf invariant one exist.

If the selected spectral subspace is larger, $k\ge3$, two parameters only lead to a
$\mathbb{Z}/2$-valued invariant, which no longer depends on the frame.

\begin{proposition}\label{prop-Jn2}
Let $n=2$ and $k\ge3$. Then $J^k_1:\pi_1(\SO(k))\cong\mathbb{Z}/2\to
\pi_{k+1}(S^k)\cong\mathbb{Z}/2$ is an isomorphism mapping the generator to
$\Sigma^{k-2}\eta$. Hence $J(K,\mathbf{u})\neq0$ if and only if the loop
$\mathcal{M}(K,\mathbf{u})$ is non-trivial in $\pi_1(GL^+(k,\mathbb{R}))$, and
$J(K,\mathbf{u})$ does not depend on the choice of the $LS$-frame $\mathbf{u}$. In
particular, if $\mathcal{M}(K,\mathbf{u})$ is homotopic to
$\operatorname{diag}(R,I_{k-2})$ for a loop $R:S^1\to GL^+(2,\mathbb{R})$, then
\[
J(K,\mathbf{u})=\bigl(\operatorname{wind}(Re_1)\bmod 2\bigr)\,\Sigma^{k-2}\eta .
\]
\end{proposition}

\begin{proof}
The stabilisation $(i_{k-2})_*:\pi_1(\SO(2))\to\pi_1(\SO(k))$ is surjective, and by
Lemma~\ref{lem-Jstab} and Proposition~\ref{prop-Jnk}(ii),
\[
J^k_1\bigl((i_{k-2})_*[R]\bigr)=\Sigma^{k-2}J^2_1([R])
=\pm\operatorname{wind}(Re_1)\,\Sigma^{k-2}\eta .
\]
By the Freudenthal suspension theorem, $\Sigma:\pi_3(S^2)\to\pi_4(S^3)$ is
surjective and $\Sigma:\pi_{k+1}(S^k)\to\pi_{k+2}(S^{k+1})$ is an isomorphism for
$k\ge3$, so that $\Sigma^{k-2}\eta$ generates $\pi_{k+1}(S^k)\cong\mathbb{Z}/2$. This
shows all claims except the independence of $\mathbf{u}$, which follows from
Proposition~\ref{prop-Jframes}(iii) as $k\ge n+1$.
\end{proof}

In practice, whether the loop $\mathcal{M}(K,\mathbf{u})$ is non-trivial in
$\pi_1(GL^+(k,\mathbb{R}))\cong\mathbb{Z}/2$ can be decided by lifting its
Gram--Schmidt retraction to $\operatorname{Spin}(k)$: the loop is non-trivial if and
only if the lift is not closed. For $k=3$ this amounts to lifting along the double
cover $S^3\to\SO(3)$ by unit quaternions and checking whether \rev{the lift $q$ satisfies $q(1)=-q(0)$, i.e.\ $q(1)=-1$ if $q(0)=1$}.

\subsection{The Stable Range and Comparison with Known Invariants}\label{sec-stable}
We keep the notation of Section~\ref{sec-explicit}. The difference between
Propositions~\ref{prop-Jnk} and~\ref{prop-Jn2} reflects a general phenomenon: once
the dimension $k$ of the selected spectral subspace is large compared with the number
$n$ of parameters, $J(K,\mathbf{u})$ no longer depends on $k$ and can be described
completely. In this section we make this precise and relate $J(K,\mathbf{u})$ to the
bifurcation invariants of Pejsachowicz and of Alexander and Ize.

\paragraph{Stable and unstable range.}
The inclusion $i:\SO(k)\to\SO(k+1)$, $A\mapsto\operatorname{diag}(A,1)$, induces an
isomorphism $i_*:\pi_{n-1}(\SO(k))\to\pi_{n-1}(\SO(k+1))$ for $k\ge n+1$ and an
epimorphism for $k=n$, as follows from the exact homotopy sequence of the fibration
$\SO(k)\to\SO(k+1)\to S^k$. Likewise, by the Freudenthal suspension theorem,
$\Sigma:\pi_{n+k-1}(S^k)\to\pi_{n+k}(S^{k+1})$ is an isomorphism for $k\ge n+1$ and
an epimorphism for $k=n$. By Lemma~\ref{lem-Jstab} these maps are compatible with
$J$, i.e.\ $J^{k+1}_{n-1}\circ i_*=\Sigma\circ J^k_{n-1}$. Hence, for $k\ge n+1$, the
homomorphism $J^k_{n-1}$ coincides, up to the canonical isomorphisms, with the stable
$J$-homomorphism
\[
J:\pi_{n-1}(\SO)\longrightarrow\pi^s_{n-1},\qquad
\SO=\textstyle\bigcup_{k}\SO(k),
\]
and we may regard $J(K,\mathbf{u})$ as the element
$E^\infty J(K,\mathbf{u})\in\pi^s_{n-1}$, where
$E^\infty:\pi_{n+k-1}(S^k)\to\pi^s_{n-1}$ denotes stabilisation. In this form
$J(K,\mathbf{u})$ no longer depends on $k$, and by
Proposition~\ref{prop-Jframes}(iii) it does not depend on the choice of the
$LS$-frame either. We call $k\ge n+1$ the \emph{stable range}.

In the unstable range $k\le n$, the invariant $J(K,\mathbf{u})$ may carry more
information than its stabilisation. For instance, $E^\infty\eta$ generates
$\pi^s_1\cong\mathbb{Z}/2$, so that for $n=k=2$ the stabilisation
$E^\infty J(K,\mathbf{u})$ only records $d(K,\mathbf{u})\bmod 2$, whereas
$J(K,\mathbf{u})$ itself determines $d(K,\mathbf{u})$ up to sign by
Proposition~\ref{prop-Jnk}(ii).

\paragraph{A complete description in the stable range.}
In the stable range, $J(K,\mathbf{u})$ is determined by the stable homotopy class of
$\mathcal{M}(K,\mathbf{u})$ in $\pi_{n-1}(\SO)\cong\widetilde{KO}(S^n)$, and the
image of the stable $J$-homomorphism \rev{follows from Adams' work and the proof of the Adams conjecture}
\rev{\cite{Adams,Quillen}}.
To state the result, let $B_{2s}$ denote the Bernoulli numbers, normalised by
$B_2=\tfrac16$, $B_4=-\tfrac1{30}$, $B_6=\tfrac1{42}$, let $m_s$ be the denominator
of $B_{2s}/4s$, so that $m_1=24$, $m_2=240$, $m_3=504$, and put
\[
\mu(4s):=\begin{cases} m_s,& s\ \text{even},\\ 2m_s,& s\ \text{odd}.\end{cases}
\]
For $n=4s$ we define
\[
\delta(K,\mathbf{u}):=(-1)^{s+1}\frac{(2s-1)!}{(2\pi)^{2s}(4s-1)!}
\int_{S^{4s-1}}\operatorname{tr}\Bigl[\bigl(\mathcal{M}(K,\mathbf{u})^{-1}\,
d\mathcal{M}(K,\mathbf{u})\bigr)^{4s-1}\Bigr],
\]
where $\mathcal{M}(K,\mathbf{u})$ is replaced, if necessary, by a smooth map
$S^{4s-1}\to GL(k,\mathbb{R})$ homotopic to it, and powers of the matrix-valued
one-form $\mathcal{M}^{-1}d\mathcal{M}$ are taken with respect to the wedge product.
The integral depends only on the homotopy class of $\mathcal{M}(K,\mathbf{u})$, it
does not change under stabilisation
$\mathcal{M}\mapsto\operatorname{diag}(\mathcal{M},1)$, and $\delta(K,\mathbf{u})$ is
the degree of the complexification of the vector bundle over $S^{4s}$ obtained by
clutching with $\mathcal{M}(K,\mathbf{u})$; in particular
$\delta(K,\mathbf{u})\in\mathbb{Z}$ \cite[(4.26), (4.29)]{JacoboTMNAI}. This integral
formula is due to Pejsachowicz, who used it in \cite[(1.8)]{JacoboTMNAI} to define the
degree of an isolated singular point.

\begin{proposition}\label{prop-Jstable}
Let $k\ge n+1$.
\begin{itemize}
 \item[(i)] If $n\equiv3,5,6,7\bmod 8$, then $J(K,\mathbf{u})=0$.
 \item[(ii)] If $n\equiv1,2\bmod 8$, then $J(K,\mathbf{u})\ne0$ if and only if
 the determinant-normalised class $\Phi(\mathcal{M}(K,\mathbf{u})|_{S^{n-1}})$ from \eqref{defJ-GLpathcomp} is the non-trivial element of
 $\pi_{n-1}(GL^+(k,\mathbb{R}))\cong\mathbb{Z}/2$.
 \item[(iii)] If $n=4s$, then
 \[
 J(K,\mathbf{u})=0\quad\Longleftrightarrow\quad \mu(n)\mid\delta(K,\mathbf{u}).
 \]
\end{itemize}
\end{proposition}

\begin{proof}
As explained above, in the stable range $J(K,\mathbf{u})$ corresponds to the image of
$[\mathcal{M}]\in\pi_{n-1}(\SO)$ under the stable $J$-homomorphism. Under the
clutching isomorphism $\pi_{n-1}(\SO)\cong\widetilde{KO}(S^n)$, the latter
corresponds to Atiyah's homomorphism $J:\widetilde{KO}(S^n)\to J(S^n)$, where $J(S^n)$
is identified with the image of the stable $J$-homomorphism
\cite[Sect.~3.3]{JacoboTMNAI}. By Bott periodicity \cite{Hus}, $\widetilde{KO}(S^n)=0$ for
$n\equiv3,5,6,7\bmod8$, which gives (i). For $n\equiv1,2\bmod 8$ we have
$\widetilde{KO}(S^n)\cong J(S^n)\cong\mathbb{Z}/2$, so that $J$ is an isomorphism,
which gives (ii). For $n=4s$ we have $\widetilde{KO}(S^{4s})\cong\mathbb{Z}$ and
$J(S^{4s})\cong\mathbb{Z}/m_s$, and $J$ is surjective. Let $\xi$ be the bundle
obtained by clutching with $\mathcal{M}$, and let $d(\xi)\in\mathbb{Z}$ be its degree
with respect to the generator of $\widetilde{KO}(S^{4s})$ fixed in
\cite[(4.20)]{JacoboTMNAI}. Then $J(\xi)=0$ if and only if $m_s\mid d(\xi)$, and by
\cite[(4.21)]{JacoboTMNAI} the degree of the complexification of $\xi$, which is
$\delta(K,\mathbf{u})$, equals $d(\xi)$ if $s$ is even and $2d(\xi)$ if $s$ is odd.
This gives (iii).
\end{proof}

Proposition~\ref{prop-Jn2} is the case $n=2$ of
Proposition~\ref{prop-Jstable}(ii), and Proposition~\ref{prop-Jn3} is consistent
with (i). For $n=4$ and $k\ge5$, Proposition~\ref{prop-Jstable}(iii) states that
$J(K,\mathbf{u})=0$ if and only if $48\mid\delta(K,\mathbf{u})$; here
$\delta(K,\mathbf{u})$ coincides up to sign with the first Pontryagin number of the
clutching bundle, which is even.

\paragraph{The unstable entries of Table~\ref{tab:imJ}.}
The target groups are taken from \cite{Toda}. For $k=2$ and $n\ge3$ the image vanishes as
$\pi_{n-1}(\SO(2))=0$, and the row $n=3$ is Proposition~\ref{prop-Jn3}. For $n\ge4$ and
$k\in\{n-2,n-1,n\}$ the images are given in \cite[Prop.~2.1]{YoshidaIshimoto}. For
$(n,k)=(8,3),(8,4)$ they vanish, as the source groups are $2$-groups and the targets have order
$15$. For $(6,3)$, $(7,3)$ and $(7,4)$ one uses the splitting $\SO(4)\cong S^3\times\SO(3)$ given by
the quaternionic section of $\SO(4)\to S^3$, Lemma~\ref{lem-Jstab}, the relation
$J(\alpha\circ\beta)=J(\alpha)\circ\Sigma^k\beta$ for maps $\beta$ of spheres, and Toda's
composition results \cite{Toda}. Finally, for $(8,5)$ twice an element of $\pi_7(\SO(6))$ with
$J$-image of order $60$ \cite[Prop.~2.1]{YoshidaIshimoto} lifts to $\pi_7(\SO(5))$, as
$\pi_7(S^5)\cong\mathbb{Z}/2$, and by Lemma~\ref{lem-Jstab} the $J$-image of the lift has order $30$.

\paragraph{Comparison with Pejsachowicz and Alexander--Ize.}
In \cite{JacoboTMNAI}, Pejsachowicz assigns a local index of bifurcation
\rev{$\beta_\Lambda(f,U)=J\bigl(\operatorname{Ind}_\Lambda(L,U)\bigr)\in J(\Lambda)$} to a family $f$ of
$C^1$-Fredholm maps of index $0$ with \rev{a Kuiper target space and a} trivial branch, whose linearisation $L$ along
the trivial branch is singular only on a compact subset of $U$. Here
\rev{$U$ is open in a finite connected CW-complex $\Lambda$ and
$\operatorname{Ind}_\Lambda(L,U)=q^*\operatorname{Ind}_c(L,U)$, where
$q:\Lambda\to U^+$ collapses $\Lambda\setminus U$ to infinity.}
$\rev{\operatorname{Ind}_c(L,U)}\in\widetilde{KO}(U^+)$ is the local index bundle and $J$ is
Atiyah's generalised $J$-homomorphism, so that $\beta(f,U)$ depends on $f$ only
through $L$. \rev{For general $E$ we use $\beta$ for the same topological
class without invoking the bifurcation theorem for Kuiper spaces.}

\rev{Fix $\Lambda=(\mathring D^n)^+\cong S^n$, also for smaller open sets,
and write $\beta$ for $\beta_\Lambda$. For $U=\mathring D^n$ the collapse
map is the identity. On a common small ball about zero the maps $f_z=G_z$
are Fredholm of index zero by openness, joint continuity of $D_uG$ and
compactness of $D^n$.} We apply this to $L_z=I-K_z$ and $U=\mathring{D}^n$, so that
$U^+\cong S^n$, and identify $J(S^n)$ with the image of the stable $J$-homomorphism
as above. Then
\begin{equation}\label{eq:beta-vs-J}
 \beta(f,U)=\pm\,E^\infty J(K,\mathbf{u}),
\end{equation}
where the sign depends only on orientation conventions. Indeed,
$\rev{\operatorname{Ind}_c(L,U)}$ may be computed from any finite-dimensional subbundle that
is transversal to $L$ \cite[Sect.~3.1 and App.~A]{JacoboTMNAI}, see also \cite{indbundleIch}. Since $P_z$ commutes
with $L_z$ and $L_z$ is invertible on $\ker P_z$, the bundle $\operatorname{im}P$ is
such a subbundle, with $L_z^{-1}(\operatorname{im}P_z)=\operatorname{im}P_z$. Hence
$\rev{\operatorname{Ind}_c(L,U)}$ is represented by the compactly supported triple
$\bigl(\operatorname{im}P,\operatorname{im}P,L|_{\operatorname{im}P}\bigr)$. The
$LS$-frame $\mathbf{u}$ trivialises both bundles at once, and the triple becomes the
clutching of $\mathcal{M}(K,\mathbf{u})$ along $S^{n-1}$, which gives
\eqref{eq:beta-vs-J}. Note that \eqref{eq:beta-vs-J} does not require $1$ to be an
eigenvalue of $K_z$ for only one parameter value, and that in the stable range
$J(K,\mathbf{u})$ and $\beta(f,U)$ determine each other.

If $z_0$ is the only parameter with $1\in\sigma(K_{z_0})$ \rev{and $E$ is a Kuiper space}, then
$\beta(f,U)=j(\gamma_f)$ by \cite[Thm.~1.3.1, (B6)]{JacoboTMNAI}, where
$\gamma_f\in\pi_{n-1}(GL(\infty))$ is the stable bifurcation invariant of Alexander
\cite{AlexanderI} and Ize \cite{IzeDiss}, and $j$ is the stable $J$-homomorphism.
\rev{The stable classes can be compared directly for any $E$.} Ize \cite{IzeDiss} uses
the linearisation $R:S^{n-1}\to GL(\ell,\mathbb{R})$ of the Lyapunov--Schmidt
reduction, where $\ell=\dim\ker(I-K_{z_0})$, and by
\cite[Prop.~3.3.4]{JacoboTMNAI} \rev{the stable class of $R$ is $\gamma_f$ with compatible orientations.}
\rev{On a small sphere about $z_0$, the boundary class of $\mathcal M$
is unchanged by radial deformation. The complementary block of $L_z$ on
$\ker P_z$ is invertible. Splitting the domain and range of
$\mathcal M_{z_0}$ according to its kernel and image gives
$\mathcal M_z=\bigl(\begin{smallmatrix}A&B\\ C&D\end{smallmatrix}\bigr)$
with $D$ invertible on the small ball. Block elimination reduces this
matrix to $\diag(A-BD^{-1}C,D)$. The first block is the reduced
linearisation $R$, the triangular factors contract to the identity and
$D$ extends invertibly over the ball. If $\ell=k$, $R$ is already the
whole matrix in these coordinates. Thus the classes agree after
stabilisation and $E^\infty J(K,\mathbf{u})=\pm j(\gamma_f)$.}
\rev{When $4\mid n$, the fact that} $\delta$ only depends on
the stable class \rev{implies that} the integer $\delta(K,\mathbf{u})$ in
Proposition~\ref{prop-Jstable}(iii) coincides up to sign with the degree of the
isolated singular point $z_0$ in \cite[(1.8)]{JacoboTMNAI}, which is computed there
from $R$. \convchange{The block elimination also gives the unstable relation.
On the small sphere, the invertible block contracts to a constant
and the triangular factors contract to the identity. After determinant
normalisation the constant changes of coordinates contribute at most
a conjugation. Indeed, for a normalised family $M$ and constant
factors $A,B$ with $\det(AB)>0$, we have
$AMB=(AMA^{-1})(AB)$ and $AB$ contracts to the identity. Thus, for $k>\ell$, Lemmas~\ref{lem-Jstab}
and~\ref{lem-Jreflection} give
\[
 J(K,\mathbf u)=\Sigma^{k-\ell}J^\ell_{n-1}([R]).
\]
For $k=\ell$ the classes agree with compatible orientations, with the
change of orientation described in Proposition~\ref{prop-Jframes}(i).
Here $[R]$ denotes the normalised boundary class. If $m$ is the algebraic
multiplicity of $1$ at $z_0$, then $\ell\le m\le k$. After localisation
to a sufficiently small ball and selection of the component of $1$
for the restricted family, the new spectral multiplicity is $m$.
Thus semisimplicity gives agreement with Ize's unstable class
\cite{Ize1988} for this localised family. Before localisation one
must still account for the $k-m$ additional directions.
If $m>\ell$, suspension can lead to a loss of information.
In particular, the non-vanishing of $J(K,\mathbf u)$ implies
the non-vanishing of Ize's reduced invariant, whereas the
converse need not hold, as shown by the example following
Theorem~\ref{thm-mainII}. Thus, even in the isolated case,
the two invariants are not equivalent as bifurcation criteria. If $\ell=1$, both classes vanish
because $\SO(1)$ is trivial. The construction of $J(K,\mathbf u)$
also covers non-isolated singular sets, as in
Example~\ref{ex-app-circle}, where no reduction at a single point
describes the entire set.}


\section{Proofs}

\subsection{Preliminaries}

\subsubsection{Spectral Theory in Real Banach Spaces}\label{section-RST}
The aim of this subsection is to recall some well-known facts about spectral
projections and spectral subspaces of operators, in particular of compact operators,
on real Banach spaces. Since spectral theory requires complex scalars, we work with
complexifications.

Let $(E,\|\cdot\|)$ be a real Banach space. Its complexification is the complex
vector space $E^\mathbb{C}:=\{u+iv\mid u,v\in E\}$, i.e.\ $E\times E$ with
componentwise addition and with multiplication by complex scalars given by
$(a+ib)(u+iv)=(au-bv)+i(av+bu)$, endowed with the norm
\[
\|u+iv\|_{\mathbb{C}}:=\sup_{\theta\in[0,2\pi]}\|u\cos\theta-v\sin\theta\|.
\]
We regard $E$ as the real subspace $\{u+i0\mid u\in E\}$ of $E^\mathbb{C}$. Complex
conjugation $\overline{u+iv}:=u-iv$ is a conjugate-linear bijection of
$E^\mathbb{C}$ whose fixed points are precisely the elements of $E$. One checks that
$\|\cdot\|_\mathbb{C}$ is a norm on the complex vector space $E^\mathbb{C}$ which
satisfies
\[
\|u\|_\mathbb{C}=\|u\|,\qquad \|\overline{w}\|_\mathbb{C}=\|w\|_\mathbb{C},\qquad
\max\{\|u\|,\|v\|\}\leq\|u+iv\|_\mathbb{C}\leq \|u\|+\|v\|
\]
for $u,v\in E$ and $w\in E^\mathbb{C}$. In particular, $\|\cdot\|_\mathbb{C}$ is
equivalent to the product norm on $E\times E$, and hence
$(E^\mathbb{C},\|\cdot\|_\mathbb{C})$ is a complex Banach space.

If $F$ is another real Banach space, every $T\in\mathcal{L}(E,F)$ extends uniquely to
a complex linear operator $T^\mathbb{C}\in\mathcal{L}(E^\mathbb{C},F^\mathbb{C})$,
namely $T^\mathbb{C}(u+iv)=Tu+iTv$, and $\|T^\mathbb{C}\|=\|T\|$. Every
$A\in\mathcal{L}(E^\mathbb{C},F^\mathbb{C})$ can be written uniquely as
$A=T^\mathbb{C}+iS^\mathbb{C}$ with $S,T\in\mathcal{L}(E,F)$, where $T$ and $S$ are
determined by $Tu+iSu=A(u+i0)$, $u\in E$. Setting
$\overline{A}:=T^\mathbb{C}-iS^\mathbb{C}$, we have
$\overline{A}w=\overline{A\overline{w}}$ for $w\in E^\mathbb{C}$, so that
$A\mapsto\overline{A}$ is a conjugate-linear isometry of
$\mathcal{L}(E^\mathbb{C},F^\mathbb{C})$ onto itself, and
$\overline{AB}=\overline{A}\,\overline{B}$ whenever the product is defined. Clearly,
$A=T^\mathbb{C}$ for some $T\in\mathcal{L}(E,F)$ if and only if $\overline{A}=A$.
Finally, since $\|\cdot\|_\mathbb{C}$ is equivalent to the product norm, $T$ is
compact if and only if $T^\mathbb{C}$ is compact, i.e.\ $T\in\mathcal{K}(E,F)$ if
and only if $T^\mathbb{C}\in\mathcal{K}(E^\mathbb{C},F^\mathbb{C})$.

For $T\in\mathcal{L}(E)$ we define the spectrum of $T$ as
$\sigma(T):=\sigma(T^\mathbb{C})\subset\mathbb{C}$. As
$\overline{\lambda I_{E^\mathbb{C}}-T^\mathbb{C}}
=\overline{\lambda}I_{E^\mathbb{C}}-T^\mathbb{C}$ and an operator $A$ is invertible
if and only if $\overline{A}$ is, the spectrum is symmetric with respect to the real
axis, i.e.\ $\overline{\lambda}\in\sigma(T)$ if and only if $\lambda\in\sigma(T)$.
Moreover, for $\lambda\in\mathbb{R}$ we have $\lambda\notin\sigma(T)$ if and only if
$\lambda I_E-T$ is invertible in $\mathcal{L}(E)$, since the inverse of
$\lambda I_{E^\mathbb{C}}-T^\mathbb{C}$ is invariant under conjugation.

Let $\Delta\subset\sigma(T)$ be a spectral set, i.e.\ a subset which is both open
and closed in $\sigma(T)$, and assume that $\Delta$ is symmetric, i.e.\
$\overline{\Delta}:=\{\overline{\lambda}\mid\lambda\in\Delta\}=\Delta$. Let
$U\subset\mathbb{C}$ be a bounded open set whose boundary $\Gamma$ consists of
finitely many rectifiable Jordan curves, positively oriented with respect to $U$,
such that $\Gamma\cap\sigma(T)=\emptyset$ and $\sigma(T)\cap U=\Delta$. Then the
spectral projection
\[
P_{\Delta}(T^\mathbb{C})
:=\frac{1}{2\pi i}\int_{\Gamma}(z I_{E^\mathbb{C}}-T^\mathbb{C})^{-1}\,dz
\]
is a projection in $E^\mathbb{C}$ which commutes with $T^\mathbb{C}$ and does not
depend on the choice of $U$ \rev{\cite[\S I.2, Thm.~2.2]{Gohberg}}.
Since conjugation maps $(zI_{E^\mathbb{C}}-T^\mathbb{C})^{-1}$ to
$(\overline{z}I_{E^\mathbb{C}}-T^\mathbb{C})^{-1}$ and reverses the orientation of
$\Gamma$, we obtain
$\overline{P_{\Delta}(T^\mathbb{C})}=P_{\overline{\Delta}}(T^\mathbb{C})
=P_{\Delta}(T^\mathbb{C})$. Hence there is a unique $P_\Delta(T)\in\mathcal{L}(E)$
such that $P_\Delta(T)^\mathbb{C}=P_{\Delta}(T^\mathbb{C})$. As complexification is
compatible with products, $P_\Delta(T)$ is a projection in $E$ which commutes with
$T$, and
\begin{align}\label{imageproj}
\im(P_{\Delta}(T^\mathbb{C}))=\im(P_{\Delta}(T))+i\, \im(P_{\Delta}(T)).
\end{align}

Let now $K\in\mathcal{K}(E)$ be compact. By the classical Riesz--Schauder theory,
$\sigma(K)$ is at most countable with $0$ as the only possible accumulation point,
and every $\lambda\in\sigma(K)\setminus\{0\}$ is an isolated eigenvalue of
$K^\mathbb{C}$ of finite algebraic multiplicity, i.e.\ its generalised eigenspace
$\im(P_{\{\lambda\}}(K^\mathbb{C}))$ is finite-dimensional. Since conjugation maps
$\ker((\lambda I_{E^\mathbb{C}}-K^\mathbb{C})^m)$ conjugate-linearly and bijectively
onto $\ker((\overline{\lambda} I_{E^\mathbb{C}}-K^\mathbb{C})^m)$ for every
$m\in\mathbb{N}$, the non-real eigenvalues of $K$ occur in pairs
$\lambda,\overline{\lambda}$ of equal algebraic multiplicity.

Let $\mu_1,\ldots,\mu_r$ be non-real and $\mu_{r+1},\ldots,\mu_s$ non-zero real eigenvalues of $K$
such that the numbers $\mu_1,\overline{\mu_1},\ldots,\mu_r,\overline{\mu_r}$,
$\mu_{r+1},\ldots,\mu_s$ are pairwise distinct, and let $\Delta$ be the set of the remaining points of
$\sigma(K)$. Then $\Delta$ is a symmetric spectral set, and the corresponding
spectral projections of $K^\mathbb{C}$ are mutually annihilating and sum to the
identity \rev{\cite[\S I.2, Thm.~2.2 and Cor.~2.3]{Gohberg}}, which yields the decomposition
\begin{align*}
E^\mathbb{C}=\im(P_{\Delta}(K^\mathbb{C}))
\oplus\bigoplus^r_{j=1}\im(P_{\{\mu_j,\overline{\mu_j}\}}(K^\mathbb{C}))
\oplus\bigoplus^s_{j=r+1}\im(P_{\{\mu_j\}}(K^\mathbb{C})).
\end{align*}
By uniqueness of the real operators with given complexification, the same relations
hold for the real projections, and we obtain the decomposition
\begin{align}\label{RST-decompCompl}
E=\im(P_{\Delta}(K))\oplus\bigoplus^r_{j=1}\im(P_{\{\mu_j,\overline{\mu_j}\}}(K))
\oplus\bigoplus^s_{j=r+1}\im(P_{\{\mu_j\}}(K))
\end{align}
into subspaces which are invariant under $K$. For $r+1\leq j\leq s$, the space
$\im(P_{\{\mu_j\}}(K))$ is the generalised eigenspace of $K$ for the real eigenvalue
$\mu_j$, see \eqref{RST-transversalII} below.

For a non-real eigenvalue $\mu=\mu_j$, $1\le j\le r$, let
$G:=\im(P_{\{\mu\}}(K^\mathbb{C}))$ be the generalised eigenspace of $K^\mathbb{C}$
for $\mu$. Then
$\im(P_{\{\mu,\overline{\mu}\}}(K^\mathbb{C}))=G\oplus\overline{G}$, and
\begin{align}\label{RST-genEigcom}
\im(P_{\{\mu,\overline{\mu}\}}(K))=\{\operatorname{Re}w\mid w\in G\}
=\{u\in E\mid u+iv\in G\ \text{for some}\ v\in E\}.
\end{align}
Indeed, an element $x\in G\oplus\overline{G}$, $x=w+w'$ with $w\in G$,
$w'\in\overline{G}$, is real if and only if $w'=\overline{w}$, i.e.\
$x=2\operatorname{Re}w$. Moreover, the $\mathbb{R}$-linear map
$G\to\im(P_{\{\mu,\overline{\mu}\}}(K))$, $w\mapsto\operatorname{Re}w$, is injective,
since $\operatorname{Re}w=0$ implies $\overline{w}=-w\in G\cap\overline{G}=\{0\}$.
Consequently, the real dimension of $\im(P_{\{\mu,\overline{\mu}\}}(K))$ is twice the
complex dimension of $G$, i.e.\ twice the algebraic multiplicity of $\mu$. Finally,
since $(\mu I-K^\mathbb{C})(\overline{\mu} I-K^\mathbb{C})$ is the complexification of
$K^2-2\operatorname{Re}(\mu)K+|\mu|^2I_E$, we also have
\[
\im(P_{\{\mu,\overline{\mu}\}}(K))
=\ker\bigl((K^2-2\operatorname{Re}(\mu)K+|\mu|^2I_E)^m\bigr)
\]
for all sufficiently large $m\in\mathbb{N}$.

Finally, let $\lambda\in\sigma(K)\cap(\mathbb{R}\setminus\{0\})$. As $K$ is compact,
there is a smallest $\nu\in\mathbb{N}$, the Riesz index of $\lambda$, such that
\begin{align}\label{RST-transversal}
E=\ker((\lambda I_E-K)^m)\oplus\im((\lambda I_E-K)^m)
\end{align}
for all $m\ge\nu$ \rev{\cite[\S II.2, p.~30, and \S II.3]{Gohberg}},
and for these $m$
\begin{align}\label{RST-transversalII}
\begin{split}
\im(P_{\{\lambda\}}(K))&=\ker((\lambda I_E-K)^m),\\
\im(I_E-P_{\{\lambda\}}(K))&=\im((\lambda I_E-K)^m).
\end{split}
\end{align}
Note that $I_E-P_{\{\lambda\}}(K)=P_{\sigma(K)\setminus\{\lambda\}}(K)$.


\subsubsection{Vector Bundles and Projections}\label{sect-vectorbundles}
We consider vector bundles as ranges of continuous families of projections as
e.g., in \cite[Prop. 1.7.5]{Park}. To be more precise, we consider vector bundles
over a compact Hausdorff space $\Lambda$ as subsets of the form
\[
E=\{(\lambda,u)\in\Lambda\times\mathbb{R}^d:\, u\in R(P_\lambda)\}
 \subset\Lambda\times\mathbb{R}^d
\]
of the topological space $\Lambda\times\mathbb{R}^d$ for some
$d\in\mathbb{N}_0:=\mathbb{N}\cup\{0\}$, where
$P:\Lambda\rightarrow\Mat(d,\mathbb{R})$ is a continuous family of idempotent
matrices, i.e., projections on $\mathbb{R}^d$. We denote by $E_\lambda=R(P_\lambda)$
the fibre over a point $\lambda\in\Lambda$, which is a linear subspace of
$\mathbb{R}^d$. If $\Lambda$ is connected, the dimension $\dim(E_\lambda)$ does not
depend on $\lambda$ and is called the dimension of the bundle $E$. Note that $E$ is
a closed subset of $\Lambda\times\R^d$. Throughout, $|\cdot|$ denotes the Euclidean
norm on $\R^d$ and $\norm{\cdot}$ the associated operator norm.

When $P$ is a constant family and $R(P_\lambda)=V\subset\R^d$, $\lambda\in \Lambda$,
we shorten notation by denoting the product $\Lambda\times V$ by $\Theta(V)$. Note
that in particular $\Theta(\R^d)$ is the bundle obtained from the family
$P_\lambda=I_d$, $\lambda\in\Lambda$. We say that a vector bundle $F$ with family of
projections $\tilde{P}:\Lambda\rightarrow\Mat(d,\mathbb{R})$ is a subbundle of $E$
if $R(\tilde{P}_\lambda)\subset R(P_\lambda)$ for all $\lambda\in\Lambda$, i.e.,
each fibre $F_\lambda$ is a linear subspace of $E_\lambda$.

If $E,F$ are two vector bundles over $\Lambda$, then a continuous map
$h:E\rightarrow F$ is called a bundle homomorphism if it preserves fibres (i.e.,
$h(E_\lambda)\subset F_\lambda$, $\lambda\in\Lambda$) and
$h_\lambda:=h|_{E_\lambda}:E_\lambda\rightarrow F_\lambda$ is linear for all
$\lambda\in\Lambda$. As usual, a bijective homomorphism whose inverse is continuous
is called an isomorphism, and $E$ and $F$ are called isomorphic, $E\cong F$, if
there is an isomorphism between them.

\begin{lemma}\label{lem:iso-fibrewise}
A bundle homomorphism $h:E\to F$ is an isomorphism if and only if
$h_\lambda:E_\lambda\to F_\lambda$ is an isomorphism for every $\lambda\in\Lambda$.
\end{lemma}

\begin{proof}
Only the continuity of $g:=h^{-1}$ needs proof. \rev{If all fibres are zero, this is immediate. Otherwise the unit sphere bundle}
$S(E)=\{(\lambda,u)\in E:|u|=1\}$ \rev{is nonempty and compact}, being closed in
$\Lambda\times S^{d-1}$. Since $h$ is continuous and nonvanishing on $S(E)$,
$c:=\min_{S(E)}|h|>0$, and by linearity $|h(\lambda,u)|\ge c|u|$ on $E$. For $r>0$
put $E_r=\{(\lambda,u)\in E:|u|\le r\}$, which is compact, and
$F^r=\{(\lambda,v)\in F:|v|<r\}$, which is open in $F$. Then
$g(F^r)\subset E_{r/c}$. As a continuous bijection from the compact space
$E_{r/c}$ onto the Hausdorff space $h(E_{r/c})$, the map $h|_{E_{r/c}}$ is a
homeomorphism, so $g|_{F^r}=(h|_{E_{r/c}})^{-1}|_{F^r}$ is continuous. Since the
open sets $F^r$, $r>0$, cover $F$, the map $g$ is continuous.
\end{proof}

A vector bundle $E$ of dimension $k$ is called trivial if it is isomorphic to the
product bundle $\Theta(\R^k)$, and an isomorphism $\tau:E\to\Theta(\R^k)$ is called
a trivialisation of $E$. Trivialisations can be described by frames: a frame of $E$
is a $k$-tuple $\mathbf u=(u_1,\dots,u_k)$ of continuous maps
$u_i:\Lambda\to\R^d$ such that $u_1(\lambda),\dots,u_k(\lambda)$ is a basis of
$E_\lambda$ for every $\lambda\in\Lambda$.

\begin{lemma}\label{lem:frames}
A vector bundle $E$ of dimension $k$ is trivial if and only if it admits a frame.
More precisely, for every frame $\mathbf u$ of $E$ the map
\[
 h_{\mathbf u}:\Theta(\R^k)\to E,\qquad
 h_{\mathbf u}(\lambda,v)=\Bigl(\lambda,\sum_{i=1}^k v_iu_i(\lambda)\Bigr),
\]
is an isomorphism, and conversely every isomorphism $h:\Theta(\R^k)\to E$ is of this
form for the frame $u_i(\lambda)=h_\lambda(e_i)$, $1\le i\le k$, where
$e_1,\dots,e_k$ denotes the standard basis of $\R^k$.
\end{lemma}

\begin{proof}
The map $h_{\mathbf u}$ is clearly continuous, fibre preserving and fibrewise linear,
and $(h_{\mathbf u})_\lambda$ is an isomorphism since $\mathbf u(\lambda)$ is a basis
of $E_\lambda$. Hence $h_{\mathbf u}$ is an isomorphism by
Lemma~\ref{lem:iso-fibrewise}. Conversely, if $h:\Theta(\R^k)\to E$ is an
isomorphism, then $\lambda\mapsto h_\lambda(e_i)$ is continuous as the composition
of $\lambda\mapsto(\lambda,e_i)$ with $h$ followed by the projection onto $\R^d$;
moreover, $h_\lambda(e_1),\dots,h_\lambda(e_k)$ is a basis of $E_\lambda$, and
$h=h_{\mathbf u}$ by linearity.
\end{proof}

The following stability property is the main tool for showing that bundles are
isomorphic.

\begin{lemma}\label{lem:close-projections}
Let $E$ and $F$ be vector bundles over $\Lambda$ given by continuous families of
projections $P,Q:\Lambda\to\Mat(d,\R)$. If $\norm{P_\lambda-Q_\lambda}<1$ for all
$\lambda\in\Lambda$, then $E\cong F$.
\end{lemma}

\begin{proof}
Define $h:E\to F$ by $h(\lambda,u)=(\lambda,Q_\lambda u)$, which is a bundle
homomorphism. If $u\in E_\lambda$ and $Q_\lambda u=0$, then
$u=P_\lambda u-Q_\lambda u$ and hence
$|u|\le\norm{P_\lambda-Q_\lambda}\,|u|$, which forces $u=0$. Thus $h_\lambda$ is
injective and $\dim E_\lambda\le\dim F_\lambda$. Interchanging the roles of $P$ and
$Q$ gives $\dim F_\lambda\le\dim E_\lambda$, so that every $h_\lambda$ is an
isomorphism, and $h$ is an isomorphism by Lemma~\ref{lem:iso-fibrewise}.
\end{proof}

\begin{proposition}\label{prop:homotopy-bundles}
Let $P:[0,1]\times\Lambda\to\Mat(d,\R)$ be a continuous family of projections, and
let $E^t$ denote the bundle over $\Lambda$ given by $P_{t,\cdot}$, $t\in[0,1]$. Then
$E^0\cong E^1$.
\end{proposition}

\begin{proof}
The function $(s,t,\lambda)\mapsto\norm{P_{s,\lambda}-P_{t,\lambda}}$ is continuous
on the compact space $[0,1]^2\times\Lambda$ and vanishes on
$\{s=t\}$. Hence the open set where it is smaller than $1$ contains
$\{(t,t)\}\times\Lambda$ for every $t\in[0,1]$, and by compactness of $\Lambda$ (tube
lemma) and of $[0,1]$ there is a $\delta>0$ such that
$\norm{P_{s,\lambda}-P_{t,\lambda}}<1$ for all $\lambda\in\Lambda$ whenever
$|s-t|<\delta$. Choosing $0=t_0<t_1<\dots<t_N=1$ with $t_{j}-t_{j-1}<\delta$,
Lemma~\ref{lem:close-projections} yields
$E^{t_0}\cong E^{t_1}\cong\dots\cong E^{t_N}$.
\end{proof}

\begin{corollary}\label{cor:contractible-trivial}
Every vector bundle over a contractible compact Hausdorff space $\Lambda$ is trivial.
In particular, every vector bundle over $D^n$ admits a frame.
\end{corollary}

\begin{proof}
Let $E$ be given by $P:\Lambda\to\Mat(d,\R)$, and let
$H:[0,1]\times\Lambda\to\Lambda$ be a homotopy with $H(0,\lambda)=\lambda_0$ and
$H(1,\lambda)=\lambda$ for some $\lambda_0\in\Lambda$. Then
$(t,\lambda)\mapsto P_{H(t,\lambda)}$ is a continuous family of projections, and by
Proposition~\ref{prop:homotopy-bundles} the bundle $E$, which corresponds to $t=1$,
is isomorphic to the bundle corresponding to $t=0$, which is
$\Theta(V)$ with $V=R(P_{\lambda_0})$. Since $\Lambda$ is connected, $E$ has dimension
$k=\dim V$, and any isomorphism $V\to\R^k$ induces an isomorphism
$\Theta(V)\cong\Theta(\R^k)$. The second assertion follows from
Lemma~\ref{lem:frames}.
\end{proof}

\subsubsection{Homotopy Groups and the J-Homomorphism}\label{section-mapswk}
The aim of this subsection is to recap the definition of the homotopy groups $\pi_m(X,x_0)$, $m\in\mathbb{N}$, of a topological space $X$ and a given basepoint $x_0$, as well as the construction of Whitehead's $J$-homomorphism $J^k_m:\pi_m(\SO(k),I_k)\rightarrow \pi_{m+k}(S^k,s_0)$ for some fixed base point $s_0\in S^k$.\\
We let $[S^m,X]$ denote the homotopy classes of all continuous maps $f:S^m\rightarrow X$, i.e. we identify $f,g:S^m\rightarrow X$ if there is a continuous map $H:[0,1]\times S^m\rightarrow X$ such that $H(0,\cdot)=f$ and $H(1,\cdot)=g$. If $s_0\in S^m$ and $x_0\in X$ are points, we might require the maps $f,g$ and every $H(t,\cdot):S^m\rightarrow X$ to map $s_0$ to $x_0$, and the set of homotopy classes under this more restrictive assumption usually is denoted by $\pi_m(X,x_0)$. Actually, the latter set is a group whose isomorphism type does not depend on the choice of $s_0$ and $x_0$ as long as $X$ is path-connected. We do not want to recall the definition of the group product of $\pi_m(X,x_0)$, but note that $\pi_m(X,x_0)$ is isomorphic to $[S^m,X]$ for $m\geq 1$ if $X$ is \rev{a path-connected topological group} and the group structure on $[S^m,X]$ is given by the pointwise group product in $X$ (cf., e.g., \cite[Prop.~4A.2 and Example~4A.3]{Hatcher}). Indeed, a free homotopy $f_t$ between based maps into a topological group with base point the identity gives the based homotopy $x\mapsto f_t(x)f_t(s_0)^{-1}$.\\
Let us next recall Whitehead's J-homomorphism
$J^k_m:\pi_m(\SO(k),I_k)\rightarrow\pi_{m+k}(S^k,s_0)$, following
\cite[\S 4.1]{Hatcher2}. Let $f:(S^m,x_0)\rightarrow(\SO(k),I_k)$ represent
a class in $\pi_m(\SO(k),I_k)$ and set
$\hat f:S^m\times S^{k-1}\rightarrow S^{k-1}$, $\hat f(x,v)=f(x)v$.
We write points of the join $S^m\ast S^{k-1}$ as $[x,v,t]$, $t\in[0,1]$,
where $[x,v,0]$ does not depend on $v$ and $[x,v,1]$ does not depend on $x$,
and points of the (unreduced) suspension $\Sigma S^{k-1}$ as $[w,t]$, where
$t=0$ and $t=1$ correspond to the south and the north pole, respectively.
The Hopf construction yields
\[
H(\hat f):S^m\ast S^{k-1}\rightarrow\Sigma S^{k-1},\qquad
[x,v,t]\mapsto[f(x)v,t].
\]
This map sends the entire subspace $S^{k-1}=\{[x,v,t]\in S^m\ast S^{k-1}:\,t=1\}\subset S^m\ast S^{k-1}$
to the north pole, which we take as base point $s_0$. Hence $H(\hat f)$ is
based with respect to any $v_0\in S^{k-1}\subset S^m\ast S^{k-1}$ and $s_0$.
Moreover, any homotopy $f_s$ induces a homotopy $H(\hat f_s)$ which is based
in the same sense, so that
\[
J^k_m([f]):=[H(\hat f)]\in\pi_{m+k}(S^k,s_0)
\]
is well defined, where $S^m\ast S^{k-1}$ and $\Sigma S^{k-1}$ are identified
with $S^{m+k}$ and $S^k$ as in \eqref{eq:PhiPsi} below. By
\cite[Prop.~4.1]{Hatcher2}, $J^k_m$ is a homomorphism.

The following alternative description is often more convenient. Let
\[
S^{m+k}=\partial(D^{m+1}\times D^k)=(S^m\times D^k)\cup(D^{m+1}\times S^{k-1}),
\qquad S^k=D^k/S^{k-1},
\]
where $s_0\in S^k$ is the point to which $S^{k-1}$ is collapsed. We define
$g_f:S^{m+k}\rightarrow S^k$ by
\[
g_f(x,y)=[f(x)y]\quad\text{for }(x,y)\in S^m\times D^k,\qquad
g_f(D^{m+1}\times S^{k-1})=s_0 .
\]
Since $f(x)$ is orthogonal, it maps $S^{k-1}$ to itself, so both definitions
agree on $(S^m\times D^k)\cap(D^{m+1}\times S^{k-1})=S^m\times S^{k-1}$, and
$g_f$ is continuous. It is based with respect to any point of
$D^{m+1}\times S^{k-1}$, and homotopies $f_s$ induce based homotopies
$g_{f_s}$. Both descriptions agree: the homeomorphism $\Phi$ and the based
homotopy equivalence $\Psi$ (which collapses the contractible upper cone)
given by
\begin{equation}\label{eq:PhiPsi}
\Phi[x,v,t]=\begin{cases}(x,2tv),&t\le\frac12,\\((2-2t)x,v),&t\ge\frac12,\end{cases}
\qquad
\Psi[w,t]=\begin{cases}[2tw],&t\le\frac12,\\ s_0,&t\ge\frac12,\end{cases}
\end{equation}
satisfy $g_f\circ\Phi=\Psi\circ H(\hat f)$. Hence $[g_f]=J^k_m([f])$, without
any sign ambiguity; signs only enter when comparing with conventions for the
orientations of $\partial(D^{m+1}\times D^k)$ and $D^k/S^{k-1}$.

Throughout, $n\ge 2$ and \rev{$k\ge1$}. For $\ell\geq 0$ let
\[
i_\ell \colon \SO(k)\longrightarrow \SO(k+\ell), \qquad
A\longmapsto
\begin{pmatrix} A&0\\ 0&I_\ell \end{pmatrix}
\]
denote the stabilization map, and let
$\Sigma^\ell:\pi_{n+k-1}(S^k)\to\pi_{n+k+\ell-1}(S^{k+\ell})$,
$[g]\mapsto[g\wedge\mathrm{id}_{S^\ell}]$, be the iterated suspension, where
$S^{k+\ell}=S^k\wedge S^\ell$. Note that the new coordinates are added last
both in $i_\ell$ and in $\Sigma^\ell$; suspending from the left instead
would introduce the sign $(-1)^{\ell(n-1)}$ below.

\begin{lemma}\label{lem-Jstab}
For every $\alpha\in\pi_{n-1}(\SO(k))$,
$$J_{n-1}^{k+\ell}\bigl((i_\ell)_*\alpha\bigr)=\Sigma^\ell J_{n-1}^k(\alpha),$$
i.e.\ the diagram
\[
\begin{CD}
\pi_{n-1}(\SO(k)) @>{J_{n-1}^k}>> \pi_{n+k-1}(S^k)\\
@V{(i_\ell)_*}VV @VV{\Sigma^\ell}V\\
\pi_{n-1}(\SO(k+\ell)) @>{J_{n-1}^{k+\ell}}>> \pi_{n+k+\ell-1}(S^{k+\ell})
\end{CD}
\]
commutes.
\end{lemma}

\begin{proof}
For $\ell=0$ there is nothing to prove, so let $\ell>0$. Let $\alpha=[f]$ and $E:=D^n\times D^k$, so that
$S^{n+k-1}=\partial E$, and identify $D^{k+\ell}$ with $D^k\times D^\ell$ by the radial homeomorphism from
the Euclidean unit ball onto the unit ball of the norm $\max\{|y|,|y'|\}$, $(y,y')\in\R^k\times\R^\ell$,
which is $\SO(k)\times\SO(\ell)$-equivariant. Then
$g_{i_\ell f}(x,y,z)=g_f(x,y)\wedge[z]$ on $S^{n-1}\times D^k\times D^\ell$,
and $g_{i_\ell f}$ maps the rest of $\partial(E\times D^\ell)$ to the base
point. Hence $g_{i_\ell f}=(g_f\wedge\mathrm{id}_{S^\ell})\circ c$, where
\[
c:\partial(E\times D^\ell)=(\partial E\times D^\ell)\cup(E\times S^{\ell-1})
\longrightarrow \partial E\wedge(D^\ell/S^{\ell-1})
\]
collapses the contractible subspace $(E\times S^{\ell-1})\cup(\{e_0\}\times D^\ell)$
for some $e_0\in D^n\times S^{k-1}$. Its inclusion is a cofibration, and contracting $E$ to $e_0$
deforms it onto $\{e_0\}\times D^\ell$. Thus $c$ is a based homotopy equivalence
of degree $1$ with respect to the product orientations, which proves the claim.
\end{proof}

For $N\ge 1$ let $\rho_N:S^N\to S^N$ be a based map of degree $-1$, so that
$[\rho_N]=-\iota_N$, where $\iota_N\in\pi_N(S^N)$ denotes the class of the
identity.

\begin{lemma}\label{lem-Jreflection}
Let $k\ge 2$, $A\in O(k)$ with $\det A=-1$, and $\alpha=[f]\in\pi_{n-1}(\SO(k))$.
Then
\[
J^k_{n-1}([AfA^{-1}])
=\rho_k\circ J^k_{n-1}(\alpha)\circ\rho_{n+k-1}
=-\bigl((-\iota_k)\circ J^k_{n-1}(\alpha)\bigr).
\]
In particular, if $J^k_{n-1}(\alpha)$ lies in the image of the suspension
$\Sigma:\pi_{n+k-2}(S^{k-1})\to\pi_{n+k-1}(S^k)$, then
$J^k_{n-1}([AfA^{-1}])=J^k_{n-1}(\alpha)$.
\end{lemma}

\begin{proof}
The orthogonal map $A$ induces a homeomorphism $\bar A$ of
$S^k=D^k/S^{k-1}$ fixing $s_0$, and $\mathrm{id}\times A^{-1}$ restricts to a
homeomorphism of $S^{n+k-1}=\partial(D^n\times D^k)$ preserving
$D^n\times S^{k-1}$. Both have degree $\det A=-1$, being induced by
orientation-reversing linear maps of $D^k$ and $D^n\times D^k$. Since both
sides equal $[Af(x)A^{-1}y]$ on $S^{n-1}\times D^k$ and $s_0$ on
$D^n\times S^{k-1}$, we have
\[
g_{AfA^{-1}}=\bar A\circ g_f\circ(\mathrm{id}\times A^{-1}).
\]
The map $\mathrm{id}\times A^{-1}$ need not fix the base point, but it
preserves the path-connected set $D^n\times S^{k-1}$, which $g_f$ maps to
$s_0$. Since $S^k$ is simply connected for $k\ge2$, free and based homotopy classes of maps
$S^{n+k-1}\to S^k$ coincide, so that the base point plays no role, and this gives the first equality. The second one holds since
precomposition with a degree $-1$ map of the source sphere sends every
element to its inverse. Finally, if $J^k_{n-1}(\alpha)=\Sigma\gamma$, let
$\nu_N$ denote the reflection $[w,t]\mapsto[w,1-t]$ of the suspension
coordinate. Then $\nu_k\circ\Sigma\gamma=\Sigma\gamma\circ\nu_{n+k-1}$, hence
$(-\iota_k)\circ\Sigma\gamma=-\Sigma\gamma$, and the claim follows.
\end{proof}
Note that, by the Freudenthal suspension theorem, the assumption of the last statement
is satisfied whenever $n\le k-1$.\\
For $\alpha=[f]\in\pi_{n-1}(\SO(k))$ and $\beta=[h]\in\pi_{n-1}(\SO(\ell))$ let
$\alpha\oplus\beta:=[x\mapsto f(x)\oplus h(x)]\in\pi_{n-1}(\SO(k+\ell))$.

\begin{lemma}\label{lem-Jblock}
$J_{n-1}^{k+\ell}(\alpha\oplus\beta)
=\Sigma^\ell J_{n-1}^k(\alpha)+\Sigma^k J_{n-1}^{\ell}(\beta)$.
\end{lemma}

\begin{proof}
Let $j_k:\SO(\ell)\to\SO(k+\ell)$, $B\mapsto I_k\oplus B$. Choosing $f$ and
$h$ to be constant $I$ on the lower and upper hemisphere of $S^{n-1}$,
respectively, $f\oplus h=(i_\ell f)\cdot(j_k h)$ is the standard
representative of the sum, so
$\alpha\oplus\beta=(i_\ell)_*\alpha+(j_k)_*\beta$. Moreover,
$j_k(B)=P\,i_k(B)\,P^{-1}$ for the block permutation matrix $P$, and
$\det P=(-1)^{k\ell}$. If $\det P=1$, a path from $I$ to $P$ in
$\SO(k+\ell)$ shows $(j_k)_*\beta=(i_k)_*\beta$. If $\det P=-1$, then
Lemma~\ref{lem-Jreflection} applies, since
$J^{k+\ell}_{n-1}((i_k)_*\beta)=\Sigma^kJ^\ell_{n-1}(\beta)$ lies in the image
of the suspension by Lemma~\ref{lem-Jstab}. In both cases
$J^{k+\ell}_{n-1}((j_k)_*\beta)=\Sigma^kJ^\ell_{n-1}(\beta)$, and the claim
follows from Lemma~\ref{lem-Jstab} and the additivity of $J^{k+\ell}_{n-1}$.
\end{proof}
We now extend the domain of $J^k_m$ to families of invertible matrices as follows.\\
We begin with the set of homotopy classes $[S^m,\GL(k)]$ and define 
\begin{align}\label{defJ-GLpathcomp}
\Phi:[S^m,\GL(k,\mathbb{R})]\rightarrow [S^m,\GL^+(k,\mathbb{R})]
\end{align}
by defining $\Phi(M)=M$ if $\det(M)>0$ and $\Phi(M)=M\diag(-1,1,\ldots,1)$ if $\det(M)<0$. Now $\GL^+(k,\mathbb{R})$ \rev{deformation retracts onto} $\SO(k)$ by the homotopy $H:[0,1]\times\GL^+(k,\mathbb{R})\rightarrow\GL^+(k,\mathbb{R})$ given by $H(t,A)=A((1-t)I_k+t\sqrt{A^TA}^{-1})$. Finally, we let $x_0\in S^m$ be a base point and define \rev{$f^\bullet(z)=f(z)f(x_0)^{-1}$} for maps $f:S^m\rightarrow\SO(k)$. By composing with Whitehead's J-homomorphism, we eventually obtain a map
\begin{align}\label{J}
\hat{J}^k_m:[S^m,\GL(k,\mathbb{R})]\rightarrow \pi_{m+k}(S^k,s_0),\quad \hat{J}^k_m(M)=\rev{J^k_m([(H_1\circ\Phi(M))^\bullet])} .
\end{align}      
Note that the restriction of $\hat{J}^k_m$ to $[S^m,\GL^+(k,\mathbb{R})]$ is a group homomorphism.  \rev{For $O(A)=A(A^TA)^{-1/2}$ the based representative in \eqref{J} is}
{\color{revision}
\[
 f_M(x)=O(M(x))O(M(x_0))^{-1}\in\SO(k).
\]
}
\rev{Indeed, $O(AD)=O(A)D$ for every orthogonal $D$, so the fixed reflection in \eqref{defJ-GLpathcomp} cancels. In particular, $f_{M\oplus N}=f_M\oplus f_N$ and $f_{D^{-1}MD}=D^{-1}f_MD$.}
The following lemma will be important in the proof of Theorem \ref{thm-main}.

\begin{lemma}\label{lemma-Jvanish}
Let $f:S^m\rightarrow\GL(k,\mathbb{R})$ be a map such that the induced map
\[S^m\times D^k\rightarrow\mathbb{R}^k,\quad (x,y)\mapsto f(x)y\]
extends to a map $F:D^{m+1}\times D^k\rightarrow\mathbb{R}^k$ such that the zero set of $F$ is $D^{m+1}\times\{0\}$, then
\[\hat{J}^k_m(f)=0\in\pi_{m+k}(S^k).\]
\end{lemma}

\begin{proof}
We firstly note that we can assume without loss of generality that $f(x)\in\GL^+(k,\mathbb{R})$ as otherwise we consider instead of $F$ the map $(x,y)\mapsto F(x,Dy)$ with $D=\diag(-1,1,\ldots,1)$, which has the same zero set and restricts to $f(x)Dy$ on $S^m\times D^k$, in accordance with \eqref{defJ-GLpathcomp}. Throughout the proof we simplify notation by setting $\hat{x}=\frac{x}{\|x\|}$ for $x\neq 0$.\\
We now consider a first homotopy $H_1:[0,1]\times D^{m+1}\times D^k\rightarrow\mathbb{R}^k$ given by $H_1(t,x,y)=f(\hat{x})y$ if $\|x\|\geq(1-\frac{t}{2})$ and $H_1(t,x,y)=F(\frac{2}{2-t}x,y)$ if $\|x\|\leq(1-\frac{t}{2})$. This does not affect the definition of \rev{$F(x,y)=f(x)y$ for $x\in S^m$} and extends $f$ radially to the annulus of inner radius $\frac{1}{2}$ in $D^{m+1}$. Secondly, we consider $H_2:[0,1]\times D^{m+1}\times D^k\rightarrow\mathbb{R}^k$ defined by
\[H_2(s,x,y)=f(\hat{x})((1-s)I_k+s((2-2\|x\|)I_k+(2\|x\|-1)\sqrt{f(\hat{x})^Tf(\hat{x})}^{-1}))y\]
for $\frac{1}{2}\leq\|x\|\leq 1$, and $H_2(s,x,y)=F(2x,y)$ if $0\leq\|x\|\leq\frac{1}{2}$. In summary, we have deformed $F$ to a map $H_2(1,\cdot,\cdot):D^{m+1}\times D^k\rightarrow\mathbb{R}^k$ such that the zero set of this family still is $D^{m+1}\times\{0\}$, but now $H_2(1,x,y)=g(x)y$ \rev{for $x\in S^m$, where} $g:S^m\rightarrow\SO(k)$ \rev{is} homotopic to $f$ and thus \rev{$\hat J^k_m(f)=\hat J^k_m(g)$}.\\
We now consider the homotopy $H_3:[0,1]\times D^{m+1}\times D^k\rightarrow\mathbb{R}^k$ defined by $H_3(s,x,y)=(1-s)H_2(1,x,y)+s\frac{H_2(1,x,y)}{\|H_2(1,x,y)\|}$ if $\|H_2(1,x,y)\|\geq 1$ and $H_3(s,x,y)=H_2(1,x,y)$ if $\|H_2(1,x,y)\|\leq 1$. This homotopy deforms the image of $H_2(1,\cdot,\cdot):D^{m+1}\times D^k\rightarrow\mathbb{R}^k$ into $D^k$. Note that for $x\in S^m$, we have $H_3(s,x,y)=g(x)y$ for all $s\in[0,1]$ as $\|g(x)y\|=\|y\|\leq 1$ for $y\in D^k$. The final homotopy is $H_4:[0,1]\times D^{m+1}\times D^k\rightarrow D^k$, which we define for $\frac{1}{2}\leq\|y\|\leq 1$ by     
\[H_4(s,x,y)=H_3(1,x,y)\rev{\left((1-s)+s\left(2-2\|y\|+(2\|y\|-1)\frac{\|y\|}{\|H_3(1,x,y)\|}\right)\right)}\]
and by $H_4(s,x,y)=H_3(1,x,y)$ for $0\leq\|y\|\leq \frac{1}{2}$. Note that again $H_4(s,x,y)=g(x)y$ for $x\in S^{m}$ and all $s\in[0,1]$ as $\|g(x)y\|=\|y\|$.\\
In total, the map $H_4(1,\cdot,\cdot): D^{m+1}\times D^k\rightarrow D^k$ has the property that $H_4(1,x,y)=g(x)y$ for $(x,y)\in S^m\times D^k$, and $H_4(1,x,y)\in S^{k-1}$ for $(x,y)\in D^{m+1}\times S^{k-1}$. Consequently, \rev{composing $H_4(1,\cdot,\cdot)$ with the quotient map $D^k\to D^k/S^{k-1}$ gives an extension of a representative of $\hat J^k_m(g)\in\pi_{m+k}(S^k,s_0)$} to $D^{m+1}\times D^k=D^{m+k+1}$ and thus \rev{$\hat J^k_m(f)=\hat J^k_m(g)=0\in\pi_{m+k}(S^k,s_0)$}. 
\end{proof}


\subsection{LS-Frames and the Bifurcation Invariant $J(K,\mathbf{u})$}\label{section-BifInvJ}
The aim of this section is to show the existence of LS-frames $\mathbf{u}=(u_1,\ldots,u_k)$, to introduce our bifurcation invariant $J(K,\mathbf{u})$ and to discuss first properties of it that are needed in the proofs of our main theorems below. Henceforth, we assume that $K=\{K_z\}_{z\in D^n}$ is a continuous family of compact operators on $E$ such that $(A1)$, $(A2)$ and $(A3)$ hold. We first consider the set $\Sigma(K)$ in \eqref{SigmaK} and henceforth let $C$ denote the connected component of $\Sigma(K)$ that contains $1\in\mathbb{C}$.

\begin{lemma}\label{lem:clopen}
The set $\Sigma(K)$ is compact, $0\notin C$, and $C$ is open and closed in $\Sigma(K)$. In particular, $\Sigma(K)\setminus C$ is compact.
\end{lemma}

\begin{proof}
To show that $\Sigma(K)$ is compact, we let
$G:=\{(z,\lambda)\in D^n\times\mathbb{C}:\lambda\in\sigma(K_z)\}$. If
$\lambda_0\notin\sigma(K_{z_0})$, then $\rev{\lambda I_{E^{\mathbb C}}-K_z^{\mathbb C}}$ is invertible for all $(z,\lambda)$
in a neighbourhood of $(z_0,\lambda_0)$, as the set of invertible operators is open and
$z\mapsto K_z$ is continuous. Hence $G$ is closed. Moreover, $M:=\max_{z\in D^n}\|K_z\|$
is finite, and $|\lambda|\leq M$ for all $(z,\lambda)\in G$. Thus $G$ is compact, and so
is its projection $\Sigma(K)$ to the second factor.\\
Next, we note that $0\notin C$ by $(A3)$. As $\Sigma(K)$ is a compact Hausdorff space, its connected components coincide with its quasi-components \cite{Engelking}, i.e.\ $C$ is the intersection of all subsets of $\Sigma(K)$ that are open and closed and contain $1$. Hence there is a set $A\subset\Sigma(K)$ which is open and closed, contains $1$ and does not contain $0$; if $0\notin\Sigma(K)$, we take $A=\Sigma(K)$. The set $A$ is compact, and as $C$ is connected, $C\subset A$ and $C$ is a connected component of $A$.\\
We now show that $A$ has only finitely many connected components. Lemma~\ref{lem:separation}, applied to $X=A$ and $Y=(\Sigma(K)\setminus A)\cup\{0\}$, yields a bounded open set $U_0$ with $A\subset U_0$ and $\overline{U_0}\cap\bigl((\Sigma(K)\setminus A)\cup\{0\}\bigr)=\emptyset$, whose boundary is the union of finitely many rectifiable Jordan curves. Then $\sigma(K_z)\cap U_0=\sigma(K_z)\cap A$ and $\partial U_0\cap\sigma(K_z)=\emptyset$ for all $z\in D^n$. As $0\notin\overline{U_0}$ and the operators $K_z$ are compact, the spectral projections $P_0(z):=P_{\sigma(K_z)\cap U_0}(K_z^{\mathbb C})$ have finite rank, and they depend continuously on $z$. We let $N$ be the complex rank of $P_0(z)$, which does not depend on $z$ by connectedness of $D^n$, and assume that $A$ has at least $N+1$ pairwise
different connected components $C_1,\ldots,C_{N+1}$. As components and quasi-components coincide,
for $i\neq j$, there is a set $V_{ij}$ that is open and closed in $A$ such that
$C_i\subset V_{ij}$ and $C_j\cap V_{ij}=\emptyset$. Let
$V_i:=\bigcap_{j\neq i}V_{ij}$ for $1\leq i\leq N$, and set
\[
W_1:=V_1,\qquad W_i:=V_i\setminus(W_1\cup\ldots\cup W_{i-1})\ (2\leq i\leq N),\qquad
W_{N+1}:=A\setminus(W_1\cup\ldots\cup W_N).
\]
These sets are open and closed in $A$, pairwise disjoint, and they cover $A$. Since
$C_i\cap V_j=\emptyset$ for $j\neq i$, we have $C_i\subset W_i$, so that every $W_i$ is
nonempty.

Each $W_i$ is open and closed in $A$, and hence in $\Sigma(K)$, so that $W_i$ and
$\Sigma(K)\setminus W_i$ are compact. Moreover, $0\notin W_i$ as $W_i\subset A$.
Lemma~\ref{lem:separation}, applied to $X=W_i$ and $Y=(\Sigma(K)\setminus W_i)\cup\{0\}$,
yields a bounded open set $U_i$ with $W_i\subset U_i$ and
$\overline{U_i}\cap\bigl((\Sigma(K)\setminus W_i)\cup\{0\}\bigr)=\emptyset$. Then
$\Sigma(K)\cap\overline{U_i}=W_i\subset U_i$, so $\partial U_i\cap\Sigma(K)=\emptyset$, and
\rev{$U_i$ isolates $W_i$.} For every $z\in D^n$, the set $\sigma(K_z)\cap U_0$ is the disjoint
union of the sets $\sigma(K_z)\cap U_i=\sigma(K_z)\cap W_i$, $1\leq i\leq N+1$. As every $\partial U_i$ is the union of finitely many rectifiable Jordan curves by Lemma \ref{lem:separation}, \rev{the spectral projections $P_i(z):=P_{\sigma(K_z)\cap U_i}(K_z^{\mathbb C})$ are defined on $E^{\mathbb C}$ even when $W_i$ is not invariant under conjugation}, and we obtain
\[
\rev{N=\rank_{\mathbb C}P_0(z)=\sum_{i=1}^{N+1}\rank_{\mathbb C}P_i(z).}
\]
Finally, as the projections $\rev{P_i(z)}$ depend continuously on $z$ and $D^n$ is connected, their ranks do not depend on $z$, and $\rev{\rank_{\mathbb C}P_i(z)}\geq1$ for all $i$: if $\lambda\in W_i$, then $\lambda\in\sigma(K_{z'})$
for some $z'\in D^n$, and so $\rev{P_i(z')}\neq0$. We obtain $N\geq N+1$, which is a
contradiction, and so we have shown that $A$ has only finitely many connected components.\\
Now it is easy to finish the proof of the lemma. We have shown that $A$ is the union of finitely many connected
components, each of which is closed. Hence the component $C$ of $A$ is the complement in
$A$ of a closed set, and thus open in $A$. As $C$ is also closed, it is open and closed
in $A$, and hence in $\Sigma(K)$ as $A$ is open and closed in $\Sigma(K)$.
\end{proof}

The previous lemma now yields the existence of $LS$-neighbourhoods as in Definition \ref{defi-LSN}.

\begin{lemma}\label{lem:Omega}
Every continuous family of compact operators $K=\{K_z\}_{z\in D^n}$ that satisfies $(A1)$-$(A3)$ has an $LS$-neighbourhood $\Omega\subset\mathbb{C}$. 
\end{lemma}

\begin{proof}
Denoting by $\kappa$ the complex conjugation on $E^\mathbb{C}$, we have, since the
operators $K_z$ are real,
$\kappa(\lambda-K^\mathbb{C}_z)\kappa=\overline{\lambda}-K^\mathbb{C}_z$ for all $\lambda\in\mathbb{C}$ and
$z\in D^n$. Hence $\lambda\in\sigma(K_z)$ if and only if
$\overline{\lambda}\in\sigma(K_z)$, and so $\Sigma(K)$ is invariant under complex
conjugation. Consequently, $\overline{C}:=\{\overline{\lambda}:\lambda\in C\}$ is a
connected subset of $\Sigma(K)$ that contains $\overline{1}=1$, which implies
$\overline{C}\subset C$. Applying complex conjugation once more, we get $C=\overline{C}$.

By Lemma~\ref{lem:clopen}, the set $\Sigma(K)\setminus C$ is compact, and $0\notin C$ by $(A3)$. We apply Lemma~\ref{lem:separation} to the conjugation-invariant
compact set $X=C$ and the closed set $Y=(\Sigma(K)\setminus C)\cup\{0\}$. This yields a
bounded open set $\Omega$ that is invariant under complex conjugation, satisfies
$C\subset\Omega$ and $\overline{\Omega}\cap\bigl((\Sigma(K)\setminus C)\cup\{0\}\bigr)=\emptyset$,
and whose boundary is the union of finitely many pairwise disjoint rectifiable Jordan
curves. Since every connected component of $\Sigma(K)$ other than $C$ is contained in
$\Sigma(K)\setminus C$, the assertion follows.
\end{proof}
Let now $\Omega$ be an $LS$-neighbourhood of the family $K$. Then we have a continuous family of projections
\begin{align}\label{specprojbundle}
D^n\ni z\mapsto P_{\Omega\cap\sigma(K_z)}(K_z)\in\mathcal{L}(E)
\end{align}
onto the real spectral subspaces of the operators $K_z$ with respect to the eigenvalues in $\Omega$, where we follow the notation introduced in Section \ref{section-RST}. These projections do not depend on the choice of the $LS$-neighbourhood $\Omega$.\\ 
\rev{Writing $P_z=P_{\Omega\cap\sigma(K_z)}(K_z)$, we see that the ranges} $\mathcal{V}_z:=\im(P_{\Omega\cap\sigma(K_z)}(K_z))$ of \eqref{specprojbundle} define a vector bundle $\mathcal{V}$ over $D^n$, which we now use to define the bifurcation invariant. \rev{The argument of Section~\ref{sect-vectorbundles} extends to these finite-rank projections on the Banach space $E$. By uniform continuity we can choose $N$ such that $\|P_{(j+1)z/N}-P_{jz/N}\|<1$ for every $z\in D^n$ and $0\le j<N$. As in Lemma~\ref{lem:close-projections}, each successive projection restricts to an isomorphism between the two finite-dimensional ranges. Applying the projections successively to a basis of $\im P_0$ gives a continuous frame. For its coordinate map $U_z:\R^k\to\mathcal V_z$, choose a bounded left inverse $Q:E\to\R^k$ of $U_{z_0}$ at any fixed $z_0$. Then $U_z^{-1}=(QU_z)^{-1}Q|_{\mathcal V_z}$ near $z_0$, proving continuity of the inverse trivialisation.} Consequently, there is a global trivialisation $\varphi:\mathcal{V}\rightarrow D^n\times\mathbb{R}^k$, where $k$ is the dimension of the ranges of the projections \eqref{specprojbundle}, which is constant as $D^n$ is connected and positive by $(A2)$. This yields maps 
\[u_i:D^n\rightarrow E,\quad u_i(z)=(\pr_2\circ\varphi^{-1})(z,e_i),\quad i=1,\ldots,k,\] 
where $e_i$ denotes the $i$-th standard basis vector in $\mathbb{R}^k$, and $\pr_2:D^n\times E\rightarrow E$ is the projection on the second component. Note that $\mathbf{u}=(u_1(z),\ldots, u_k(z))_{z\in D^n}$ is what we called in Section \ref{section-thm} an LS-frame, i.e., at each $z\in D^n$, these vectors are a basis of the space $V_z=\im(P_{\Omega\cap\sigma(K_z)}(K_z))$. Moreover, vice versa every $LS$-frame $\mathbf{u}=(u_1(z),\ldots, u_k(z))_{z\in D^n}$ induces a global trivialisation $\varphi$ of the vector bundle $\mathcal{V}$ by setting
\begin{align}\label{trivvarphi}
\varphi^{-1}:D^n\times\mathbb{R}^k\rightarrow\mathcal{V},\quad (z,(x_1,\ldots,x_k))\mapsto (z,x_1u_1(z)+\cdots+x_ku_k(z)).
\end{align}
Let us recall from the introduction that $\mathcal{M}(K,\mathbf{u})=\rev{\{\mathcal{M}(K,\mathbf{u})_z\}_{z\in D^n}}$ is the family of matrices obtained by representing the linear maps $(I_E-K_z)\mid_{V_z}$ with respect to the LS-frame $(u_1(z),\ldots, u_k(z))_{z\in D^n}$. Equivalently, \rev{in the standard basis of $\mathbb R^k$ we have}
\[
 \mathcal{M}(K,\mathbf{u})_z\rev{=\varphi_z\circ(I_E-K_z)|_{V_z}\circ\varphi_z^{-1}},\qquad z\in D^n.
\]

\begin{definition}\label{defi-JK}
Let $K=\{K_z\}_{z\in D^n}$ be a continuous family of compact operators on the real Banach space $E$ that satisfies $(A1)$, $(A2)$ and $(A3)$. Let $\mathbf{u}=(u_1,\ldots,u_k)$ be an $LS$-frame for the family $K$. We define
\[J(K,\mathbf{u})=\hat{J}^k_{n-1}(\mathcal{M}(K,\mathbf{u})\mid_{S^{n-1}})\in\pi_{n+k-1}(S^k).\]
\end{definition}
We now first investigate to what extend this bifurcation invariant depends on the choice of the $LS$-frame $\mathbf{u}=(u_1,\ldots,u_k)$.

\begin{proposition}\label{prop-Jframes}
Let $K=\{K_z\}_{z\in D^n}$ be a continuous family as in
Definition~\ref{defi-JK}, and let $\mathbf{u}=(u_i)_{i=1}^k$ and $\mathbf{v}=(v_i)_{i=1}^k$ be $LS$-frames for $K$.
\begin{itemize}
 \item[(i)] If $u$ and $v$ induce the same orientation, then
 $J(K,\mathbf{u})=J(K,\mathbf{v})$. Otherwise,
 \[J(K,\mathbf{v})=-\bigl((-\iota_k)\circ J(K,\mathbf{u})\bigr).\]
 \item[(ii)] $J(K,\mathbf{u})=0$ if and only if $J(K,\mathbf{v})=0$.
 \item[(iii)] If $k\geq n+1$, i.e.\ if $\pi_{n+k-1}(S^k)$ is in the stable
 range of the Freudenthal suspension theorem, then $J(K,\mathbf{u})=J(K,\mathbf{v})$.
\end{itemize}
\end{proposition}

\begin{proof}
There is a unique continuous family $T:D^n\to GL(k)$ such that
$v_j(z)=\sum_{i=1}^kT_{ij}(z)u_i(z)$ for all $z\in D^n$, and the associated
matrix families satisfy $M_v=T^{-1}M_uT$ on $S^{n-1}$. Since $D^n$ is
contractible, $T|_{S^{n-1}}$ is homotopic in $GL(k)$ to the constant map
$T_0:=T(0)$, and $T_0$ can be joined within its path component of $GL(k)$ to
$I_k$ if $\det T_0>0$, and to a reflection $A\in O(k)$, $\det A=-1$,
otherwise. Hence $M_v$ is homotopic, through maps
$S^{n-1}\to GL(k)$, to $M_u$ in the first case and to $A^{-1}M_uA$ in the
second one. This shows (i), \rev{where we use $f_{A^{-1}M_uA}=A^{-1}f_{M_u}A$ and Lemma~\ref{lem-Jreflection} for $k\ge2$ in the}
second case. \rev{For $k=1$ both classes vanish.} As composition with a homeomorphism of $S^k$ induces an
automorphism of $\pi_{n+k-1}(S^k)$, (ii) follows from (i). Finally, if
$k\ge n+1$, then $n+k-2\le 2(k-1)-1$, so the suspension
$\Sigma:\pi_{n+k-2}(S^{k-1})\to\pi_{n+k-1}(S^k)$ is surjective by the
Freudenthal suspension theorem, and (iii) follows from the last assertion of
Lemma~\ref{lem-Jreflection}.
\end{proof}

We now collect a couple of elementary properties of $J(K,\mathbf{u})$ which are useful for its computation in applications.

The first is a homotopy invariance of $J(K,\mathbf{u})$. The existence of an $LS$-neighbourhood $\Omega_H$ for a whole homotopy $H:[0,1]\times D^n\rightarrow\mathcal{K}(E)$ can be proved verbatim as in Lemma \ref{lem:Omega}, but is not appropriate for showing a homotopy invariance as $\Omega_H$ will in general contain more spectra for $\lambda=0,1$ than $LS$-neighbourhoods for $H(0,\cdot)$ and $H(1,\cdot)$. This is caused by the fact that different branches in the spectral set $\Sigma(H(\lambda,\cdot))$ in \eqref{SigmaK} might merge when the parameter $\lambda$ varies. To avoid this effect, we impose an additional assumption on the homotopy in the following proposition.

\begin{proposition}\label{prop-hominv}
Let $H:[0,1]\times D^n\rightarrow\mathcal{K}(E)$ be a continuous map of compact operators and assume that \rev{$(A1)$--$(A3)$ hold for every $H(\lambda,\cdot)$}. \rev{Write $H_\lambda=H(\lambda,\cdot)$.} Moreover, assume that there is some open set $\Omega\subset\mathbb{C}$ that is an $LS$-neighbourhood of all $H(\lambda,\cdot)$, $\lambda\in[0,1]$. Then

\begin{itemize}
\item[(i)] \rev{There are continuous maps} $u_i:[0,1]\times D^n\rightarrow E$ such that $\mathbf{u}_\lambda=(u_1(\lambda,\cdot),\ldots,u_k(\lambda,\cdot))$ is an $LS$-frame for $H_\lambda$, $\lambda\in[0,1]$.
\item[(ii)] $J(H(0,\cdot),\mathbf{u}_0)=J(H(1,\cdot),\mathbf{u}_1)\in\pi_{n+k-1}(S^k)$.
\end{itemize} 
\end{proposition}

\begin{proof}
As all families of operators $H(\lambda,\cdot)$, \rev{$\lambda\in I:=[0,1]$}, satisfy \rev{$(A1)$--$(A3)$}, we note that the classes $J(H(\lambda,\cdot),(u_i)^k_{i=1})$ are defined for any LS-frame $(u_i)^k_{i=1}$. By assumption, the Riesz-projection with respect to $\Omega$ is defined for any operator $H(\lambda,z)$. As before, the ranges of these projections \rev{define a bundle} $\mathcal{V}_H$ over $[0,1]\times D^n$ such that the restriction $\mathcal{V}_H\mid_{\{\lambda\}\times D^n}=\mathcal{V}_{H(\lambda,\cdot)}$ is the bundle of invariant subspaces for $H(\lambda,\cdot)$. \rev{Applying the successive projections used after \eqref{specprojbundle} along the segments from $(0,0)$ to $(\lambda,z)$, we see that} there is a global trivialisation $\psi:\mathcal{V}_H\rightarrow (I\times D^n)\times\mathbb{R}^k$, where $k\in\mathbb{N}$ is \rev{the common rank of the projections, positive by $(A2)$}. The trivialisation yields an LS-frame $(u_1(\lambda,\cdot),\ldots,u_k(\lambda,\cdot))$ that shows $(i)$.\\
For $(ii)$ we just need to note that \rev{$(\lambda,z)\mapsto\mathcal M(H_\lambda,\mathbf u_\lambda)_z$ on $[0,1]\times S^{n-1}$} is a homotopy, and so \rev{$\mathcal M(H_0,\mathbf u_0)|_{S^{n-1}}$ and $\mathcal M(H_1,\mathbf u_1)|_{S^{n-1}}$ define the same element} in $[S^{n-1},\GL(k,\mathbb{R})],$ which shows the assertion by the definition of \rev{$\hat J^k_{n-1}$} in \eqref{J}.
\end{proof}

A further useful property is the following direct sum formula.

\begin{proposition}\label{prop-Jsum}
Let $K_1$ and $K_2$ be norm-continuous families of compact operators over $D^n$, each satisfying $(A1)$--$(A3)$, let $\Omega$ be an $LS$-neighbourhood for $K_1$ and $K_2$, and let $\mathbf{u}=(u_i)_{i=1}^k$ and $\mathbf{w}=(w_j)_{j=1}^\ell$ be LS-frames for $K_1$ and $K_2$, respectively.
Then $\Omega$ is an $LS$-neighbourhood for $K_1\oplus K_2$ as well,
\[
\mathbf{u}\oplus\mathbf{w}:=\bigl((u_1,0),\ldots,(u_k,0),(0,w_1),\ldots,(0,w_\ell)\bigr)
\]
is an $LS$-frame for $K_1\oplus K_2$, and
\[
J(K_1\oplus K_2,\mathbf{u}\oplus\mathbf{w})=\Sigma^{\ell}J(K_1,\mathbf{u})+\Sigma^{k}J(K_2,\mathbf{w}).
\]
\end{proposition}

\begin{proof}
Since $\sigma(K_{1,z}\oplus K_{2,z})=\sigma(K_{1,z})\cup\sigma(K_{2,z})$ and the
resolvent of $K_{1,z}\oplus K_{2,z}$ is block diagonal, the set $\Omega\cap\Sigma(K_1\oplus K_2)$ is the union of the components of $1$ in $\Sigma(K_1)$ and $\Sigma(K_2)$. It is connected, open and closed in $\Sigma(K_1\oplus K_2)$, and does not contain $0$. Hence it is the component of $1$ in $\Sigma(K_1\oplus K_2)$, $K_1\oplus K_2$ satisfies $(A3)$, and $\Omega$ is an $LS$-neighbourhood
for $K_1\oplus K_2$, and the corresponding Riesz projection is
$P_1(z)\oplus P_2(z)$. Hence $\mathbf{u}\oplus\mathbf{w}$ is an $LS$-frame, and the matrix
family on $S^{n-1}$ associated with $\mathbf{u}\oplus\mathbf{w}$ is $\mathcal{M}(K_1,\mathbf{u})\oplus\mathcal{M}(K_2,\mathbf{w})$. The claim now follows from
\rev{the identity $f_{M\oplus N}=f_M\oplus f_N$ and} Lemma~\ref{lem-Jblock}.
\end{proof}

The following reduction formula covers the case in which the second summand has no spectrum in $\overline\Omega$.

\begin{corollary}\label{cor-dirsum}
Let $E,F$ be Banach spaces, and let $K$ and $\tilde K$ be families in
$\mathcal K(E)$ and $\mathcal K(F)$, respectively, depending continuously in norm on $z\in D^n$.
Assume that $K$ satisfies $(A1)$--$(A3)$, and let
$\Omega\subset\mathbb C$ be an $LS$-neighbourhood for
$K$ that satisfies $\overline\Omega\cap\sigma(\tilde K_z)=\emptyset$ for all
$z\in D^n$. Then $\Omega$ is an $LS$-neighbourhood for $K\oplus\tilde K$, and for every
$LS$-frame $\mathbf{u}=(u_i)_{i=1}^k$ for $K$ with respect to $\Omega$, the family
\[
\iota(\mathbf u):=\bigl((u_1,0),\ldots,(u_k,0)\bigr),\qquad (u_i,0):D^n\to E\oplus F,
\]
is an $LS$-frame for $K\oplus\tilde K$ with respect to $\Omega$, and
\[
J\bigl(K\oplus\tilde K,\iota(\mathbf u)\bigr)=J(K,\mathbf u)\in\pi_{n+k-1}(S^k).
\]
\end{corollary}

\begin{proof}
Since the resolvent of $\tilde K_z$ is holomorphic near $\overline\Omega$, the Riesz projection of
$K_z\oplus\tilde K_z$ for $\Omega$ is $P_z\oplus0$. As $\Sigma(K\oplus\tilde K)=\Sigma(K)\cup\Sigma(\tilde K)$
and $\overline\Omega\cap\Sigma(\tilde K)=\emptyset$, the set $\Omega\cap\Sigma(K\oplus\tilde K)$ is the
component of $1$ in $\Sigma(K)$; it is connected, open and closed in $\Sigma(K\oplus\tilde K)$ and does not
contain $0$, hence it is the component of $1$ in $\Sigma(K\oplus\tilde K)$, and $K\oplus\tilde K$ satisfies
$(A1)$--$(A3)$. Finally, the matrix of $(I-K_z\oplus\tilde K_z)|_{\im P_z\oplus0}$ in the frame
$\iota(\mathbf u)$ is $\mathcal M(K,\mathbf u)_z$, and the assertion follows from
Definition~\ref{defi-JK}.
\end{proof}


\subsection{Proof of Theorem \ref{thm-main}}
We now consider the nonlinear equations 
\begin{align}\label{Gequ}
G(z,u)=u-K_{z}u+g(z,u)=0,\quad u\in E,
\end{align}
given as the zero set of the family of operators \eqref{G} which is parametrised by $z\in D^n$. As before, we abbreviate
\begin{align}\label{L}
L_{z}=I_E-K_{z},
\end{align}
which is the Fr\'echet derivative $D_0G_{z}$ of $G_{z}$ at $0\in E$. Moreover, we assume that the operators $K_{z}$ satisfy the assumptions \rev{$(A1)$--$(A3)$}.


\subsubsection{The modified map $F$}
Let $\mathbf{u}=(u_1,\ldots,u_k)$ be an LS-frame for the family $K$ and let $\mathcal{V}$ be the associated bundle of dimension $k\in\mathbb{N}$. Henceforth, we simplify notation by denoting by $P=\{P_{z}\}_{z\in D^n}$ \rev{the continuous family of real Riesz projections in \eqref{specprojbundle}. Thus} \rev{$\mathcal V_z=\im(P_z)=\spann\{u_1(z),\ldots,u_k(z)\}$}. We set $Q_{z}=I_E-P_{z}$ and now have a decomposition of the product bundle $\Theta(E)=\mathcal{V}\oplus\mathcal{W}$ into two Banach bundles, where $\im(Q_{z})$ is the fibre $\mathcal{W}_z$ of $\mathcal{W}$ over $z$.\\
Let
\[S(L)=\{z\in D^n|\, \ker(L_{z})\neq\{0\}\}\]
denote the singular set of the family $L$ and let $U,V\subset D^n$ be two open subsets such that $\overline{U}\cap\overline{V}=\emptyset$, $S^{n-1}\subset U$ and $S(L)\subset V$. Let $\chi:D^n\rightarrow[0,1]$ be a continuous map such that $\chi\equiv 0$ on $U$ and $\chi\equiv 1$ on $V$. Then
\begin{align}\label{F}
F(z,u)=(1-\chi(z))L_{z}u+G(z,\chi(z)\, u)=0
\end{align} 
has the same bifurcation points as the original equation \eqref{Gequ}, as firstly, $D_0F_{z}=D_0G_{z}=L_{z}$ which shows that $F$ has no bifurcation points outside of $S(L)$. Secondly, $F_{z}=G_{z}$ for $z\in V$, which is an open neighbourhood of $S(L)$.\\
The map $F$ has the additional property that $F_{z}=L_{z}$ for all $z\in U$. Henceforth we consider the map $F:D^n\times E\rightarrow E$ and aim to prove Theorem \ref{thm-main} by showing that under the given assumptions there is a bifurcation point of $F$.

\subsubsection{Finite Dimensional Reduction of $F$}
Here we make a finite dimensional reduction for \eqref{F}, where we follow an argument from Pejsachowicz' work \cite{JacoboTMNAI}, which the authors have adapted in their previous works \cite{NilsRob} and \cite{NilsRobII}.\\ 
We set
\[F^1:D^n\times E\rightarrow\mathcal{V},\, F^1_z=P_zF_z,\qquad F^2:D^n\times E\rightarrow\mathcal{W},\, F^2_z=Q_zF_z,\]
and consider the map
\[\Phi:D^n\times E\rightarrow E,\quad\Phi(z,u)=F^2(z,u)+P_z u,\]
which restricts for each $z\in D^n$ to \rev{a map $\Phi_z:E\to E$ differentiable near $0$, with $(D_u\Phi)(z,u)$ jointly continuous in a neighbourhood of $D^n\times\{0\}$}. Note that for any $z\in D^n$,
\[A_z:=(D_u\Phi)(z,0)=(\rev{D_uF^2})(z,0)+P_{z}=Q_zL_{z}+P_{z},\]
is invertible \rev{because $P_z$ commutes with $L_z$, so $A_z$ acts as the identity on $\mathcal V_z$ and as $L_z$ on $\mathcal W_z$. The latter restriction is invertible since $1\notin\sigma(K_z|_{\mathcal W_z})$}.

\begin{lemma}\label{lem-finred}
There is an open neighbourhood $\mathcal{U}$ of $D^n\times\{0\}$ in $D^n\times E$ and some $\delta>0$ such that 
\[\phi:\mathcal{U}\rightarrow D^n\times B(0,\delta),\quad (z,u)\mapsto (z,\Phi(z,u))\]
is a homeomorphism. Its inverse has the form $(z,v)\mapsto(z,\theta_z(v))$ and satisfies
\[
 \|\theta_z(v)\|\leq 2M\|v\|,
 \qquad M=\max_{z\in D^n}\|A_z^{-1}\|.
\]
\end{lemma}

\begin{proof}
We first note that, as $z\mapsto A_z$ is \rev{a norm-continuous family of operators on $E$}, the inverses $A^{-1}_z$ depend continuously on $z\in D^n$ as well. Since $D^n$ is compact, it follows that there is indeed a finite bound $M$.\\
We now define
\[
 h_z(u)=A_z^{-1}\Phi(z,u)-u
\]
and note that $h_z(0)=0$ and $Dh_z(0)=0$. By continuity of the derivative and compactness of $D^n$, choose $\rho>0$ so that for $z\in D^n$ and $\|u\|\leq\rho$
\[
 \|Dh_z(u)\|\leq\tfrac12.
\]
Then, we obtain from the mean-value theorem that
\[
 \|h_z(u)-h_z(w)\|\leq\tfrac12\|u-w\|.
\]
For $\|v\|<\delta:=\rho/(4M)$, the map
\[
 T_{z,v}(u)=A_z^{-1}v-h_z(u)
\]
is a contraction of the closed ball $\overline B(0,\rho)$ into itself, because its norm is at most $\rho/4+\rho/2$. We denote its unique fixed point by $\theta_z(v)$, which solves $\Phi(z,u)=v$. Moreover, $\|\theta_z(v)\|\leq M\|v\|+\tfrac12\|\theta_z(v)\|$ shows that $\|\theta_z(v)\|\leq2M\|v\|<\rho/2$ for $\|v\|<\delta$. For continuity, let $(z_n,v_n)\to(z,v)$, and put $u_n=\theta_{z_n}(v_n)$, $u=\theta_z(v)$. The fixed-point equations imply
\[
 \|u_n-u\|\leq\tfrac12\|u_n-u\|
   +\|T_{z_n,v_n}(u)-T_{z,v}(u)\|.
\]
The last term tends to zero by joint continuity, and thus we obtain that $u_n\to u$, $n\rightarrow\infty$. Finally, we set
\[
 \mathcal U=\{(z,u)\in D^n\times B(0,\rho):
                              \Phi(z,u)\in B(0,\delta)\},
\]
which is relatively open in $D^n\times E$. The uniqueness and existence of the fixed points show that $\phi$ maps $\mathcal{U}$ bijectively onto $D^n\times B(0,\delta)$. The preceding continuity argument gives its continuous inverse.
\end{proof}

\subsubsection{The Final Argument}
We now assume that there is no bifurcation point of \eqref{Gequ} aiming for a contradiction to \eqref{bifcond}. As $F$ and \eqref{Gequ} have the same bifurcation points and $D^n$ is compact, there is some $\rho>0$ such that $F(z,u)=0$ for $\|u\|\leq\rho$ implies $u=0$. \\
By taking $\delta>0$ in Lemma \ref{lem-finred} smaller if necessary, it gives continuous inverses $\theta_z$ on one common ball $B(0,\delta)$, with $\|\theta_z(v)\|<\rho$. For $v\in\mathcal{V}_z\cap B(0,\delta)$, put
\[
 B_z(v):=P_z F(z,\theta_z(v))\in\mathcal{V}_z.
\]
The equation $\Phi(z,\theta_z(v))=v$ gives
\[
 Q_z F(z,\theta_z(v))=0,
 \qquad P_z\theta_z(v)=v.
\]
Consequently $B_z(v)=0$ if and only if $F(z,\theta_z(v))=0$, which, by the choice of $\rho$, holds \rev{if and only if $\theta_z(v)=0$, or equivalently $v=0$}. For $z\in S^{n-1}$, $\Phi_z=A_z$, where we use that $F(z,u)=L_z u$ for $z\in S^{n-1}$, and $A_z|_{\mathcal{V}_z}=I_{\mathcal{V}_z}$. Hence
\begin{equation}\label{eq:Hendpoints}
 B_z(v)=L_z v,\qquad v\in\mathcal{V}_z\cap B(0,\delta),\ z\in S^{n-1}.
\end{equation}
Eventually, let $U_z:\mathbb{R}^k\rightarrow\mathcal{V}_z$ be the isomorphism that maps the standard basis of $\mathbb{R}^k$ to $u_1(z),\ldots,u_k(z)$, choose $r>0$ such that $r\|U_z\|<\delta$ for all $z\in D^n$, and set
\[
b(z,y)=r^{-1}U_z^{-1}B_z(rU_zy),\qquad (z,y)\in D^n\times D^k.
\]
Then $b$ is continuous, its zero set is $D^n\times\{0\}$, and $b(z,y)=\mathcal{M}(K,\mathbf{u})_zy$ for $z\in S^{n-1}$ by \eqref{eq:Hendpoints}. Lemma \ref{lemma-Jvanish} shows that
\[J(K,\mathbf{u})=\rev{\widehat J^k_{n-1}(\mathcal{M}(K,\mathbf{u})|_{S^{n-1}})}=0\in\pi_{n+k-1}(S^k)\]
in contradiction to \eqref{bifcond}, which ends the proof of Theorem \ref{thm-main}.


\subsection{Proof of Theorem \ref{thm-mainIII}}

The proof of Theorem \ref{thm-mainIII} is based on the following finite dimensional continuation lemma.

\begin{lemma}\label{lem:continuation}
Let \(n,k\ge2\), \(X=D^n\times D^k\), and let \(b:X\to\R^k\) be continuous with
\[
 b(z,0)=0,\qquad b(z,y)=M(z)y,\quad z\in S^{n-1},\ y\in D^k,
\]
where \(M:S^{n-1}\to\GL(k,\R)\) is continuous. Put
\[
 T=D^n\times\{0\},\qquad B=D^n\times S^{k-1},\qquad
 Z=\overline{\{(z,y)\in X:b(z,y)=0,\ y\ne0\}}^{\,X}.
\]
If \(\widehat J^k_{n-1}(M)\ne0\), then \(Z\) contains a continuum meeting both \(T\) and \(B\).
\end{lemma}
\begin{proof}
Suppose no component of \(Z\) meets both sets. By Whyburn's separation lemma for compact metric spaces (see, e.g., \cite[Chap.~19, pp.~139--141]{Brown}), \(Z=Z_0\cup Z_1\) for disjoint compact sets with
\(Z\cap T\subset Z_0\) and \(Z\cap B\subset Z_1\). Empty pieces are allowed.
Write \(A=S^{n-1}\times D^k\). Since \(b\) has no zeros on \(A\setminus T\),
the compact sets \(T\cup Z_0\) and \(Z_1\cup(A\cap B)\) are disjoint.
Choose a relatively open \(U\subset X\) containing the former with closure
disjoint from the latter. Then \(b\) has no zeros on
\[
 C=\partial_X U\ \cup\ (\cl U\cap B)\ \cup\ (A\setminus U).
\]
Indeed, \(b^{-1}(0)=T\cup Z\), and all its points in \(B\) belong to \(Z_1\).

Let \(R\) be either the identity or the reflection in the first coordinate, chosen so that \(MR\) has positive determinant. Write \(MR=QP\) for its polar decomposition, \(Q(z)\in\SO(k)\), \(P(z)>0\). Fix \(z_b\in S^{n-1}\). The matrices
\[
 M_t(z)=Q(z)((1-t)P(z)+tI_k)Q(z_b)^{-1}
\]
are invertible. Choose \(0<\epsilon<1\) smaller than both
\(\min_C\norm b\) and \(\min_{t,z,\,\norm y=1}\norm{M_t(z)y}\).
Identify \(S^k=D^k/S^{k-1}\) and write \(*\) for the collapsed boundary.
The continuous map \(c_\epsilon:\R^k\to S^k\) sends \(v\) to
\([v/\epsilon]\) for \(\norm v\le\epsilon\) and to \(*\) otherwise. Define
\[
 H(x)=\begin{cases}c_\epsilon(b(x)),&x\in U,\\ *,&x\notin U.\end{cases}
\]
The bound on \(C\) gives continuity across \(\partial_X U\), \(H|_B=*\), and
\(H(z,y)=c_\epsilon(M(z)y)\) on all of \(A\).

Precompose \(H\) with \((z,y)\mapsto(z,RQ(z_b)^{-1}y)\). Its boundary map
is \(c_\epsilon(M_0(z)y)\) on \(A\) and constant on \(B\). On \(A\) deform
\(M_0\) to \(M_1\) along \(M_t\), then increase \(\epsilon\) to \(1\).
Both homotopies agree with the constant map on \(A\cap B\), since \(M_1\)
is orthogonal. The resulting map equals \([Q(z)Q(z_b)^{-1}y]\) on \(A\)
and \(*\) on \(B\). This is the quotient representative of
\(\widehat J^k_{n-1}(M)\). It is null-homotopic since the initial boundary
map extends over \(X\). This contradiction proves the lemma.
\end{proof}
To prove Theorem \ref{thm-mainIII}, write \(L_z=I_E-K_z\) and choose a continuous cutoff \(\chi:D^n\to[0,1]\)
equal to one on an open neighbourhood \(V\) of the singular set of \(L\)
and zero near \(S^{n-1}\). Use the modified map from the main proof,
\[
 F(z,u)=L_zu+g(z,\chi(z)u).
\]
On \(D^n\setminus V\) the inverses of \(L_z\) are uniformly bounded
by compactness. Joint continuity of \(D_ug\) and \(D_ug(z,0)=0\) imply
\(g(z,\chi(z)u)=o(\norm u)\) uniformly in \(z\). Hence every sufficiently
small nontrivial zero of \(F\) lies over \(V\), where \(F=G\).

Let \(P_z\) be the spectral projections, \(Q_z=I_E-P_z\), and let
\(U_z:\R^k\to\mathcal V_z\) send the standard basis to the given frame.
By Lemma \ref{lem-finred},
\(\Phi_z(u)=Q_zF(z,u)+P_zu\) has local inverses \(\theta_z\) on a common ball,
jointly continuous in \((z,v)\), with \(\theta_z(0)=0\).
For a sufficiently small fixed \(r>0\), set
\[
 w(z,y)=\theta_z(rU_zy),\qquad
 b(z,y)=r^{-1}U_z^{-1}P_zF(z,w(z,y)),\qquad (z,y)\in D^n\times D^k.
\]
We may take \(r\) so small that all these \(w(z,y)\) lie in the preceding
uniform neighbourhood of zero. The identity \(\Phi_z(w)=rU_zy\) gives
\[
 Q_zF(z,w)=0,\qquad P_zw=rU_zy.
\]
Thus \(b(z,y)=0\) exactly when \(F(z,w)=0\), and \(w=0\) exactly when
\(y=0\). On \(S^{n-1}\) we have \(F_z=L_z\) and
\(\Phi_z|_{\mathcal V_z}=I_{\mathcal V_z}\), so
\[
 b(z,y)=M(z)y,\qquad M(z)=U_z^{-1}L_zU_z.
\]
By definition \(\widehat J^k_{n-1}(M|_{S^{n-1}})=J(K,\mathbf u)\ne0\).
Now apply Lemma \ref{lem:continuation} and map its continuum into \(D^n\times E\) by
\((z,y)\mapsto(z,w(z,y))\). Continuity and the correspondence of
nontrivial zeros give a continuum \(\mathcal C\subset\overline{\mathcal S}\)
containing both a trivial point \((z^*,0)\) and a nontrivial point.
Moreover, \(z^*\notin S^{n-1}\): near \(S^{n-1}\) we have \(\chi=0\), so
\(F(z,u)=L_zu\) with \(L_z\) invertible by \((A1)\), and hence there are no
nontrivial zeros of \(F\), and thus of \(b\), over a neighbourhood of
\(S^{n-1}\). The image of
\(\mathcal C\) under \((z,u)\mapsto\norm u\) is a compact interval
\([0,\rho_0]\) with \(\rho_0>0\).


\subsection{Proof of Theorem \ref{thm-mainII}}

We continue the notation of the proof of Theorem \ref{thm-main}, and in particular consider again $L_z:=I_E-K_z$ and the bundles $\mathcal{V}$, $\mathcal{W}$, which decompose the space by $E=\mathcal{V}_z\oplus\mathcal{W}_z$, $z\in D^n$. As in \eqref{trivvarphi} the $LS$-frame $\mathbf{u}$ yields a trivialisation $\varphi^{-1}_z:\R^k\to V_z$ and we have
\[
 \smallpert{M_z:=}\mathcal{M}(K,\mathbf{u})_z=\varphi_z L_z\varphi^{-1}_z,\qquad
 J(K,\boldsymbol u)=\widehat J^k_{n-1}(\mathcal{M}(K,\mathbf{u})|_{S^{n-1}}),
\]
where $\widehat J$ denotes the unstable Whitehead $J$-homomorphism
applied after normalisation and polar deformation as defined in \eqref{J}.\\
Let now $B:D^n\to\Mat(k,\mathbb{R})$ be $C^1$ \rev{with $B_0=0$ and such that} $B_z$ is invertible for $z\neq 0$. Ize showed in \rev{\cite[Thms.~3.3 and~3.4]{Ize1988}} that in dimensions
\begin{equation}\label{eq:range}
 n\le2k-3,\qquad\text{or}\qquad
 k\in\{4,8\},\ n\le2k-2,\qquad\text{or}\qquad k=2
\end{equation}
the vanishing of the boundary $J$-class of $B$ implies the existence of a continuous nonvanishing extension of $S^{n-1}\times S^{k-1}\rightarrow\mathbb{R}^k\setminus\{0\}$
$(\theta,\eta)\mapsto B_\theta\eta$ to $D^n\times S^{k-1}$ (see also \cite[Thm. 2.3 b)]{Ize}). More precisely, normalising the determinant, applying the polar
deformation and normalising at a base point gives a based map $F:S^{n-1}\to\SO(k)$. For
$p(F)(\theta)=F(\theta)e_1$, the proof of \cite[Thm.~3.4]{Ize1988} shows that $\Sigma^k[p(F)]$ is the generalised Hopf invariant of
the $J$-class, so that $\Sigma^k[p(F)]=0$ if the $J$-class vanishes. This suspension is injective for
$n\le2k-3$ by the Freudenthal suspension theorem, and for $k\in\{4,8\}$, $n\le2k-2$, since $S^3$ and $S^7$
are $H$-spaces. For $k=2$ we have $\pi_{n-1}(S^1)=0$ if $n>2$, and for $n=2$ the suspension
$\pi_1(S^1)\to\pi_3(S^3)$ is an isomorphism. Hence $[p(F)]=0$ in
all cases of \eqref{eq:range}, which is the extension criterion of \cite[Thm.~3.3]{Ize1988}. This extension property is invariant under homotopies of the boundary family in $\GL(k,\R)$ and thus applies to continuous boundary families. \rev{Indeed, a continuous boundary family has a smooth approximation $C$ homotopic to it through invertible matrices. The family $B_{r\theta}=r^2 C(\theta)$ with $B_0=0$ is $C^1$, and the boundary homotopy can be attached on an annulus.} Ize constructs in \cite[Theorem 1.1 and Remark 1.5]{Ize1988} continuous bifurcation-eliminating nonlinearities for $C^1$ matrix families and explains their lifting to Banach spaces (see also \cite[Thm. 2.1]{Ize}). The following technical lemma supplies the additional control of the state derivative for continuous matrix families, and will be used below to prove Theorem \ref{thm-mainII}.

\begin{lemma}\label{lem:finite}
Let $B:D^n\to\Mat(k,\R)$ be continuous, $B_0=0$, and $B_z$ invertible for $z\ne0$. Suppose that the boundary action has a continuous nonvanishing extension to $D^n\times S^{k-1}$. Then there exists a continuous map $h:D^n\times\R^k\to\R^k$, which is Fr\'echet differentiable in the state variable with jointly continuous derivative $D_xh$, $h(z,0)=0$, $D_xh(z,0)=0$, $z\in D^n$, such that $B_zx+h(z,x)=0$ if and only if $x=0$. \smallpert{For every $\gamma>0$ one can choose $h$ so that
$h(z,\cdot)=0$ for $|z|\ge1/2$ and
$\sup_{(z,x)\in D^n\times\R^k}\norm{D_xh(z,x)}<\gamma$.}
\end{lemma}

\begin{proof}
We begin with some preparations for the construction of $h$. Let $\Phi:D^n\times S^{k-1}\to\R^k\setminus\{0\}$ be the given continuous extension of the boundary action, i.e.\ $\Phi(\theta,\eta)=B_\theta\eta$ for $\theta\in S^{n-1}$.

Since inversion is continuous on $GL(k,\R)$, the function
\[
\varepsilon(z):=\min\bigl\{|z|,\,(2\norm{B_z^{-1}})^{-1}\bigr\}
\]
is continuous and positive on the manifold with boundary $D^n\setminus\{0\}$. By the Whitney approximation theorem for functions on manifolds with boundary
\cite[Thm.~6.21]{Lee} 
there is a smooth map
$\widetilde B:D^n\setminus\{0\}\to\Mat(k,\R)$ with
\begin{align}\label{IzeEstimate}
 \|\widetilde B_z-B_z\|<\varepsilon(z),\qquad z\neq0 .
\end{align}
Set $\widetilde B_0:=0$. Then $\widetilde B$ is continuous on $D^n$, since
$\norm{\widetilde B_z}\le\norm{B_z}+|z|\to0$ as $z\to0$. For $t\in[0,1]$ and
$z\neq0$ put $B^t_z:=B_z+t(\widetilde B_z-B_z)$. Then
\[
B^t_z=B_z\bigl(I+tB_z^{-1}(\widetilde B_z-B_z)\bigr),\qquad
\|tB_z^{-1}(\widetilde B_z-B_z)\|<\tfrac12,
\]
so $B^t_z$ is invertible by the Neumann series. Thus the straight-line homotopy
$(t,z)\mapsto B^t_z$ is continuous and invertible on
$[0,1]\times(D^n\setminus\{0\})$. In particular, $\widetilde B_z=B^1_z$ is
invertible for $z\neq0$.

Define $G:D^n\times S^{k-1}\to\R^k$ by
\[
G(z,\eta):=\begin{cases}
\Phi(2z,\eta), & |z|\le\tfrac12,\\[2pt]
B^{\,2|z|-1}_{z/|z|}\,\eta, & \tfrac12\le|z|\le1 .
\end{cases}
\]
For $|z|=\tfrac12$ both formulas give $\Phi(2z,\eta)=B_{2z}\eta$, because $2z\in S^{n-1}$
and $B^0=B$; hence $G$ is continuous. Note that $G$ does not vanish as $\Phi$ is nonvanishing, $B^t_\theta$ is invertible and $\eta\neq0$. For $|z|=1$ we get
$G(\theta,\eta)=B^1_\theta\eta=\widetilde B_\theta\eta$.

Since $\widetilde B$ is smooth on $D^n\setminus\{0\}$, the map
$(z,\eta)\mapsto\widetilde B_{z/|z|}\eta$ is smooth on
$\{z: 0<|z|\le1\}\times S^{k-1}$. Define
\[
G_1(z,\eta):=\begin{cases}
G(\tfrac43z,\eta), & |z|\le\tfrac34,\\[2pt]
\widetilde B_{z/|z|}\,\eta, & \tfrac34\le|z|\le1 .
\end{cases}
\]
At $|z|=\tfrac34$ both formulas agree, so $G_1$ is continuous and
nonvanishing. It is smooth and radially constant on the collar
$\{\tfrac34<|z|\le1\}\times S^{k-1}$. By compactness,
$m:=\min|G_1|>0$. Again by \cite[Thm.~6.21]{Lee}, applied with the constant
function $m$, there is a smooth map $G_2:D^n\times S^{k-1}\to\R^k$ with
$|G_2-G_1|<m$. Choose a smooth $\psi:D^n\to[0,1]$ with $\psi(z)=0$ for
$|z|\le\tfrac{13}{16}$ and $\psi(z)=1$ for $|z|\ge\tfrac78$, and set
\[
H:=\psi\,G_1+(1-\psi)\,G_2 .
\]
On $\{|z|<\tfrac{13}{16}\}$ we have $H=G_2$, and on $\{|z|>\tfrac34\}$ both $G_1$ and
$G_2$ are smooth; hence $H$ is smooth. Moreover $|H-G_1|=(1-\psi)|G_2-G_1|<m\le|G_1|$,
so $H$ does not vanish. Finally $H=G_1$ for $|z|\ge\tfrac78$, i.e.
\[
H(z,\eta)=\widetilde B_{z/|z|}\,\eta\quad\text{for }\tfrac78\le|z|\le1,
\qquad\text{in particular } H(\theta,\eta)=\widetilde B_\theta\eta .
\]
Thus $H:D^n\times S^{k-1}\to\R^k\setminus\{0\}$ is smooth, radially constant near
$|z|=1$, and extends the boundary action of $\widetilde B$.

We are now ready to begin the construction. Choose smooth cutoffs
$\chi,\beta:\R\to[0,1]$ with $\chi=1$ near $(-\infty,1/2]$, $\chi=0$ near $[1,\infty)$,
$\beta=1$ near $(-\infty,1/4]$ and $\beta=0$ near $[1/2,\infty)$.
For $0<t\le1/2$, writing $r=|z|$, $\theta=z/r$ for $z\ne0$, define
\[
 F_t(z,\eta)=
 \begin{cases}
 B_z\eta,&r\ge t,\\
 [(1-\chi(r/t))B_z+t\chi(r/t)\widetilde B_z]\eta,
     &t/2\le r\le t,\\
 t\widetilde B_{q(t,r)\theta}\eta,&t/4\le r\le t/2,\\
 tH(4z/t,\eta),&r\le t/4,
 \end{cases}
\]
where $q(t,r)=(1-\beta(r/t))r+\beta(r/t)$. These formulas agree
near their interfaces, since $\chi$ is locally constant near $1/2$ and $1$,
$\beta$ is locally constant near $1/4$ and $1/2$, and $H$ is radially constant
near $|z|=1$. Hence $F_t$ is continuous with jointly continuous
derivatives in $t>0$ and $\eta\in S^{k-1}$; here and below $D_\eta$ denotes
the derivative along $S^{k-1}$. Each value is nonzero since in the second region the matrix is a positive multiple of a convex
combination of $B_z$ and $\widetilde B_z$, which is invertible by the
approximation bound. In the third region the claim follows from the invertibility
of $\widetilde B_z$ for $z\neq0$, and in the fourth from the choice of $H$.

Set $p_t(z,\eta)=F_t(z,\eta)-B_z\eta$. Since $B_0=\widetilde B_0=0$,
inspection of the four regions gives
\begin{equation}\label{eq:small}
 \sup_{z,\eta}(|p_t|+\norm{D_\eta p_t})\longrightarrow0
 \qquad(t\downarrow0).
\end{equation}
Indeed, $p_t=0$ outside $|z|<t$; on the second region the bound is a
constant times $\sup_{|z|\le t}(\norm{B_z}+\norm{\widetilde B_z})$,
and on the inner regions it is a constant times
$t+\sup_{|z|\le t}\norm{B_z}$. By compactness on closed subintervals
of $(0,1/2]$ and continuity of $\partial_t p_t$, choose a continuous
majorant $N(t)\ge1$ of $\sup_{z,\eta}|\partial_t p_t|$. \smallpert{Given $\gamma>0$, choose $0<\delta<1/2$ by \eqref{eq:small} so that
\[
 \sup_{0<t\le\delta,\,z,\,\eta}\bigl(|p_t(z,\eta)|+\norm{D_\eta p_t(z,\eta)}\bigr)+\delta^2<\gamma.
\]
For $\rho>0$ define $t(\rho)\in(0,\delta)$ by
\[
 \int_{t(\rho)}^\delta\frac{1+N(s)}{s^2}\,ds=\log(1+1/\rho).
\]
The integral decreases strictly from infinity to zero as its lower limit increases from
$0$ to $\delta$. Hence $t$ is well defined, $t(\rho)\to0$ as $\rho\downarrow0$, and implicit differentiation gives
\[
 0<\rho t'(\rho)N(t(\rho))
 =\frac{t(\rho)^2 N(t(\rho))}{(1+\rho)(1+N(t(\rho)))}\le t(\rho)^2.
\]}
For $x\ne0$ put $\rho=|x|$, $\eta=x/\rho$ and set
\[
 h(z,x)=\rho p_{t(\rho)}(z,\eta),\qquad h(z,0)=0.
\]
Then $B_zx+h(z,x)=\rho F_{t(\rho)}(z,\eta)\ne0$. By
\eqref{eq:small}, $h(z,x)=o(|x|)$ uniformly in $z$, and the chain rule
gives
\[
 \norm{D_xh(z,x)}\le |p_t|+\norm{D_\eta p_t}
       +\rho |t'(\rho)|N(t(\rho))\longrightarrow0
\]
uniformly in $z$ as $x\to0$. Thus $h$ has jointly continuous state
derivative, including at $x=0$, where it is zero.
\smallpert{Since $t(\rho)<\delta$ for every $\rho>0$, the same estimate and the choice of $\delta$ give
$\sup_{z,x}\norm{D_xh(z,x)}<\gamma$.} Its support property
follows from $F_t(z,\eta)=B_z\eta$ for $|z|\ge t$, which completes the proof of all claims.
\end{proof}

Let as before $P_z$ be the real Riesz projection onto $V_z$ associated with the $LS$-neighbourhood of $K$, and set $V=V_{z_0}$. These projections are
norm-continuous and commute with $L_z$. Since the frame has length $k$ and $1$ is semisimple of algebraic multiplicity $k$ at $z_0$, we have $V=\ker L_{z_0}$ and $M_{z_0}=0$. Moreover, $M_z$ is invertible for $z\ne z_0$.\\
\smallpert{Fix $\varepsilon>0$ and a neighbourhood $U$ of $z_0$ in $D^n$.
Choose $R>0$ so that $\overline B(z_0,R)\subset U\cap\mathring{D}^n$.} The deformation
\[z_s=(1-s)\theta+s(z_0+R\theta),\quad s\in[0,1],\]
satisfies $\qquad |z_s-z_0|\ge(1-s)(1-|z_0|)+sR>0$ and thus shows that the boundary families
$\theta\mapsto M_\theta$ and $\theta\mapsto M_{z_0+R\theta}$ are
homotopic through invertible matrices. Consequently, by Ize's criterion recalled before Lemma~\ref{lem:finite}, the family
$B_\xi=M_{z_0+R\xi}$, $\xi\in D^n$, satisfies the hypotheses of Lemma~\ref{lem:finite}.\\
For $|z-z_0|\le R$ write $C_z=\varphi_zP_z:E\to\R^k$ and
$A_z=C_z\varphi^{-1}_{z_0}:\R^k\to\R^k$. The maps $C_z$ depend continuously on $z$ in operator norm as we can write $C_z=(Q\varphi^{-1}_z)^{-1}QP_z$ for $z$ close to
$z_0$ and any bounded left inverse $Q:E\to\R^k$ of
$\varphi^{-1}_{z_0}$. Since $A_{z_0}=I_k$, we may assume that $A_z$ is invertible on the ball by choosing $R$ sufficiently small from the outset.
\smallpert{With $R$ fixed, set
\[
 C_*:=\max_{|z-z_0|\le R}\bigl(\norm{\varphi^{-1}_{z_0}A_z^{-1}}\,\norm{C_z}\bigr)<\infty,
\]
where finiteness follows from continuity. Apply Lemma~\ref{lem:finite} to $B$ with
$\gamma=\varepsilon/(1+C_*)$ to obtain $h$.} Define for $|z-z_0|\le R$
\[
 g(z,u)=\varphi^{-1}_{z_0}A_z^{-1}
 h\bigl((z-z_0)/R,C_z u\bigr)
\]
and set $g=0$ outside that ball. This continuous map takes values in $V$, is Fr\'echet differentiable in the variable $u$ with jointly continuous derivative $D_ug$ and satisfies $g(z,0)=D_ug(z,0)=0$ by the chain rule and the fixed collar on which $h=0$.
\smallpert{In fact, $g(z,\cdot)=0$ for $|z-z_0|\ge R/2$. By the chain rule,
\[
 \sup_{(z,u)\in D^n\times E}\norm{D_ug(z,u)}
 \le C_*\sup_{(\xi,x)\in D^n\times\R^k}\norm{D_xh(\xi,x)}
 <\varepsilon.
\]
The mean value inequality gives the asserted Lipschitz bound.}\\
Finally, if $L_zu+g(z,u)=0$ on the ball $|z-z_0|\le R$, apply $C_z$. Since
$C_z L_z=M_z C_z$, we obtain, with $x=C_zu$ and $\xi=(z-z_0)/R$,
\[
 B_\xi x+h(\xi,x)=0.
\]
The lemma gives $x=0$, so $P_z u=0$ and $g(z,u)=0$. Now the restriction of
$L_z$ to $\ker P_z$ is invertible, since the range of $P_z$ contains all eigenspaces of the eigenvalue $1$ of $K_z$. Thus $u=0$. Outside the ball $L_z$ is invertible and $g=0$, which shows $u=0$ as well and completes the proof of Theorem \ref{thm-mainII}.


\section{An Application to a Coupled Critical Elliptic System}\label{sec:example}
A possible objection to multiparameter bifurcation theory is that one could restrict
a family to paths in the parameter space and then apply the well-established
one-parameter theory based on the parity of paths of Fredholm operators
\cite{JacoboC1,FiPejsachowiczIII}.
In this section we show for a natural class of elliptic systems that this is not
\rev{possible by parity alone.} \rev{We} exhibit families in which every path with regular endpoints has trivial
parity, while $J(K,\mathbf{u})\neq0$ forces bifurcation and even a continuum of solutions branching off the trivial branch. We also give examples which
\rev{escape detection by the stable criteria discussed in Section~\ref{sec-stable}, and}
an example illustrating the necessary condition of
Theorem~\ref{thm-mainII}.
A second point we want to stress is that, thanks to homotopy invariance, the invariant
can be computed from an explicit finite-dimensional reference family, without
determining the spectrum of the actual operators. We have deliberately restricted
ourselves to a single class of examples with two parameters; applications in higher
dimensions and to other classes of equations will be the subject of a forthcoming
paper.

\subsection{Setting and computation of the invariant}\label{sec-app-setting}
Let $D\subset\mathbb{R}^3$ be a bounded Lipschitz domain, let $\lambda_1$ be the first
Dirichlet eigenvalue of $-\Delta$ on $D$, and let $\mu>0$ be a simple Dirichlet
eigenvalue with eigenfunction $\phi$, normalised by $\|\nabla\phi\|_{L^2}=1$. We set
$E=H^1_0(D;\mathbb{R}^2)$ with $\|w\|_E=\|\nabla w\|_{L^2}$ and consider, for
$z\in D^2$, the system
\begin{equation}\label{app-system}
-\Delta w+\sum_{j=1}^3 D_{j}(z,x)\,\partial_jw=Q(z,x)\,w+f(z,x,w)\ \text{ in } D,
\qquad w=0\ \text{ on }\partial D,
\end{equation}
for $w=(w_1,w_2)$. Here $D_j(z,\cdot),Q(z,\cdot)\in L^\infty(D;\Mat(2,\mathbb{R}))$
depend continuously on $z$ in the $L^\infty$-norm, and the components of
$f(z,x,\cdot)$ are homogeneous polynomials of degree five whose coefficients are
in $L^\infty(D)$ and depend continuously on $z$. For instance,
\eqref{app-system} describes stationary states of two reacting species which diffuse
and are transported by prescribed velocity fields; the first-order terms may differ
for the two components and may couple them. Two features \rev{can make} \eqref{app-system}
inaccessible to standard methods: a drift that is not a gradient, such as a rotation
$x\mapsto\omega(-x_2,x_1,0)$, and non-symmetric couplings \rev{can destroy} the variational
structure, and the exponent five is critical in dimension three, so that the
nonlinear remainder \rev{need not be compact} on $E$. Theorems~\ref{thm-main} and~\ref{thm-mainIII} require
neither a variational structure nor compactness of the nonlinearity.

We compare \eqref{app-system} with the reference reaction matrix
$Q^0_z=\mu I_2+hA(z)$, where $h>0$ and $A:D^2\to\Mat(2,\mathbb{R})$ is a continuous
family, which is independent of $x$ but may depend on $z$ in an arbitrary
continuous way. \rev{We assume the following two conditions.}
\begin{itemize}
 \item[(R1)] $\det A(z)>0$ for $z\in S^1$;
 \item[(R2)] $\ell:=\operatorname{wind}\bigl(A(\cdot)e_1|_{S^1}\bigr)\neq0$.
\end{itemize}
\rev{Conditions (R1) and (R2) imply the following property.}
\begin{itemize}
 \item[(R3)] $A(z^+)$ has non-real eigenvalues for some $z^+\in D^2$.
\end{itemize}
\rev{Indeed, the normalised first column of $A$ on $S^1$ has nonzero
degree and hence takes both values $e_1$ and $-e_1$. At the corresponding
points the matrices are triangular and have positive determinant, so their
traces have opposite signs. At a point $z^+\in S^1$ where the trace
vanishes, (R1) gives a non-real conjugate pair.}

\begin{proposition}\label{prop-app}
There is $h_0>0$ such that for every $h\in(0,h_0)$ there is $\delta_h>0$ with the
following property. If
\begin{equation}\label{app-small}
\sup_{z\in D^2}\Bigl(\frac{\|Q(z,\cdot)-Q^0_z\|_{L^\infty}}{\lambda_1}
+\sum_{j=1}^3\frac{\|D_j(z,\cdot)\|_{L^\infty}}{\sqrt{\lambda_1}}\Bigr)<\delta_h,
\end{equation}
then:
\begin{itemize}
 \item[(i)] The weak solutions of \eqref{app-system} are the solutions of
 $w-K_zw+g(z,w)=0$, where $K_z$ is compact and norm-continuous in $z$, and $g$ is
 continuous, differentiable in $w$ with jointly continuous derivative, and satisfies
 $g(z,0)=0$, $D_wg(z,0)=0$.
 \item[(ii)] $K$ satisfies (A1)--(A3) and admits an $LS$-neighbourhood of rank two
 and an $LS$-frame $\mathbf{u}$ with $d(K,\mathbf{u})=\ell$. Hence
 $J(K,\mathbf{u})=\pm\ell\eta\neq0$, and \eqref{app-system} has a bifurcation point in
 $\mathring{D}^2$.
 \item[(iii)] If $D_j=0$ and $Q=Q^0$, the singular parameters are exactly the zeros
 of $\det A$, and one of them is a bifurcation point.
\end{itemize}
\end{proposition}

\begin{proof}
\emph{Operator formulation.} Let $R:H^{-1}(D)\to H^1_0(D)$ be the inverse of the
weak Dirichlet Laplacian, applied componentwise, and let $S=R\iota$, where
$\iota:E\to H^{-1}$ is the inclusion through $L^2$. Then $S$ is compact and
self-adjoint with respect to the energy scalar product. We set
\begin{gather*}
T_zw=R\Bigl((Q(z,\cdot)-Q^0_z)w-\sum_jD_j(z,\cdot)\partial_jw\Bigr),\\
K^s_z=SQ^0_z+sT_z,\qquad K_z=K^1_z,\qquad g(z,w)=-Rf(z,\cdot,w).
\end{gather*}
By the Poincar\'e inequality, $\|T_z\|$ is bounded by the left-hand side of
\eqref{app-small}, and $T_z$ is compact as $L^2\hookrightarrow H^{-1}$ is compact. By
H\"older's inequality and $E\hookrightarrow L^6$, $g$ has the stated regularity with
$\|g(z,w)\|_E\le C\|w\|_E^5$ and $\|D_wg(z,w)\|\le C\|w\|_E^4$. Note that $g$ \rev{need not be}
compact; for $f=|w|^4w$ this is seen from concentrating sequences
\rev{$w_\varepsilon=\varepsilon^{-1/2}\psi((x-x_0)/\varepsilon)$, where $x_0\in D$ and $0\ne\psi\in C_c^\infty(B_1;\mathbb R^2)$. Indeed, $w_\varepsilon\rightharpoonup0$ in $E$ while
$-(g(z,w_\varepsilon),w_\varepsilon)_E=\int_{\mathbb R^3}|\psi|^6\,dx>0$ for small $\varepsilon$}. This proves (i).

\emph{The reference family.} Since $Q^0_z$ is constant in $x$, $K^0_z$ acts on
$\phi_\nu\mathbb{R}^2$ by the matrix $(\mu I_2+hA(z))/\nu$ for every Dirichlet
eigenfunction $\phi_\nu$ with eigenvalue $\nu$. In particular, $V^0=\phi\mathbb{R}^2$ is
invariant, and in the basis $(\phi e_1,\phi e_2)$
\begin{equation}\label{app-M0}
(I_E-K^0_z)|_{V^0}=M^0(z):=-\tfrac{h}{\mu}A(z).
\end{equation}
Let $\Omega$ be a disc centred at $1$ of radius $\rho<1$ whose closure contains no
other point of $\sigma(\mu S)=\rev{\{0\}\cup\{\mu/\nu:\nu\text{ a Dirichlet eigenvalue}\}}$, and let $r\in(0,1)$ with
$\{|\xi|=r\}\cap\sigma(\mu S)=\emptyset$. As
$\|K^0_z-\mu S\|\le h\|S\|\sup_z\|A(z)\|$, for small $h$ both circles lie in the
resolvent set of every $K^0_z$, the Riesz projection of $K^0_z$ for $\Omega$ is the
orthogonal projection $P^0$ onto $V^0$, and $I_E-K^0_z$ is invertible for $z\in S^1$
by (R1) and \eqref{app-M0}; note that, for small $h$, the spectral gap of $\mu S$ at $1$ gives a
uniformly bounded inverse of $I_E-K^0_z$ on $(V^0)^\perp$ for all $z\in D^2$. This also proves (iii), up to the last assertion, which follows from (ii).

\emph{Homotopy to the actual family.} Fix such an $h$ and let $M_h$ bound the norms
of the complexified resolvents of $K^0_z$ on $\partial\Omega$, on $|\xi|=r$, at
$\xi=1$ for $z\in S^1$, and on \rev{two small disjoint circles avoiding the real axis} around the non-real eigenvalues of
$K^0_{z^+}$ in $\Omega$. Since
$\xi-K^s_z=(\xi-K^0_z)\bigl(I-(\xi-K^0_z)^{-1}sT_z\bigr)$, all these resolvent
conditions persist for $s\in[0,1]$ if $\delta_h\le(2M_h)^{-1}$; in particular,
(A1) holds, and (A3) holds since no $K^s_z$ has an eigenvalue of modulus $r$. Moreover, by the resolvent identity and the bound $2M_h$ for the resolvents of $K^s_z$ on $\partial\Omega$, the real Riesz projections $P^s_z$ for $\Omega$ satisfy
$\|P^s_z-P^0\|\le2\rho M_h^2\sup_z\|T_z\|<\tfrac12$ if, in addition,
$\delta_h\le(4\rho M_h^2)^{-1}$. Hence $P^s_z|_{V^0}$ is injective and, as both
spaces are two-dimensional, an isomorphism onto $V^s_z=\im P^s_z$.
\rev{Here the ranks are constant by continuity of the projections in $s$.
Likewise, each of the two small circles at $z^+$ still encloses one
eigenvalue, counted with multiplicity.}
Thus
\begin{equation}\label{app-frame}
u^s_1(z)=P^s_z(\phi e_1),\qquad u^s_2(z)=P^s_z(\phi e_2)
\end{equation}
is a continuous frame of the spectral planes for $(s,z)\in[0,1]\times D^2$, which at
$s=0$ is the reference basis.

\emph{Computation of the invariant.} Let $M^s(z)$ be the matrix of
$(I_E-K^s_z)|_{V^s_z}$ in the frame \eqref{app-frame}. It is continuous in $(s,z)$ and
invertible for $z\in S^1$. By \eqref{app-M0}, $M^0=-\frac{h}{\mu}A$ has positive
determinant on $S^1$, and its first column has winding number $\ell$, as
multiplication by $-1$ is a rotation of the plane. By homotopy invariance of the
winding number, \rev{$\wind(M^s(\cdot)e_1|_{S^1})=\ell\ne0$} for all $s$.
\rev{Thus the first column must vanish somewhere in $\mathring D^2$.}
In particular, $M^s$ is singular somewhere in $\mathring{D}^2$, which gives (A2).

\rev{We can now verify the $LS$-neighbourhood condition.} The set
$\Sigma_s=\bigcup_z(\sigma(K^s_z)\cap\Omega)$ \rev{contains $1$ and} is connected.
\rev{Indeed, any separation would give a proper relatively open and closed
subset containing $1$. Intersecting it with its complex conjugate gives
such a subset invariant under conjugation.} \rev{Its} total multiplicity
\rev{would be locally constant, hence constant, and equal to one since
the complementary subset is nonempty and the total rank is two.} This is
impossible at $z^+$, where $\sigma(K^s_{z^+})\cap\Omega$ is a non-real conjugate
pair. Hence $\Omega$ is an $LS$-neighbourhood for every $K^s$, and
\eqref{app-frame} is an $LS$-frame \rev{with $d(K^s,\mathbf{u}^s)=\ell$}. For $s=1$,
Proposition~\ref{prop-Jnk}(ii) yields $J(K,\mathbf{u})=\pm\ell\eta\neq0$, and
Theorem~\ref{thm-main} gives a bifurcation point in $\mathring{D}^2$, which is
a singular parameter by the implicit function theorem.
\end{proof}

The conclusion of Proposition~\ref{prop-app} can be strengthened by
Theorem~\ref{thm-mainIII}: \rev{the closure of the nontrivial solution set contains} a continuum.

\begin{corollary}\label{cor-app-continuum}
Under the assumptions of Proposition~\ref{prop-app}, let
\[
\mathcal{S}=\{(z,w)\in D^2\times E:\ w\neq0\ \text{is a weak solution of
\eqref{app-system}}\}.
\]
There exist $z^*\in\mathring{D}^2$, $\rho_0>0$ and a continuum
$\mathcal{C}\subset\overline{\mathcal{S}}$ such that $(z^*,0)\in\mathcal{C}$ and
$\mathcal{C}\cap\{(z,w):\|w\|_E=\rho\}\neq\emptyset$ for $0<\rho\le\rho_0$. The
parameter $z^*$ is singular, i.e.\ $I_E-K_{z^*}$ is not invertible; in particular,
$\det A(z^*)=0$ if $D_j=0$ and $Q=Q^0$.
\end{corollary}

\begin{proof}
By Proposition~\ref{prop-app}(i) and (ii), the hypotheses of
Theorem~\ref{thm-mainIII} are satisfied, which gives $z^*$, $\rho_0$ and
$\mathcal{C}$. As $(z^*,0)$ is a limit of nontrivial solutions, $z^*$ is a
bifurcation point and hence singular by the implicit function theorem. The last
assertion follows from Proposition~\ref{prop-app}(iii).
\end{proof}

We emphasise that neither the spectral planes $V^1_z$ nor the matrices $M^1(z)$ of the
actual family are computed: the homotopy transports the winding number of the
explicit reference matrix $A$. This is essential since, in general, $K^1_z$ does not
leave $V^0$ invariant. For instance, on $D=(0,\pi)^3$ with $\mu=\lambda_1=3$ and
$\phi\propto\sin x_1\sin x_2\sin x_3$, a coupling term $\varepsilon\cos x_1$ in the
upper right entry of $Q$ maps $\phi e_2$ to a multiple of the Dirichlet eigenfunction
$\phi\cos x_1$ with eigenvalue $6$, which lies outside $V^0$. Likewise, (R1)--(R3)
are easily verified by homotopies for non-explicit families such as
\[
A(z)=\begin{pmatrix} z_1+d_1(z)& -c(z)z_2\\ e(z)z_2& z_1+d_2(z)\end{pmatrix},\qquad
c,e>0,\quad \max\{|d_1|,|d_2|\}<\min\{1,\sqrt{ce}\}\ \text{on } S^1,
\]
for which one deforms first $d_1,d_2$ and then $c,e$ \rev{to obtain $\ell=1$. Indeed, a diagonal similarity changes the off-diagonal entries to $\mp\sqrt{ce}\,z_2$. With $d_1=d_2=0$ both singular values of the resulting matrix are $\sqrt{z_1^2+ce\,z_2^2}\ge\min\{1,\sqrt{ce}\}$ on $S^1$.}

\subsection{Why \rev{parity} is not enough}\label{sec-app-parity}
For a path $\gamma:[0,1]\to D^2$ with regular endpoints, i.e.\ such that
$L_z=I_E-K_z$ is invertible at $z=\gamma(0),\gamma(1)$, the parity
$\sigma(L\circ\gamma)\in\{\pm1\}$ is defined, and $\sigma(L\circ\gamma)=-1$ implies
bifurcation along $\gamma$ for every admissible nonlinearity
\cite{JacoboC1,FiPejsachowiczIII}. The parity is invariant under homotopies keeping the
endpoints regular, and if $L$ splits into a finite-dimensional block and an invertible
block, it is the product of the signs of the determinants of the finite-dimensional
block at the endpoints. Paths with both endpoints on $S^1$ always have parity one, as
they are homotopic to a path in $S^1$. The following class shows that the
\rev{parity criterion can fail on every path}.

We call \eqref{app-system} \emph{complex} if all matrices $Q(z,x)$, $D_j(z,x)$ and
$A(z)$ commute with $J_0=\bigl(\begin{smallmatrix}0&-1\\1&0\end{smallmatrix}\bigr)$.
Writing $w=w_1+iw_2$, the linear part then reads
\[
-\Delta w+\sum_j\beta_j(z,x)\,\partial_jw=q(z,x)\,w,\qquad
q,\beta_j\in L^\infty(D;\mathbb{C}),
\]
and $A(z)$ is multiplication by a continuous function $a:D^2\to\mathbb{C}$. In this
case, (R1)--(R3) mean that $a$ does not vanish on $S^1$, has winding number
$\ell\neq0$ there, and is not real at some point. The nonlinearity $f$ need not be
complex.

\begin{proposition}\label{prop-app-parity}
In the setting of Proposition~\ref{prop-app}, assume that \eqref{app-system} is
complex. Then $\sigma(L\circ\gamma)=1$ for every path $\gamma$ with regular
endpoints, whereas $J(K,\mathbf{u})=\pm\ell\eta\neq0$. In particular, no path in the
parameter space detects bifurcation by its parity, although \eqref{app-system} has a
bifurcation point in $\mathring{D}^2$ for every nonlinearity $f$ as above.
\end{proposition}

\begin{proof}
The operator $\mathcal{J}(w_1,w_2)=(-w_2,w_1)$ commutes with $K_z$ and hence with
the Riesz projection $P_z=P^1_z$. Since $\mathcal{J}(\phi e_1)=\phi e_2$, the frame
\eqref{app-frame} satisfies $u_2=\mathcal{J}u_1$, and therefore
$M^1(z)=\bigl(\begin{smallmatrix}\alpha&-\beta\\ \beta&\alpha\end{smallmatrix}\bigr)$
with $\det M^1(z)=\alpha^2+\beta^2>0$ at every regular parameter. As
$L_z$ is invertible on $\ker P_z$, the operator $B_z=P_z+L_z(I_E-P_z)$ is invertible
and $B_z^{-1}L_z=L_zP_z+(I_E-P_z)$. Hence
$\sigma(L\circ\gamma)=\operatorname{sgn}\det M^1(\gamma(0))\cdot
\operatorname{sgn}\det M^1(\gamma(1))=1$. The existence of a bifurcation point
follows from Proposition~\ref{prop-app}(ii).
\end{proof}

\rev{Even a diameter through a bifurcation point may contain no parameter with a nontrivial solution.} Let
$a(z)=z_1+iz_2$, $D_j=0$, $Q=Q^0$ and $f(z,x,w)=\kappa|w|^4w$ with
$\operatorname{Im}\kappa\ne0$, i.e.\
$-\Delta w=(\mu+h(z_1+iz_2))w+\kappa|w|^4w$. By
Proposition~\ref{prop-app}(iii), $z=0$ is the only singular parameter and hence a
bifurcation point. On the other hand, testing with $\overline{w}$ and taking
imaginary parts gives
$hz_2\|w\|_{L^2}^2+(\operatorname{Im}\kappa)\|w\|_{L^6}^6=0$. Thus, along the whole
diameter $z_2=0$ through the bifurcation point, $w=0$ is the only solution.
More precisely, every nontrivial solution satisfies
$z_2\operatorname{Im}\kappa<0$, so that the continuum of
Corollary~\ref{cor-app-continuum} emanating from $(0,0)$ lies, apart from its base
point, in the open half-disc $\{z_2\operatorname{Im}\kappa<0\}$.

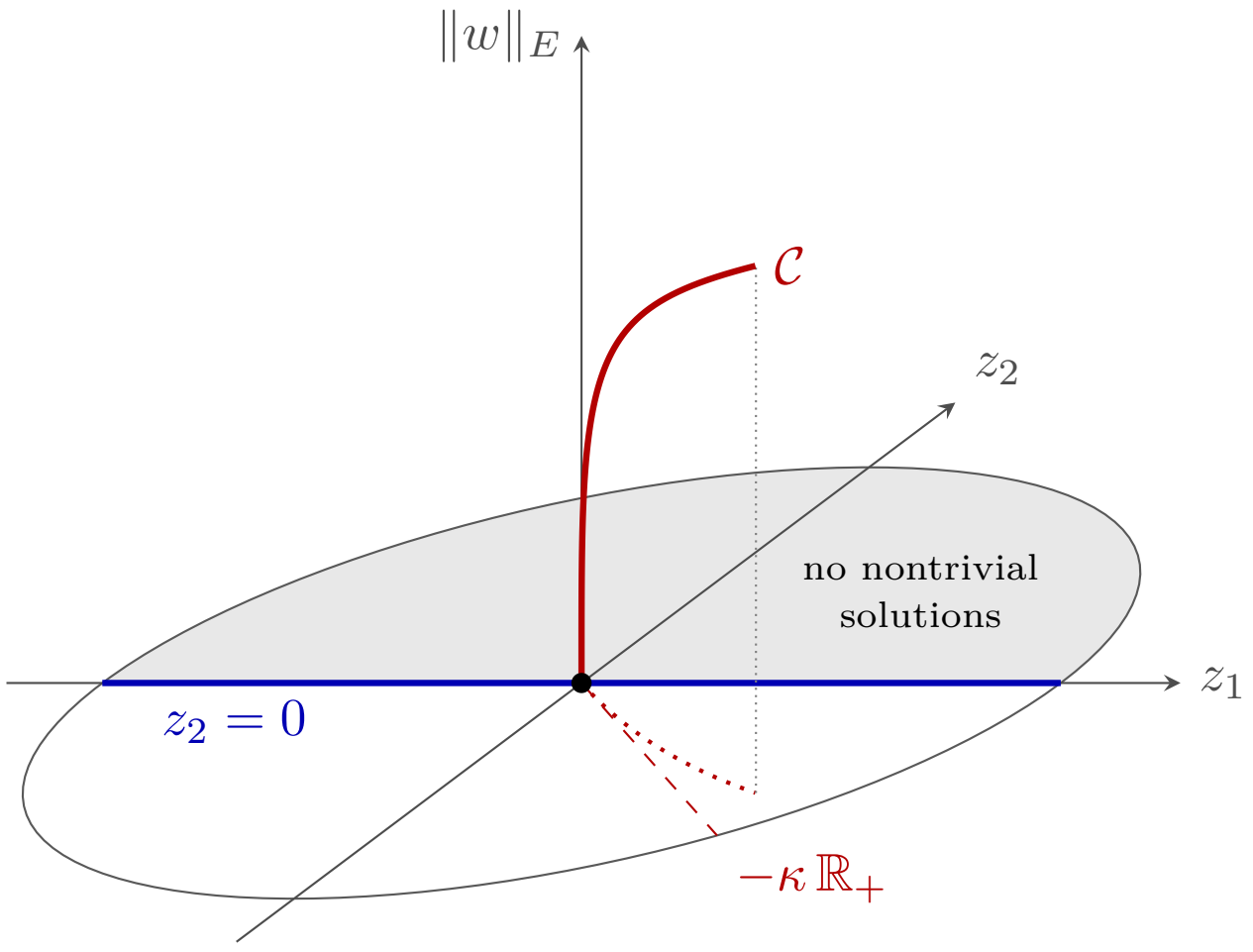
\begin{figure}[ht]
\centering
\begin{tikzpicture}[x={(1cm,0cm)},y={(0.6cm,0.45cm)},z={(0cm,1cm)},scale=1.6,>=stealth]
 \fill[gray!18] plot[domain=0:180,samples=60] ({2*cos(\x)},{2*sin(\x)},0) -- cycle;
 \draw[gray!70!black] plot[domain=0:360,samples=120] ({2*cos(\x)},{2*sin(\x)},0);
 \draw[->,gray!60!black] (-2.4,0,0) -- (2.5,0,0) node[right] {$z_1$};
 \draw[->,gray!60!black] (0,-2.4,0) -- (0,2.6,0) node[above right] {$z_2$};
 \draw[->,gray!60!black] (0,0,0) -- (0,0,2.7) node[left] {$\|w\|_E$};
 \draw[very thick,blue!70!black] (-2,0,0) -- (2,0,0);
 \node[blue!70!black,below] at (-1.45,0,0) {$z_2=0$};
 \draw[dashed,red!70!black] (0,0,0) -- ({1.414},{-1.414},0)
   node[below right] {$-\kappa\,\mathbb{R}_+$};
 \draw[dotted,thick,red!70!black] plot[domain=0:1,samples=60]
   ({1.34*\x^4},{-1.34*\x^4+0.32*\x^8},0);
 \draw[densely dotted,gray] ({1.34},{-1.02},0) -- ({1.34},{-1.02},2.2);
 \draw[very thick,red!70!black] plot[domain=0:1,samples=80]
   ({1.34*\x^4},{-1.34*\x^4+0.32*\x^8},{2.2*\x});
 \node[red!70!black,right] at ({1.34},{-1.02},2.2) {$\mathcal{C}$};
 \fill (0,0,0) circle (1.2pt);
 \node[align=center] at (0.90,0.86,0) {\scriptsize\rev{no nontrivial}\\[-3pt]\scriptsize\rev{solutions}};
\end{tikzpicture}
\caption{Schematic picture of the continuum $\mathcal{C}$ for
$-\Delta w=(\mu+h(z_1+iz_2))w+\kappa|w|^4w$ with $\kappa=-1+i$, in the coordinates
$(z_1,z_2,\|w\|_E)$. \rev{Its projection onto the parameter plane leaves the origin} tangentially to the ray
$-\kappa\,\mathbb{R}_+$ with $\|w\|_E\rev{\sim\bigl(h|z|/(c|\kappa|)\bigr)^{1/4}}$, and the shaded half-disc
$\{z_2\operatorname{Im}\kappa>0\}$, \rev{together with the diameter $z_2=0$,}
contains no nontrivial solutions. Each \rev{nonzero} point of $\mathcal{C}$ represents a
circle $\{e^{i\theta}w\}$ of solutions.}
\label{fig-diameter}
\end{figure}

Near $(0,0)$ the branch can even be described explicitly. Write $w=t\phi+y$ with
$t\in\mathbb{C}$ and $\int_Dy\phi\,dx=0$. Since $-\Delta-\mu-ha(z)$ is invertible on
the $L^2$-orthogonal complement of $\phi$, uniformly in $z\in D^2$, the
Lyapunov--Schmidt reduction gives $\|y\|_E=O(|t|^5)$, and testing the equation with $\phi$, where the
terms involving $y$ contribute $O(|t|^4\|y\|_E+\|y\|_E^5)=O(|t|^9)$, yields, after division by $t\ne0$,
\[
h\,a(z)\int_D\phi^2\,dx=-\kappa\,|t|^4\int_D\phi^6\,dx+O(|t|^8).
\]
As the equation is equivariant under $w\mapsto e^{i\theta}w$, the remainder depends
only on $s=|t|$ and $z$. \rev{The complementary solution is smooth in
$(t,z)$ by the implicit function theorem. For real $t=s$ the projected
equation before division by $s$ vanishes at $s=0$ for every $z$, so the
quotient extends smoothly across $s=0$. Its derivative in $z$ there is
$h(\int_D\phi^2\,dx)I_2$.} \rev{Applying} the implicit function
theorem, we see that the nontrivial solutions near $(0,0)$ are exactly
\[
z(s)=-\frac{c}{h}\,\kappa\,s^4+O(s^8),\qquad
w=e^{i\theta}\bigl(s\phi+O(s^5)\bigr),\qquad 0<s<s_0,\ \theta\in\mathbb{R},
\]
where $c=\int_D\phi^6\,dx\big/\int_D\phi^2\,dx>0$. Hence \rev{the projection of the continuum onto the parameter plane leaves the}
\rev{origin} tangentially to the ray $-\kappa\,\mathbb{R}_+$, which is transversal
to the diameter as $\operatorname{Im}\kappa\neq0$, and
$\|w\|_E=s+O(s^5)\sim\bigl(h|z|/(c|\kappa|)\bigr)^{1/4}$; see
Figure~\ref{fig-diameter}.

If moreover $\mu=\lambda_1$, then not even a straight line through the bifurcation
point carries bifurcation. Indeed, by the asymptotics above,
$z(s)/|z(s)|\to-\kappa/|\kappa|$, so that a line $\{te:\ t\in\mathbb{R}\}$, $|e|=1$,
with $e\ne\pm\kappa/|\kappa|$ contains no parameter of a nontrivial solution near $0$.
On the remaining line $z=t\kappa$, $t\in\mathbb{R}$, testing with $\overline{w}$ gives
\[
\|\nabla w\|_{L^2}^2-\lambda_1\|w\|_{L^2}^2
=\kappa\bigl(ht\|w\|_{L^2}^2+\|w\|_{L^6}^6\bigr).
\]
The left-hand side is real and non-negative by the Poincar\'e inequality, and
$\operatorname{Im}\kappa\ne0$, so both sides vanish. Hence $w=\alpha\phi$ for some
$\alpha\in\mathbb{C}$, and inserting this into the equation gives
$\kappa\alpha\phi\,(ht+|\alpha|^4\phi^4)=0$. For $\alpha\ne0$ this would force $\phi$ to
be constant on $D$, which is impossible for $0\ne\phi\in H^1_0(D)$. Thus every path
along a line through the origin has only the trivial solution near the origin, and
the bifurcating solutions are reached only along the curved projection of the branch.

The complex structure is only used to keep $\det M^1\ge0$. It can be dispensed with
\rev{if, for example, $\det A$ has a single zero $z_0$, $M^1(z_0)=0$ and
$\|(M^0(z))^{-1}(M^1(z)-M^0(z))\|<1$ for $z\ne z_0$. Indeed,
the line segment from $M^0(z)$ to $M^1(z)$ then consists of invertible
matrices for $z\ne z_0$. Since $D^2\setminus\{z_0\}$ is connected and (R1) holds, $\det M^1(z)>0$ there, and the same
parity argument applies. For instance, take $D_j=0$, $Q=Q^0$ and
$A(z)=\bigl(\begin{smallmatrix}z_1&-2z_2\\z_2&2z_1\end{smallmatrix}\bigr)$.
Then $\det A(z)=2|z|^2$ and $\ell=1$. At $z=(1,0)$ the two real eigenvalues
in $\Omega$ are simple, so no complex structure can commute with $K_z$.}

\subsection{Comparison with existing invariants}\label{sec-app-comparison}
\rev{We use $G(z,w)=w-K_zw+g(z,w)$, $U_0=\mathring D^2$ and
$\Lambda=U_0^+\cong S^2$ as in Section~\ref{sec-stable}. Here the target
$E$ is an infinite-dimensional Hilbert space and hence a Kuiper space.}
By \eqref{eq:beta-vs-J}, the bifurcation index of Pejsachowicz \cite{JacoboTMNAI}
satisfies $\rev{\beta(G,U_0)}=\pm E^\infty J(K,\mathbf{u})$. For $n=2$, $E^\infty\eta$
generates $\pi^s_1\cong\mathbb{Z}/2$, so that $\rev{\beta(G,U_0)}=\ell\bmod 2$.
Hence the families of Proposition~\ref{prop-app-parity} with odd $\ell$ are detected
by $\beta$, and also by the stable Alexander--Ize invariant \cite{AlexanderI,IzeDiss}
\rev{if there is only one singular parameter. For even $\ell$ the stable
index on $U_0$ vanishes.} If the singular parameter is isolated,
Ize's unstable invariant \rev{\cite[Thms.~3.2 and~3.4]{Ize1988}} may
still apply. \rev{For} instance, the substitution $z=\zeta^q$ in the example above gives
$\ell=q$ with the single singular parameter $\zeta=0$ \rev{for every integer $q\ge1$.
The reduced linearisation is multiplication by $-h\zeta^q/\mu$, so it
vanishes at zero and is smooth and invertible elsewhere.}
The following example \rev{has a non-isolated singular set and vanishing stable index}.

\begin{example}\label{ex-app-circle}
Let $D_j=0$, $Q=Q^0$, and let $A(z)$ be multiplication by
\[
a(z)=\begin{cases}\tfrac12-|z|, & |z|\le\tfrac12,\\[2pt]
\bigl(|z|-\tfrac12\bigr)\,z^2/|z|^2, & |z|\ge\tfrac12,\end{cases}
\]
where $z=z_1+iz_2$. Then $a$ is continuous, $a=\tfrac12z^2$ on $S^1$, so that
$\ell=2$, and $a$ is not real at $z=e^{i\pi/4}$. By Propositions~\ref{prop-app}
and~\ref{prop-app-parity}:
\begin{itemize}
 \item the singular parameters form the circle $|z|=\tfrac12$, and none of them is
 isolated, so that the local Alexander--Ize invariant of an isolated singular point is not available;
 \item every path with regular endpoints has parity one;
 \item $\rev{\beta(G,U)}=0$ for every admissible \rev{$U\subset U_0$.
 Indeed, the intersection of $U$ with the singular circle is relatively
 open and, by admissibility, compact, hence open and closed in that circle, so it is empty or the whole circle. In the
 latter case excision gives $\beta(G,U)=\beta(G,U_0)=0$.}
 \item $J(K,\mathbf{u})=\pm2\eta\neq0$, so that some point of the circle
 $|z|=\tfrac12$ is a bifurcation point, from which a continuum of solutions as in
 Corollary~\ref{cor-app-continuum} emanates, for every nonlinearity $f$ as above.
\end{itemize}
\rev{For complex coefficients satisfying \eqref{app-small}, every path with
regular endpoints still has parity one, $\beta(G,U_0)=0$ and
$J(K,\mathbf{u})=\pm2\eta\ne0$. A continuum still bifurcates, but its
base point may move and local indices may become nonzero. Indeed, take
$D_j=0$ and $Q=Q^0+h\varepsilon I_2$ with $\varepsilon>0$ sufficiently small.
Then $a+\varepsilon$ has precisely two zeros $z_\pm=\pm i(1/2+\varepsilon)$,
each of local degree $+1$ since $\det Da(z_\pm)=2\varepsilon/(1/2+\varepsilon)>0$. Thus the index on a small disc about either
zero is $1\in\mathbb Z/2$, by \cite[Thm.~1.3.1, (B6)]{JacoboTMNAI}.}
\end{example}

\subsection{An example for the necessary condition}\label{sec-app-necessary}
Finally, we drop (R2) to illustrate Theorem~\ref{thm-mainII}. Let $\mu=\lambda_1$, $D_j=0$,
$Q=Q^0$ and let $A(z)$ be multiplication by $a(z)=-|z|^2+iz_2$. The eigenvalues of
$K_z$ on $V^0$ are $1+\frac{h}{\lambda_1}a(z)$ and its conjugate; they coincide with
$1$ at $z=0$. As both are continuous images of the connected set $D^2$, their union is connected, so that
for small $h$ a disc around $1$ is an $LS$-neighbourhood, and
$\mathbf{u}=(\phi e_1,\phi e_2)$ is an $LS$-frame with
$\mathcal{M}(K,\mathbf{u})=-\frac{h}{\lambda_1}A$. As
$|a(z)|^2=|z|^4+z_2^2$, the origin is the only singular parameter, and on $S^1$ the
function $a=-1+i\sin\theta$ stays in the left half-plane. Hence
$d(K,\mathbf{u})=0$ and $J(K,\mathbf{u})=0$.

Since $K_0=\lambda_1S$ is self-adjoint, $1$ is a semisimple eigenvalue of $K_0$ of
multiplicity $k=2$, and $z=0$ is the only singular parameter. Hence
Theorem~\ref{thm-mainII} yields a nonlinearity for which no bifurcation occurs; here
it can be written down explicitly. Let $P$ be the orthogonal projection onto $V^0$
and $g(z,w)=\|Pw\|_E^4Pw$. Writing $w=\phi\xi+y$ with $\xi\in\mathbb{R}^2$ and
$y\perp V^0$, the equation $w-K_zw+g(z,w)=0$ gives $y=0$ and
$-\frac{h}{\lambda_1}A(z)\xi+|\xi|^4\xi=0$. Taking the scalar product with $\xi$ yields
$\frac{h}{\lambda_1}|z|^2|\xi|^2+|\xi|^6=0$, hence $w=0$.

The same holds for the local nonlinearity $f=-|w|^4w$ in \eqref{app-system}, i.e.\
for $-\Delta w=(\lambda_1+ha(z))w-|w|^4w$. Testing with $\overline{w}$ and taking real
parts gives
\[
\bigl(\|\nabla w\|_{L^2}^2-\lambda_1\|w\|_{L^2}^2\bigr)+h|z|^2\|w\|_{L^2}^2
+\|w\|_{L^6}^6=0,
\]
where all terms are non-negative, so that $w=0$. In contrast to
Proposition~\ref{prop-app}, where $J(K,\mathbf{u})\neq0$ forces bifurcation for every
admissible nonlinearity, here $J(K,\mathbf{u})=0$ and both nonlinearities exclude
bifurcation. Of course, $J(K,\mathbf{u})=0$ does not exclude bifurcation for other
nonlinearities. For instance, for $f=+|w|^4w$ the operator depends on $z$ only
through $b=a(z)$, and the reduction of Section~\ref{sec-app-parity}, with the
complex number $b$ in place of $a(z)$ as unknown, yields for every small $s>0$ exactly
one $b(s)=-\frac{c}{h}s^4+O(s^8)$ for which there is a solution
$w=s\phi+O(s^5)$. Since complex conjugation maps solutions for $b$ to solutions for
$\overline{b}$, uniqueness shows that $b(s)$ is real. Solving $a(z)=b(s)$ gives
$z_2=0$ and $z_1=\pm\sqrt{c/h}\,s^2+O(s^6)$. Thus the same linearisation, with
$J(K,\mathbf{u})=0$, admits two branches bifurcating from $z=0$ for this
nonlinearity.


\appendix

\section{Separation of Compact Sets in the Plane}\label{app:separation}

\begin{lemma}\label{lem:separation}
Let $X\subset\mathbb{C}$ be a nonempty compact set and let $Y\subset\mathbb{C}$ be a
closed set with $X\cap Y=\emptyset$. Then there is a bounded open set
$\Omega\subset\mathbb{C}$ such that $X\subset\Omega$, $\overline{\Omega}\cap Y=\emptyset$,
and $\partial\Omega$ is the union of finitely many pairwise disjoint $C^\infty$ Jordan
curves; in particular, these curves are rectifiable. If $X$ is invariant under complex
conjugation, then $\Omega$ can be chosen to be invariant under complex conjugation.
\end{lemma}

\begin{proof}
Choose $R>\max_{\lambda\in X}|\lambda|$ and set
$Z:=Y\cup\{\lambda\in\mathbb{C}:|\lambda|\geq R\}$. Then $Z$ is closed and disjoint from
the compact set $X$, so that $\eta:=\operatorname{dist}(X,Z)>0$. Let
\[
u:\mathbb{C}\to[0,1],\qquad
u(\lambda):=\min\Bigl\{1,\max\Bigl\{0,\tfrac{3}{\eta}\operatorname{dist}(\lambda,X)-1\Bigr\}\Bigr\}.
\]
Then $u$ is continuous, $u(\lambda)=0$ if $\operatorname{dist}(\lambda,X)\leq\eta/3$, and
$u(\lambda)=1$ if $\operatorname{dist}(\lambda,X)\geq2\eta/3$. Let
$\rho\in C^\infty_c(\mathbb{C})$ be a radial function with $\rho\geq0$, $\int\rho=1$ and
$\operatorname{supp}\rho\subset\{|\mu|\leq\eta/4\}$, and set $f:=u*\rho$. Then $f$ is
smooth and takes values in $[0,1]$. If $\lambda\in X$ and $|\mu|\leq\eta/4$, then
$\operatorname{dist}(\lambda-\mu,X)\leq\eta/4<\eta/3$, hence $f(\lambda)=0$. If
$\lambda\in Z$ and $|\mu|\leq\eta/4$, then
$\operatorname{dist}(\lambda-\mu,X)\geq\eta-\eta/4>2\eta/3$, hence $f(\lambda)=1$. Thus
\[
f|_X\equiv0,\qquad f|_Z\equiv1 .
\]
By Sard's theorem, the critical values of $f$ form a set of measure zero, so there is a
regular value $c\in(0,1)$ of $f$. We set $\Omega:=\{\lambda\in\mathbb{C}:f(\lambda)<c\}$.
Then $\Omega$ is open and $X\subset\Omega$. Since $\Omega\cap Z=\emptyset$, we have
$\Omega\subset\{|\lambda|<R\}$, so $\Omega$ is bounded. Moreover,
$\overline{\Omega}\subset\{f\leq c\}$, which is disjoint from $Z\supset Y$.

We claim that $\partial\Omega=f^{-1}(c)$. Clearly,
$\partial\Omega=\overline{\Omega}\setminus\Omega\subset\{f\leq c\}\setminus\{f<c\}=f^{-1}(c)$.
Conversely, if $f(\lambda)=c$, then $\nabla f(\lambda)\neq0$, so $f$ takes values smaller
than $c$ at points arbitrarily close to $\lambda$; hence
$\lambda\in\overline{\Omega}\setminus\Omega=\partial\Omega$.

The set $f^{-1}(c)$ is closed and contained in $\{|\lambda|<R\}$, hence compact, and since
$c$ is a regular value, it is a one-dimensional $C^\infty$ submanifold of
$\mathbb{C}\cong\mathbb{R}^2$ without boundary. By the classification of compact
one-dimensional manifolds, it has finitely many connected components, each of which is
diffeomorphic to the circle. Hence $\partial\Omega$ is a finite union of pairwise
disjoint $C^\infty$ Jordan curves, and these are rectifiable.

Finally, assume that \rev{$\kappa(X)=X$, where $\kappa(\lambda)=\overline\lambda$}. Then
$\operatorname{dist}(\overline{\lambda},X)=\rev{\operatorname{dist}(\lambda,\kappa(X))}
=\operatorname{dist}(\lambda,X)$, so $u(\overline{\lambda})=u(\lambda)$. As $\rho$ is
radial and complex conjugation is a measure-preserving linear isometry of
$\mathbb{R}^2$, we obtain $f(\overline{\lambda})=f(\lambda)$ for all
$\lambda\in\mathbb{C}$, and thus $\rev{\kappa(\Omega)=\Omega}$ in the sense that
$\lambda\in\Omega$ if and only if $\overline{\lambda}\in\Omega$.
\end{proof}

\section{A Family Satisfying (A3) Without a Common Spectral Circle}\label{ex-nocircle}
The following example shows that our assumption $(A3)$ is strictly weaker than the circle condition discussed after $(A1)$--$(A3)$, and that this cannot be remedied by localisation as in \eqref{Grep}.\\
Identify $D^2$ with $\{z\in\mathbb C:|z|\le1\}$, and for
$w=w_1+iw_2$ put
\[
\mathcal R(w)=
\begin{pmatrix}w_1&-w_2\\ w_2&w_1\end{pmatrix}.
\]
Let $H$ be an infinite-dimensional real Hilbert space,
$E=\mathbb R^2\oplus\mathbb R^2\oplus H$, and $0<\varepsilon<1$.
Define
\begin{equation}\label{eq:polynomial-family}
a(z)=\frac{(4|z|^2-1)(2z-1)}9,
\qquad
K_z=\bigl(I_2-\varepsilon\mathcal R(a(z))\bigr)
\oplus4|z|^2\mathcal R(i)\oplus0_H.
\end{equation}
This is a norm-smooth family of finite-rank operators. Its eigenvalues
are $1-\varepsilon a(z)$, $1-\varepsilon\overline{a(z)}$,
$\pm4|z|^2i$, and $0$. Since the zero $z=1/2$ of the second factor
of $a$ already lies on $|z|=1/2$, the singular set is exactly
\begin{equation}\label{eq:polynomial-singular-set}
\{z\in D^2:1\in\sigma(K_z)\}
=\{z\in\mathbb C:|z|=1/2\}.
\end{equation}
Thus $(A1)$ and $(A2)$ hold, and no singular parameter is isolated.

The image of $a$ is the closed disc $\overline B(-1/3,2/3)$. Indeed, for $r=|z|\le1$,
\[
 |9a(z)+3|=\bigl|4(1-r^2)+2(4r^2-1)z\bigr|\le4(1-r^2)+2|4r^2-1|\le6.
\]
Conversely, if $|9w+3|\le6$, the continuous function $f(r)=|9w+4r^2-1|-2r(4r^2-1)$ satisfies
$f(1/2)\ge0\ge f(1)$, hence $f(r)=0$ for some $r\in[1/2,1]$. If $r=1/2$, then $w=0=a(1/2)$; otherwise
$z=(9w+4r^2-1)/(2(4r^2-1))$ satisfies $|z|=r$ and $a(z)=w$.
Consequently,
\begin{equation}\label{eq:polynomial-spectrum}
\Sigma(K)=
\underbrace{\overline B\bigl(1+\varepsilon/3,2\varepsilon/3\bigr)}_{C}
\ \cup\ i[-4,4].
\end{equation}
These are two disjoint connected compact sets, and the component $C$
of $1$ does not contain $0$. Hence $(A3)$ holds. Since
$\max_{\lambda\in C}|\lambda-1|=\varepsilon<(1+\varepsilon)/2<1=\dist(1,i[-4,4])$, the disc
\[
\Omega=B\bigl(1,(1+\varepsilon)/2\bigr)
\]
is an $LS$-neighbourhood of spectral multiplicity $k=2$. The constant
vectors $e_1,e_2$ of the first summand form an $LS$-frame $\mathbf u$,
with
\[
\mathcal M(K,\mathbf u)_z=\varepsilon\mathcal R(a(z)),
\qquad
\mathcal M(K,\mathbf u)_z
=\frac\varepsilon3\mathcal R(2z-1)\quad(z\in S^1).
\]
The first column of the boundary matrix traces the positively oriented
circle with centre $(-\varepsilon/3,0)$ and radius $2\varepsilon/3$,
which surrounds the origin. Its winding number is $1$, so
Proposition~\ref{prop-Jnk}(ii) gives
$J(K,\mathbf u)=\pm\eta\ne0$. For every nonlinearity $g$ satisfying
the stated hypotheses, Theorems~\ref{thm-main} and~\ref{thm-mainIII}
therefore yield a bifurcation point on $|z|=1/2$ and a continuum of
nontrivial solutions issuing from the trivial branch there.

Every circle $|\lambda|=r$, $0<r<1$, nevertheless meets the spectrum
of some $K_z$: take $|z|=\sqrt r/2$, so that $ir\in\sigma(K_z)$.
This obstruction persists on every closed parameter disc
$D'\subseteq D^2$ for which $(A1)$ and $(A2)$ hold after rescaling.
Indeed, its boundary avoids the connected singular circle, while its
interior meets that circle, so the entire circle lies in
$\operatorname{int}D'$. By convexity, $D'$ contains
$\overline B(0,1/2)$ and hence parameters with
$4|z|^2=r$ for every $r\in(0,1)$. Thus no such restriction restores
the circle condition.

\section{Extensions of the Main Results}\label{app:extension}
\convchange{Alexander and Fitzpatrick
\cite[Thms.~1.1 and~1.2]{AlexanderFitzpatrick} obtained a global
bifurcation theorem for condensing perturbations of the identity
using a stable invariant. Our local results do not require the nonlinear
perturbation to be condensing. In Theorems~\ref{thm-main}--\ref{thm-mainII}
we replace compactness of the linear operators and $(A3)$ by the
spectral condition below and retain all other hypotheses.}
Let $K=\{K_z\}_{z\in D^n}$ be a norm-continuous family of bounded
operators on the real Banach space $E$, satisfying $(A1)$ and
$(A2)$. Let $C$ be the connected component of $1$ in $\Sigma(K)$,
and suppose that
\begin{equation}\label{eq:B-assumption}
C\cap\bigcup_{z\in D^n}\sigma_{\mathrm{ess}}(K_z)=\varnothing,
\end{equation}
where
\[
\sigma_{\mathrm{ess}}(K_z)
=\{\lambda\in\mathbb C:\lambda I_{E^{\mathbb C}}-K_z^{\mathbb C}
\text{ is not Fredholm}\}.
\]
No separation of $C$ from $0$ is required.

Put $T_z=K_z^{\mathbb C}$ and $F=\bigcup_z\sigma_{\mathrm{ess}}(K_z)\subset\Sigma(K)$. As in
Lemma~\ref{lem:clopen}, $\Sigma(K)$ and $F$ are compact by openness of the invertible and of the Fredholm
operators. Since components and quasi-components of $\Sigma(K)$ coincide and $F$ is compact with
$C\cap F=\emptyset$, finitely many open and closed subsets of $\Sigma(K)$ containing $C$ intersect to a set
$A$ which is open and closed in $\Sigma(K)$ and satisfies $C\subset A\subset\Sigma(K)\setminus F$. Choose
$U$ as in Lemma~\ref{lem:separation} with $A\subset U$ and $\overline U\cap(\Sigma(K)\setminus A)=\emptyset$.
If $E$ is infinite-dimensional and $q$ denotes the quotient map onto the Calkin algebra, then
$\sigma(q(T_z))=\sigma_{\mathrm{ess}}(K_z)\subset F$ by Atkinson's theorem, so that the resolvent of
$q(T_z)$ is holomorphic near $\overline U$ and $q(P_A(z))=0$ for the Riesz projection $P_A(z)$ of $T_z$
for $U$. Hence $P_A(z)$ is compact and thus of finite rank. With these projections in place of $P_0(z)$,
the counting argument in the proof of Lemma~\ref{lem:clopen} shows that $A$ has only finitely many
components, so that $C$ is open and closed in $\Sigma(K)$. As $C$ is invariant under conjugation,
Lemma~\ref{lem:separation} yields a conjugation-invariant neighbourhood isolating $C$, and the
corresponding real Riesz projections $P_z$ are norm-continuous, commute with $K_z$, and have constant
finite rank $k$. Choose a continuous frame $\mathbf u$ of
$\im P_z$ and define $\mathcal M(K,\mathbf u)$ and
$J(K,\mathbf u)$ from the restriction of $I_E-K_z$ to these spaces
as before.

Write $L_z=I_E-K_z$ and $Q_z=I_E-P_z$. Choose a constant $c>0$
such that
\begin{equation}\label{eq:B-small-c}
\rho:=c\max_{z\in D^n}\|L_zP_z\|<1,
\end{equation}
and define the finite-rank family
\begin{equation}\label{eq:B-modified-family}
\widetilde K_z=P_z-cL_zP_z.
\end{equation}
On $\im P_z$ this operator equals $I-cL_z$, and on $\im Q_z$ it
is zero. By spectral mapping on $\im P_z$ and \eqref{eq:B-small-c}, the connected set
\[
C_c:=\{1-c+c\lambda:\lambda\in C\}
\subseteq\overline B(1,\rho)
\]
satisfies
\[
C_c\subseteq\Sigma(\widetilde K)\subseteq C_c\cup\{0\}.
\]
As $\rho<1$, the set $C_c$ is the component of $1$ for
$\widetilde K$ and does not contain $0$. Thus $(A3)$ holds for
$\widetilde K$, and its real spectral projections for this
component are again $P_z$.

The operators
\begin{equation}\label{eq:B-S}
S_z=c^{-1}P_z+L_zQ_z
\end{equation}
are invertible with $S_z^{-1}=cP_z+(L_z|_{\im Q_z})^{-1}Q_z$, since $1\notin\sigma(K_z|_{\im Q_z})$,
and $z\mapsto S_z^{-1}$ is norm-continuous. As $I_E-\widetilde K_z=Q_z+cL_zP_z$, direct multiplication gives
\begin{equation}\label{eq:B-factorization}
L_z=S_z(I_E-\widetilde K_z),
\qquad
G(z,u)=S_z\bigl(u-\widetilde K_zu+S_z^{-1}g(z,u)\bigr).
\end{equation}
In particular, $\widetilde K$ also satisfies $(A1)$ and $(A2)$.
The reduced matrices satisfy
\begin{equation}\label{eq:B-matrices}
\mathcal M(\widetilde K,\mathbf u)_z
=c\,\mathcal M(K,\mathbf u)_z.
\end{equation}
On the boundary these two matrix families are homotopic through
invertible matrices by multiplication with $(1-t)+tc>0$,
$0\le t\le1$. Therefore
\[
J(\widetilde K,\mathbf u)=J(K,\mathbf u).
\]
The transformed nonlinearity satisfies the same hypotheses as
$g$, and the zero sets are unchanged. Consequently,
Theorems~\ref{thm-main}, \ref{thm-mainIII} and~\ref{thm-mainII}
carry over to this setting, with their respective additional
hypotheses unchanged. Indeed, $S_z^{-1}g$ satisfies the hypotheses on $g$ as $D_u(S_z^{-1}g)=S_z^{-1}D_ug$. Moreover,
$I_E-\widetilde K_z$ and $L_z$ are invertible on $\im Q_z$ and differ by the factor $c$ on $\im P_z$, so
that $\ker((I_E-\widetilde K_z)^m)=\ker(L_z^m)$ for all $m\ge1$, also after complexification. Hence the
singular parameters, the algebraic multiplicity and semisimplicity of the eigenvalue $1$ and the spectral
multiplicity are preserved. \smallpert{To obtain the full conclusion of Theorem~\ref{thm-mainII},
we apply the construction following Lemma~\ref{lem:finite} directly to $L_z$ and $P_z$.
Indeed, $L_z$ commutes with $P_z$ and is invertible on $\ker P_z$, and the multiplicity
and semisimplicity assumptions give $\im P_{z_0}=\ker L_{z_0}$.
Thus the construction yields $g$ with values in this fixed kernel, vanishing outside
the prescribed parameter neighbourhood and satisfying the same derivative bound.}

\section*{\convchange{Acknowledgements}}

\convchange{Significant progress on this paper was made during the conference Bifurcations in Differential Equations at Politecnico di Milano in June 2026. The authors are grateful to the organizers for the inspiring atmosphere. The final stages of this work were completed during a visit of the second author to the Faculty of Mathematics and Computer Science at Nicolaus Copernicus University in Toru\'n in autumn 2026. He is grateful to his hosts for their warm hospitality.}

\section*{\convchange{Use of AI tools declaration}}
\convchange{In the course of preparing this manuscript, the authors employed ChatGPT (OpenAI) and Claude (Anthropic) to improve the exposition and to assist in formulating and verifying
mathematical arguments. A separate verification report produced by Claude was also taken into consideration. The authors assume full responsibility for the final
version of the manuscript and its mathematical content.}

\vspace{1cm}
Robert Skiba\\
Faculty of Mathematics and Computer Science\\
Nicolaus Copernicus University in Toru\'n\\
Chopina 12/18\\
87-100 Torun\\
Poland\\
E-mail: robert.skiba@mat.umk.pl

\vspace{1cm}
Nils Waterstraat\\
Martin-Luther-Universit\"at Halle-Wittenberg\\
Naturwissenschaftliche Fakult\"at II\\
Institut f\"ur Mathematik\\
06099 Halle (Saale)\\
Germany\\
E-mail: nils.waterstraat@mathematik.uni-halle.de

\end{document}